\documentclass[11pt]{article}
\usepackage{amssymb, amsmath, amsthm, amsfonts}
\usepackage{xcolor}
\usepackage{authblk}
\usepackage{enumitem}
\usepackage{booktabs}
\usepackage{array}
\usepackage[english]{babel}
\usepackage{microtype}
\usepackage[a4paper,left=2.5cm,right=2.5cm,top=3cm,bottom=2.5cm]{geometry}
\usepackage[colorlinks=true,linkcolor=blue!60!black,citecolor=green!40!black,urlcolor=blue!60!black]{hyperref}
\def\supp{\mathop{\rm supp}\nolimits}
\def\lip{\mathop{\rm Lip}\nolimits}
\def\diam{\mathop{\rm diam}\nolimits}
\newtheorem{theorem}{Theorem}[section]
\newtheorem{lemma}[theorem]{Lemma}
\newtheorem{proposition}[theorem]{Proposition}
\newtheorem{corollary}[theorem]{Corollary}
\theoremstyle{definition}
\newtheorem{definition}[theorem]{Definition}
\newtheorem{example}[theorem]{Example}
\newtheorem{remark}[theorem]{Remark}

\newtheorem*{theoremA}{Theorem A}
\newcommand{\N}{\mathbb{N}}
\newcommand{\R}{\mathbb{R}}
\newcommand{\E}{\mathbb{E}}
\newcommand{\PP}{\mathbb{P}}
\newcommand{\mP}{\mathcal{P}}
\newcommand{\mF}{\mathcal{F}}
\newcommand{\mG}{\mathcal{G}}
\newcommand{\mR}{\mathcal{R}}
\newcommand{\mS}{\mathcal{S}}
\newcommand{\mK}{\mathcal{K}}
\newcommand{\mI}{\mathcal{I}}

\newcommand{\bS}{\mathsf{S}}

\makeatletter
\def\@fnsymbol#1{\ensuremath{\ifcase#1\or \ast\or \dagger\or \ddagger\or \mathsection\or \mathparagraph\or \|\or \ast\ast\or \dagger\dagger\or \ddagger\ddagger\else\@ctrerr\fi}}
\makeatother
\newcommand{\ve}{\varepsilon}
\newcommand{\vp}{\varphi}
\newcommand{\dMK}{d_{MK}}
\newcommand{\Om}{\Omega}
\newcommand{\om}{\omega}
\newcommand{\taun}[1]{\tau_{\om|#1}}
\newcommand{\eog}{{\fontencoding{T1}\fontfamily{lmr}\selectfont\k{e}}}

\begin{document}
\title{Elton's ergodic theorem for iterated function systems with place-dependent measures}
\author[1]{Elismar R. Oliveira\thanks{E-mail: elismar.oliveira@ufrgs.br}}
\author[1]{Rafael Rig\~ao Souza\thanks{E-mail: rafars@mat.ufrgs.br}}
\affil[1]{Instituto de Matem\'atica e Estat\'istica, Universidade Federal do Rio Grande do Sul, Porto Alegre, Brazil}
\date{\today}
\maketitle

\begin{abstract}
An iterated function system with measures (IFSm) consists of maps $\tau_\lambda$ of a proper metric space $X$, indexed by a compact metric space $\Lambda$ and chosen at the position $x$ according to a probability $q_x$. Theorem~A extends Elton's ergodic theorem: if the maps are uniformly Lipschitz and contract on average in a truncated logarithmic sense, and the $q_x$ have positive densities, with respect to a common measure, whose logarithms are Dini continuous in $x$, uniformly in the index, then the IFSm has a unique invariant probability $\mu$, almost every trajectory equidistributes with respect to $\mu$ from every starting point, and the transition probabilities converge weakly to $\mu$. Uniqueness is a conclusion, obtained together with the pathwise statement; for finitely many maps we recover Elton's theorem and the uniqueness theorem of Barnsley--Demko--Elton--Geronimo. Expanding maps are allowed. For H\"older log-densities with bounded oscillation this also follows, with an exponential rate, from work of Kapica--\'Sl\eog czka and Shirikyan; our method needs no rate and covers Dini, non-H\"older dependence and unbounded oscillation. On non-compact spaces, where the pathwise statement does not follow from uniqueness, it is, to our knowledge, new for Dini, non-H\"older dependence. When the IFS restricted to the common support of the $q_x$ is eventually contractive, every invariant probability has support exactly its attractor, and from every starting point almost every trajectory accumulates exactly on it (chaos game, Theorem~B), without uniqueness or regularity of $x\mapsto q_x$ beyond continuity. For generalized IFS with place-dependent probabilities, sampling the frozen variables from a Hutchinson measure $\mu_\mS$ gives an IFSm whose unique invariant measure is $\mu_\mS$; this yields an ergodic theorem and a chaos game (Theorem~C) and answers two questions of the first author.
\end{abstract}

\vspace{0.4cm}


\tableofcontents

\section{Introduction}\label{sec:intro}

The question behind this paper is the following: under which conditions does a Markov chain generated by the random iteration of a family of maps, chosen according to probabilities which depend on the current position, have a unique stationary distribution $\mu$ such that, from \emph{every} starting point, and not only from $\mu$-almost every one, the ergodic averages converge almost surely to the corresponding $\mu$-averages? This is the property on which the chaos game algorithm relies; for finitely many maps it is the content of Elton's ergodic theorem \cite{Elt87}, combined with the uniqueness result of \cite{BDEG88}, which we now recall.

Let $(X,d)$ be a metric space in which closed bounded sets are compact\footnote{The abstract of \cite{Elt87} speaks of a ``locally compact metric space''. The standing assumption in the body of \cite{Elt87} (first line of the Introduction), which is also the setting of \cite{BDEG88} used there for the existence and uniqueness of the stationary distribution, is that sets of finite diameter are relatively compact, i.e.\ that $X$ is proper; see also \cite[Section 4]{Ste02}. Local compactness alone is not enough, see Remark~\ref{rem:breiman}(3).}, and let $\tau_1,\dots,\tau_N:X\to X$ be Lipschitz maps. Given continuous weights $p_i:X\to[0,1]$ with $\sum_ip_i\equiv1$, the associated random iteration (the \emph{chaos game}) produces, from an initial point $Z_0=x$, a random trajectory $Z_n=\tau_{i_n}(Z_{n-1})$, where the symbol $i_n$ is chosen with probability $p_{i_n}(Z_{n-1})$. In his celebrated paper~\cite{Elt87}, Elton proved that, if the system contracts on average in the logarithmic sense,
\begin{equation}\label{eq:Elton-contraction}
\prod_{i=1}^{N}d(\tau_ix,\tau_iy)^{p_i(x)}\le r\,d(x,y),\qquad x,y\in X,\quad 0<r<1,
\end{equation}
the probabilities are bounded away from zero, $p_i\ge\delta>0$, and their moduli of continuity satisfy Dini's condition, then for \emph{every} starting point $x$ and almost every trajectory,
\[
\frac1n\sum_{k=0}^{n-1}f(Z_k)\longrightarrow\int_Xf\,d\mu\qquad\text{for all bounded continuous }f,
\]
where $\mu$ is the unique stationary distribution of the process, whose existence and uniqueness had been established in \cite{BDEG88,BE88}. Birkhoff's theorem gives this convergence only for $\mu$-almost every starting point, which is not enough in practice, since one does not know how to sample from $\mu$; Elton's theorem is the theoretical foundation of the chaos game algorithm \cite{Bar88,BV11}.

When the phase space is \emph{compact}, a classical theorem of Breiman \cite{Bre60} (see also \cite{FK83}, the remark after Corollary~1 in \cite{Elt87}, and \cite[Remark 15]{Ste02}) states that, for any Feller Markov chain with a unique stationary distribution, the strong law of large numbers holds for continuous functions and every starting point. Thus, on compact spaces, the whole difficulty lies in the uniqueness of the stationary distribution. On non-compact spaces this is no longer true: there are Feller chains, and even e-chains, on locally compact spaces with a unique stationary distribution for which the strong law fails \cite{CS26}; by \cite[Remark~6]{CS26}, the example of Czudek and Szarek can be transported by a homeomorphism to the proper space $[0,\infty)$ (see Example~\ref{ex:breiman}). This is the situation where Elton's argument is indispensable.

When the probabilities do not depend on the position, Elton's theorem was extended to infinitely many maps indexed by a compact set in \cite{ORK05}, by means of Banach limits (following \cite{FM98}; see \cite{MV25} for a correction of that argument) and to weakly hyperbolic systems in \cite{AJS16}, through the skew
product and Birkhoff’s theorem. We refer to \cite{Ste12} for a survey on average contractive IFS.

In \cite{OS26} (see also \cite{BOS23}) we developed the Hutchinson--Barnsley theory for \emph{iterated function systems with measures} (IFSm): $\mR=(X,\tau,q)$, where $\tau:\Lambda\times X\to X$ is continuous, $\Lambda$ is a compact metric space of indices and $q:X\to\mP(\Lambda)$, $x\mapsto q_x$, is a continuous family of probabilities. At the position $x$, the index $\lambda$ of the next map is chosen according to $q_x$. This framework contains finitely many maps with place-dependent probabilities ($\Lambda=\{1,\dots,N\}$, $q_x=\sum_ip_i(x)\delta_i$), compact families of maps with a fixed probability ($q_x\equiv q$, see \cite{Men98,Lew93,Ste02,MN24}), and Gibbs families $dq_x(\lambda)=e^{A(\lambda,x)}d\nu(\lambda)$ arising in thermodynamic formalism \cite{LMMS15,MO17,MO25}. State-dependent probabilities also appear in applications, see for instance \cite{LMMP25}. In \cite{OS26} we proved, for compact $X$, under Lipschitz contraction of the maps and Lipschitz dependence of $x\mapsto q_x$ in the Monge--Kantorovich distance (with a smallness condition), that there is a unique attracting invariant measure, whose support is the attractor of the IFS. The ergodic theorem was left open in \cite[Introduction]{OS26}.

\subsection*{Main results}

\paragraph{Theorem A: Elton's theorem for IFSm.} Our main result extends Elton's theorem to IFSm on proper metric spaces. Its proof follows Elton's three steps:
\begin{enumerate}[label=(\roman*)]
\item the stationary Markov chain is ergodic when the stationary distribution is extremal; hence Birkhoff's theorem gives the result for $\mu$-almost every starting point;
\item along almost every random trajectory, the trajectories issued from two different points and driven by the same sequence of maps approach each other exponentially fast (martingale argument);
\item the laws $P_x$ and $P_y$ of the random sequences of indices, started at $x$ and at $y$, are equivalent; this transfers the conclusion from one good point to every point.
\end{enumerate}
Step (iii) is trivial when $q_x$ does not depend on $x$ (then $P_x=P_y=q^{\otimes\N}$); it is where Elton needs the Dini continuity of the $p_i$, together with $p_i\ge\delta$ (the lower bound $p_i\ge\delta$ is also used in step~(ii), see Proposition~\ref{prop:E1}(d)). The natural continuous analogue of these assumptions is that every $q_x$ has a positive density $g(x,\cdot)$ with respect to a common reference measure $\nu$ on $\Lambda$, and that $\log g(x,\lambda)$ is Dini continuous in $x$, uniformly in $\lambda$. Step (ii) requires a truncated version of~\eqref{eq:Elton-contraction}; we isolate the condition used in this step (hypothesis \ref{E1}, which under \ref{E0} is equivalent to a contraction on average of a power $d^\theta$ of the distance, Remark~\ref{rem:E1equiv}), show by an example that the truncation cannot simply be dropped (Remark~\ref{rem:hyp}(2)), and show that it follows from Elton's condition, from contraction on average, and from other natural conditions. On a non-compact space the existence of an invariant measure is part of the problem; we obtain it from a Lyapunov function $d(x,x_*)^\theta$ which is a consequence of \ref{E1}.

\begin{theoremA}[Theorem~\ref{thm:A}]
Let $\mR=(X,\tau,q)$ be an IFSm on a proper metric space such that the maps $\tau_\lambda$ are uniformly Lipschitz \ref{E0}, the system contracts on average in the truncated logarithmic sense \ref{E1}, and $dq_x=g(x,\cdot)\,d\nu$ with $\log g$ Dini continuous in $x$ \ref{E2}. Then $\mR$ has a unique invariant probability $\mu$, which has a finite moment of some positive order, and, for every $x\in X$ and $P_x$-almost every $\om\in\Lambda^\N$,
\[
\frac1n\sum_{k=0}^{n-1}f\big(\taun{k}(x)\big)\longrightarrow\int_Xf\,d\mu\qquad\text{for every bounded continuous }f,
\]
where $\taun{0}=\mathrm{id}$ and $\taun{k}=\tau_{\om_k}\circ\cdots\circ\tau_{\om_1}$ (so that the sum starts at $x$).
\end{theoremA}

Moreover, $T_q^n\delta_x\to\mu$ weakly for every $x\in X$ (Corollary~\ref{cor:KuS}); this follows from Lemmas~\ref{lem:contraction} and \ref{lem:abscont} and the generalized coupling criterion of Kulik and Scheutzow \cite[Corollary~4]{KuS18}.

Theorem~A contains Elton's theorem, together with the existence and uniqueness of the stationary distribution under his hypotheses \cite{BDEG88} (finite $\Lambda$; see \cite[Theorem 6]{Ste02}). In \cite{Elt87} the existence and the uniqueness of the stationary distribution are taken from \cite{BDEG88}; here they are conclusions of the argument: the existence follows from the Lyapunov function, and steps (i)--(iii) show that every invariant probability coincides with an extremal one, so that the uniqueness and the strong law from every starting point are obtained simultaneously. In particular, under Elton's hypotheses, the proof of Theorem~A gives the uniqueness of the stationary distribution without using \cite{BDEG88}. Uniqueness results for place-dependent random iterations, surveyed in \cite{Ste02}, concern finitely many maps; uncountable families of maps appear there only with place-independent probabilities \cite[Section 2]{Ste02}. For an arbitrary index set and place-dependent probabilities on a Polish space, Kapica and \'Sl\eog czka \cite[Proposition~3.1]{KS20} proved the existence, uniqueness and exponential attractivity, in the Fortet--Mourier metric, of the invariant measure under a contraction on average, a drift bound, a H\"older condition on $x\mapsto q_x$ in total variation and a uniform overlap condition (hypotheses B1--B4 there). As observed in \cite[Section~1]{KS20}, this exponential convergence allows one to apply the strong law of large numbers of Shirikyan \cite[Theorem~2.1]{Shi03} (stated there on Hilbert spaces; a version on Polish spaces is \cite[Theorem~2]{HS16}, and the short argument needed here is reproduced in Remark~\ref{rem:KSroute}), which gives, for every starting point $x$ and every bounded Lipschitz function $f$, the almost sure convergence of $\frac1n\sum_{k<n}f(Z^x_k)$ to $\int f\,d\mu$; see also \cite{KS18}. These results cover part of our setting: if \ref{E0}--\ref{E2} hold with a H\"older modulus $\vp$ and the ratios $g(y,\cdot)/g(x,\cdot)$ are bounded below uniformly in $x,y$ (for instance if $X$ is compact, and also in Example~\ref{ex:beyondOS} and in the first part of Example~\ref{ex:affine}), then B1--B4 hold for the metric $d^\theta$ of Lemma~\ref{lem:power} (B3 follows from Remark~\ref{rem:hyp}(3), and B4 from Lemma~\ref{lem:power}, Markov's inequality and the bound on the ratios). In that subclass \cite[Proposition~3.1]{KS20} yields the uniqueness of $\mu$ (its attractivity holds for every initial law), and Shirikyan's strong law, applied to a countable family of bounded Lipschitz functions which is dense in $C_c(X)$ (Lemma~\ref{lem:vague}), yields the pathwise statement of Theorem~\ref{thm:A}(b); thus, when $\vp$ is bounded and H\"older, all the conclusions of Theorem~A are consequences of known results, and \cite{KS20} even gives an exponential rate in Corollary~\ref{cor:KuS} (Remark~\ref{rem:KSroute}). Outside this subclass \cite[Proposition~3.1]{KS20} need not apply: B3 can fail for Dini moduli which are not H\"older for any power of the metric (it fails in Remark~\ref{rem:hyp}(4)), and B4 may fail on non-compact spaces when $\vp$ is unbounded (for two contractions of $\R$ chosen with the logistic weights $(1+e^{\mp x})^{-1}$, the overlap $(q_x\wedge q_{-x})(\Lambda)$ tends to $0$ as $x\to\infty$). For a H\"older but unbounded modulus, the general Theorem~2.1 of \cite{KS20}, in which the contracting part of the coupling only acts on a region $F\ne X^2$, might still apply; we have not been able to decide this (Remark~\ref{rem:KSroute}). For uniformly contracting maps on a compact space, Lager\aa s and Stenflo \cite[Theorem~1 and Corollary~2]{LS05} obtained uniqueness under a condition on the modulus of continuity of $x\mapsto q_x$ in total variation which is weaker than Dini's (condition~(12) there), and, under Dini's condition, the rate $O(1/n)$ in the Monge--Kantorovich distance together with a central limit theorem for H\"older functions with exponent $>\frac12$; their Theorem~1 applies to IFSm through the coupling which uses the same index with probability $(q_x\wedge q_y)(\Lambda)$, and, combined with Breiman's theorem, it gives the conclusions of Theorem~A in that setting. For Dini moduli which are not H\"older, uniqueness was obtained by Hille, Horbacz and Szarek \cite[Theorem~4.5]{HHS16} for a class of random iterations on Banach spaces indexed by an interval, under a contraction on average of the distance itself; this covers the uniqueness in Example~\ref{ex:DF}, where, $X$ being compact, the strong law then follows from Breiman's theorem, but it gives neither the strong law from every starting point on non-compact spaces nor the convergence of $T_q^n\delta_x$. The case in which Theorem~A is, to our knowledge, new is that of Dini moduli which are not H\"older, either on non-compact spaces, where the strong law from every starting point does not follow from uniqueness (Example~\ref{ex:affine}, second part), or, on compact spaces, for maps which contract only on average in the logarithmic sense (some of them may be expanding, or equal to the identity), outside the framework of \cite{HHS16}. For average contractions, rates of convergence under Dini's condition seem to be unknown \cite[Section~1]{LS05}, and exponential rates are not expected in general, whereas Elton's method, which uses no rate, still applies: in Lemma~\ref{lem:abscont} the regularity of $\log g$ enters only through the sums $\sum_k\vp(r_1^kt)$, whose finiteness is equivalent to Dini's condition (Lemma~\ref{lem:dini}). Thus the hypotheses of Theorem~A and of the coupling results are not comparable: Theorem~A requires a proper space, a compact index space and mutually equivalent laws $q_x$, but allows Dini moduli and unbounded oscillation; where both apply, the coupling results give in addition an exponential rate. Two further lines of work are close to Theorem~A. Werner's contractive Markov systems \cite{Wer05} (finitely many maps acting on the pieces of an open partition of a locally compact space) have a unique invariant measure when the system is contractive on average and the probabilities are Dini continuous and bounded away from zero, which extends \cite{BDEG88}; following Johansson and \"Oberg \cite{JO03}, square summable variations suffice in \cite{WerII}. Ladjimi and Peign\'e \cite[Theorem~2.3]{LP17} consider random Lipschitz maps of a compact space whose law $\mu_x$ depends on the position; under a contraction on average of a power of the distance (equivalent to \ref{E1} under \ref{E0}, Remark~\ref{rem:E1equiv}), a H\"older dependence of $\mu_x$ in total variation and a minorization $\mu_x\ge\delta\mu$ (with a contracting sequence in the semigroup generated by $\supp\mu$), they obtain uniqueness and geometric convergence by quasi-compactness of the transition operator on H\"older spaces, and they apply it to the Diaconis--Freedman chain \cite{LP17,LP19} (see Example~\ref{ex:DF}). In the terminology of Iosifescu and Grigorescu \cite{IG90}, an IFSm is a random system with complete connections (Section~\ref{sec:prelim}). Lemmas~\ref{lem:contraction} and \ref{lem:abscont} also allow one to apply the asymptotic coupling criterion of Hairer, Mattingly and Scheutzow \cite[Theorem~1.1]{HMS11}, which gives an alternative proof of the uniqueness of $\mu$ (Remark~\ref{rem:HMS}). Theorem~A is not covered by \cite{OS26}, since no Lipschitz dependence of $q_x$ on $x$ and no smallness condition are required, and some maps may be expanding (Examples~\ref{ex:affine} and \ref{ex:beyondOS}). Some regularity of $x\mapsto q_x$ beyond continuity is unavoidable: by a construction of Bramson and Kalikow \cite{BK93}, there are two affine contractions of $[0,1]$ with strictly positive continuous probabilities and more than one invariant measure \cite{Ste01} (Example~\ref{ex:BK}).

\paragraph{Theorem B: support and chaos game.} If all the $q_x$ have the same support $\Lambda_0$ and the IFS $(\tau_\lambda)_{\lambda\in\Lambda_0}$ is eventually contractive, then the support of every invariant probability is exactly the attractor $A_0$ of this IFS, and almost every random trajectory accumulates exactly on $A_0$ (chaos game), from every starting point; no ergodic theorem and no uniqueness of the invariant measure are needed (Remark~\ref{rem:chaosnoET}). This generalizes \cite[Theorem~7.1]{OS26} to proper spaces, to $q_x$ without full support, and to laws $q_x$ with no regularity beyond continuity (the proof in \cite{OS26} uses further hypotheses of that paper, among them the Lipschitz dependence of $x\mapsto q_x$ in the Monge--Kantorovich distance, to obtain uniqueness). Under these hypotheses an invariant probability always exists, even if $X$ is not compact and no contraction on average holds. For finitely many maps, the chaos game theorem of Barnsley and Vince \cite[Theorem~1]{BV11} holds on proper complete spaces for random index sequences whose conditional probabilities are bounded below, and Arbieto, Junqueira and Santiago \cite[Theorem~6]{AJS16} extended it to compact index spaces with i.i.d.\ indices distributed according to a ``fair'' probability (one giving uniformly positive mass to balls of a given radius); Theorem~\ref{thm:C}(c) allows place-dependent laws $q_x$ with a common support, under the eventual contractivity condition CP1 of Section~\ref{subsec:support}.

\paragraph{Theorem C: GIFS.} A \emph{generalized iterated function system} (GIFS) \cite{MM08} is a family of maps $\phi_j:X^m\to X$; here we allow place-dependent probabilities $p_j:X^m\to[0,1]$ \cite{Mic14}. A GIFS is not a dynamical object, since a single point cannot be iterated. Two dynamical approaches exist in the literature. The extended (delay) IFS $(x_1,\dots,x_m)\mapsto(x_2,\dots,x_m,\phi_j(x_1,\dots,x_m))$ of \cite{Oli17} satisfies an ergodic theorem, but its limit is the \emph{projected} Hutchinson measure $\mu_\alpha$, which in general differs from the Hutchinson measure $\mu_\mS$ of the GIFS and may be supported on a proper subset of the attractor \cite[Example~11, Remark~24 and the discussion before Theorem~25]{Oli17}. The chaos game of \cite{JMS16} draws the attractor $A_\mS$ through a tree of previously computed points, without measure-theoretic information; see also \cite{dCOS20} for a deterministic approximation of $\mu_\mS$ and \cite{GK22} for the convergence of the measure iterates in the case of constant probabilities. In \cite{Oli23} the first author introduced the infinite IFS $x\mapsto\phi_j(x,b_2,\dots,b_m)$ induced by a probability on the frozen variables $b=(b_2,\dots,b_m)$, and asked whether these systems satisfy an ergodic theorem and a chaos game \cite[Section 4.3]{Oli23}. With place-dependent probabilities they are IFSm, and we show that, when the frozen variables are sampled from a Hutchinson measure $\mu_\mS$, the resulting Markov chain has $\mu_\mS$ as its \emph{unique} invariant measure (we obtain this from Theorem~A; the hypotheses of \cite{OS26} need not hold here, see Remark~\ref{rem:OSnotsuited}). The uniqueness is also available from earlier results in several cases: when the $p_j$ are constant, the uniqueness and the ergodic theorem also follow from \cite[Lemma~3.18, Proposition~3.17 and Theorem~3.23]{Oli23} and Breiman's theorem, and the chaos game from \cite[Theorem~6]{AJS16}; when the $p_j$ are H\"older continuous, the uniqueness also follows from \cite[Proposition~3.1]{KS20}; and, since the induced systems consist of uniform contractions of a compact space, for Dini weights it can also be derived from \cite[Theorem~1]{LS05} through the coupling described above (see the discussion after Theorem~\ref{thm:D}). Consequently, the random iteration $x_k=\phi_{j_k}(x_{k-1},b^k)$, where, conditionally on the past, $b^k$ is a sample of $\mu_\mS^{\otimes(m-1)}$ and $j_k=j$ with probability $p_j(x_{k-1},b^k)$ (see \eqref{eq:gifschaos} for the precise formulation), equidistributes with respect to $\mu_\mS$ for every starting point, and, if the maps $\phi_j$ are contractions of $X^m$ for the maximum metric, it accumulates exactly on $A_\mS$. We also answer both questions of \cite[Section~4.3]{Oli23} (Theorem~\ref{thm:D}(d) and Proposition~\ref{prop:diagonal}).

\paragraph{Contributions and closest precedents.} We summarize what is new, and what was known before, in each part of the paper. The paper may also be read as a bridge between two literatures which rarely cite each other: the IFS literature around Elton's theorem \cite{Elt87,BDEG88,BV11,Ste02} and the coupling approach to Markov chains \cite{HMS11,KS20,HS16,KuS18}.
\begin{itemize}
\item \emph{Theorem~A} (uniqueness and the strong law of large numbers from every starting point). For finitely many maps it is Elton's theorem \cite{Elt87,BDEG88}; for H\"older weights with a uniform overlap it follows from \cite[Proposition~3.1]{KS20} and \cite[Theorem~2.1]{Shi03}; on compact spaces with H\"older weights and a minorization, uniqueness is in \cite[Theorem~2.3]{LP17}. When $\vp$ is bounded and H\"older, all the conclusions of Theorem~A follow from these results (Remark~\ref{rem:KSroute}). For uniformly contracting maps on compact spaces, uniqueness under a condition weaker than Dini's, and, under Dini's condition, the rate $O(1/n)$, is in \cite{LS05}. New is the case of Dini densities which are not H\"older, in two situations: on non-compact spaces, the strong law from every starting point (Example~\ref{ex:affine}, second part); and, on compact spaces, for maps which contract only on average, uniqueness together with the strong law, outside the framework of \cite[Theorem~4.5]{HHS16} (which gives uniqueness, e.g.\ in Example~\ref{ex:DF}); weights of this kind are given in Remark~\ref{rem:hyp}(4). A H\"older but unbounded modulus on a non-compact space is not covered by \cite[Proposition~3.1]{KS20}, but we do not know whether it is covered by \cite[Theorem~2.1]{KS20}.
\item \emph{Corollary~\ref{cor:KuS}} (convergence of $T_q^n\delta_x$ for every $x$), obtained from our two lemmas and \cite[Corollary~4]{KuS18}. Precedents: \cite[Theorem~2.1]{BDEG88} (Elton's setting), \cite[Theorem~1.1]{FL99} (finitely many uniform contractions of a compact space, Dini weights) and, with an exponential rate, \cite[Proposition~3.1]{KS20} under the condition (H) of Remark~\ref{rem:KSroute}. New: compact families of maps contracting only on average, on proper spaces, with Dini densities which are not H\"older (Remark~\ref{rem:FL}).
\item \emph{Theorem~B} (support and chaos game). Precedents: \cite[Theorem~1]{BV11} (finitely many maps), \cite[Theorem~6]{AJS16} (compact index spaces, i.i.d.\ indices), \cite[Theorem~7.1]{OS26} (compact $X$, full support). New: place-dependent laws with a common support on proper spaces, and the existence of invariant measures under CP1 alone; the chaos game holds without uniqueness of the invariant measure and without the ergodic theorem, and it is independent of the regularity of $x\mapsto q_x$ beyond continuity. Neither \cite{KS20} nor \cite{HS16} deals with attractors.
\item \emph{Theorem~C} (GIFS). For constant probabilities, parts (a)--(c) can be assembled from \cite{Oli23}, Breiman's theorem and \cite{AJS16}; for H\"older weights, part (a) also follows from \cite{KS20}, and for Dini weights from \cite[Theorem~1]{LS05} (see the discussion after Theorem~\ref{thm:D}). New: the identification of the limit with the Hutchinson measure $\mu_\mS$ in the place-dependent case; the chaos game for $A_\mS$ driven by the induced IFSm with place-dependent probabilities (part (c)); and the answers to the questions of \cite[Section~4.3]{Oli23} (Proposition~\ref{prop:diagonal}, Theorem~\ref{thm:D}(d)).
\end{itemize}
Table~\ref{tab:comparison} compares the hypotheses and conclusions of Theorem~A with those of the closest results for place-dependent random iterations. Two further points may motivate the setting: an IFSm satisfying \ref{E2} cannot in general be rewritten as an IFS with a fixed probability by continuous maps (Proposition~\ref{prop:nonreduction}), and the natural rewriting through quantile functions destroys the contraction (Remark~\ref{rem:quantile}); and the Doob transform of a transfer operator of an IFS with a Dini potential is an IFSm satisfying \ref{E2}, provided the transfer operator has a positive eigenfunction with Dini logarithm (Example~\ref{ex:gibbs}), which connects Theorem~A with the thermodynamic formalism of IFS \cite{BOS23,MO25}.

\begin{table}[ht]
\centering\footnotesize
\begin{tabular}{@{}>{\raggedright\arraybackslash}p{2.7cm}>{\raggedright\arraybackslash}p{1.5cm}>{\raggedright\arraybackslash}p{3.3cm}>{\raggedright\arraybackslash}p{3.3cm}>{\raggedright\arraybackslash}p{3.3cm}@{}}
\toprule
 & space $X$ & maps & dependence of the law on $x$ & conclusion\\
\midrule
Elton \cite{Elt87}, \cite{BDEG88} & proper & finitely many; log-contraction on average & $p_i\ge\delta$, Dini moduli & uniqueness and attractivity \cite{BDEG88}; SLLN from every $x$ \cite{Elt87}\\
Werner \cite{Wer05,WerII} & locally compact & finitely many, on an open partition; contraction on average & bounded below; Dini \cite{Wer05}, square summable variation \cite{WerII} & uniqueness\\
Kapica--\'Sl\eog czka \cite{KS20} with Shirikyan \cite{Shi03} & Polish & arbitrary index set; contraction on average, drift & H\"older in total variation; uniform overlap & uniqueness, exponential attractivity; SLLN from every $x$ (bounded Lipschitz $f$)\\
Lager\aa s--Stenflo \cite{LS05} & compact & uniform contractions & total variation modulus satisfying \cite[(12)]{LS05}, weaker than Dini & uniqueness; under Dini, rate $O(1/n)$ and CLT (H\"older, exp.\ $>\frac12$)\\
Ladjimi--Peign\'e \cite{LP17} & compact & Lipschitz; contraction on average of $d^\alpha$ & H\"older in total variation; minorization $\mu_x\ge\delta\mu$ & uniqueness, geometric convergence on H\"older functions\\
Our previous work \cite{OS26} & compact & compact family; Lipschitz & Lipschitz in $\dMK$, smallness condition & uniqueness, attractivity, support\\
Theorem A & proper & compact family; uniformly Lipschitz, truncated log-contraction on average & densities, $\log g$ Dini in $x$ & uniqueness; SLLN from every $x$; $T_q^n\delta_x\to\mu$\\
\bottomrule
\end{tabular}
\caption{Theorem~A and the closest results for random iterations with place-dependent laws (SLLN: strong law of large numbers for bounded continuous functions, unless otherwise stated).}\label{tab:comparison}
\end{table}

\paragraph{Organization of the paper.} Section~\ref{sec:prelim} recalls the IFSm framework, constructs the path measures $P_x$ and collects the probabilistic tools. Section~\ref{sec:results} contains the hypotheses and the statements of the main results. Section~\ref{sec:sufficient} gives verifiable sufficient conditions for the hypotheses. Sections~\ref{sec:proofA} and \ref{sec:proofC} contain the proofs of Theorems~A and B, respectively. Section~\ref{sec:examples} contains examples. The application to GIFS is developed in Section~\ref{sec:gifs}.

\section{Preliminaries}\label{sec:prelim}

\subsection{Notation and terminology}\label{subsec:terminology}

For the convenience of the reader, we recall the meaning of some notions which are used throughout the paper.

\paragraph{Metric spaces and measures.}
\begin{itemize}
\item A metric space $X$ is \emph{proper} if every closed bounded subset of $X$ is compact (Heine--Borel property). A proper space is complete, separable, locally compact and $\sigma$-compact. A metric space is \emph{Polish} if it is separable and complete (or, more generally, homeomorphic to such a space).
\item For a Borel probability $\mu$, the \emph{support} $\supp\mu$ is the smallest closed set of full measure, i.e.\ the set of points all of whose neighbourhoods have positive measure.
\item A sequence $\mu_n\in\mP(Y)$ \emph{converges weakly} to $\mu$ if $\int f\,d\mu_n\to\int f\,d\mu$ for every bounded continuous $f$. A family $\mathcal M\subseteq\mP(Y)$ is \emph{tight} if for every $\ve>0$ there is a compact $K$ with $\mu(K)>1-\ve$ for all $\mu\in\mathcal M$. \emph{Prokhorov's theorem}: on a Polish space, a family is relatively compact for the weak topology if and only if it is tight. The \emph{portmanteau theorem}: $\mu_n\to\mu$ weakly if and only if $\liminf_n\mu_n(U)\ge\mu(U)$ for all open $U$, and then $\mu_n(A)\to\mu(A)$ for every Borel $A$ with $\mu(\partial A)=0$ \cite[Theorem 2.1]{Bil99}.
\item A measure $\mu$ is \emph{absolutely continuous} with respect to $\eta$, written $\mu\ll\eta$, if $\eta(A)=0$ implies $\mu(A)=0$; by the Radon--Nikodym theorem it then has a density $d\mu/d\eta$. Two measures are \emph{equivalent}, $\mu\sim\eta$, if $\mu\ll\eta$ and $\eta\ll\mu$, and \emph{mutually singular}, $\mu\perp\eta$, if they are concentrated on disjoint sets. The \emph{total variation distance} of two probabilities with densities $g_1,g_2$ with respect to a common measure $\nu$ is $\|\mu_1-\mu_2\|_{TV}=\int|g_1-g_2|\,d\nu$.
\item A family of functions $(\ell_i)$ is \emph{uniformly integrable} with respect to probabilities $(q_i)$ if $\sup_i\int_{\{|\ell_i|>K\}}|\ell_i|\,dq_i\to0$ as $K\to\infty$.
\item A \emph{modulus of continuity} is a nondecreasing function $\vp:[0,\infty)\to[0,\infty)$ with $\vp(t)\to0$ as $t\to0$; a function $f$ admits the modulus $\vp$ if $|f(x)-f(y)|\le\vp(d(x,y))$. The modulus is \emph{Dini} if $\int_0^1\vp(t)/t\,dt<\infty$; H\"older moduli $Ct^\alpha$, $\alpha>0$, are Dini.
\item $\mK^*(X)$ is the set of nonempty compact subsets of $X$, with the \emph{Hausdorff distance} $h(A,B)=\max\{\sup_{a\in A}d(a,B),\sup_{b\in B}d(b,A)\}$. It is complete when $X$ is complete.
\item A point $\mu$ of a convex set $\mathcal C$ is \emph{extreme} if it is not a nontrivial convex combination $t\mu_1+(1-t)\mu_2$, $t\in(0,1)$, of two distinct points of $\mathcal C$. The \emph{Krein--Milman theorem}: a nonempty compact convex subset of a locally convex Hausdorff space has extreme points and is the closed convex hull of them \cite[Theorem 3.23]{Rud91}. The \emph{Schauder--Tychonoff theorem}: a continuous self-map of such a set has a fixed point \cite{GD03}.
\end{itemize}

\paragraph{Markov chains.}
\begin{itemize}
\item A \emph{transition kernel} on $X$ is a map $p(x,A)$ which is a probability in $A$ for each $x$ and measurable in $x$ for each Borel $A$. A \emph{Markov chain} with kernel $p$ is a process $(Z_n)$ with $\PP(Z_{n+1}\in A\mid Z_0,\dots,Z_n)=p(Z_n,A)$. A probability $\mu$ is \emph{stationary} (or \emph{invariant}) if $\int p(x,A)\,d\mu(x)=\mu(A)$ for all $A$; then the chain started with law $\mu$ is a stationary process.
\item The chain (or its kernel) is \emph{Feller} if $x\mapsto\int f(z)\,p(x,dz)$ is continuous for every bounded continuous $f$. It is an \emph{e-chain} if, for every $f\in C_c(X)$, the functions $x\mapsto\E_x f(Z_n)$, $n\ge0$, are equicontinuous on compact sets.
\item Let $\Theta$ be the shift on $X^{\N_0}$. A Borel set $A\subseteq X^{\N_0}$ is \emph{invariant} if $\Theta^{-1}A=A$. A stationary process is \emph{ergodic} if every invariant set has probability $0$ or $1$. \emph{Birkhoff's ergodic theorem}: for an ergodic stationary process and an integrable $F$, $\frac1n\sum_{k<n}F\circ\Theta^k\to\E F$ almost surely \cite[Theorem 1.14]{Wal82}.
\item For a function $f$ on $X$, the \emph{Birkhoff sums} along a trajectory $(Z_k)$ are $\bS_nf=\sum_{k=0}^{n-1}f(Z_k)$, and $\frac1n\bS_nf$ are the \emph{Birkhoff} (or \emph{ergodic}) \emph{averages}; see \eqref{eq:birkhoffsums} for the precise notation used for IFSm.
\item A \emph{Lyapunov} (or \emph{drift}) \emph{function} for a kernel is a function $V\ge0$ such that $\int V(z)\,p(x,dz)\le\rho V(x)+b$ for some $\rho<1$ and $b\ge0$; it prevents the chain from escaping to infinity.
\end{itemize}

\paragraph{Martingales.}
\begin{itemize}
\item A \emph{filtration} is an increasing sequence $(\mF_n)$ of $\sigma$-algebras; $\E[\,\cdot\mid\mF_n]$ denotes conditional expectation. A sequence $(M_n)$ of integrable random variables with $M_n$ $\mF_n$-measurable is a \emph{martingale} if $\E[M_{n+1}\mid\mF_n]=M_n$. A \emph{martingale difference sequence} is a sequence $(D_k)$ with $D_k$ $\mF_k$-measurable and $\E[D_k\mid\mF_{k-1}]=0$; its partial sums form a martingale.
\item We use three classical facts \cite[Chapters 12 and 14]{Wil91}: a martingale bounded in $L^2$ converges almost surely; \emph{L\'evy's upward theorem}: $\E[Y\mid\mF_n]\to\E[Y\mid\mF_\infty]$ almost surely and in $L^1$ for integrable $Y$ (and in $L^2$ if $Y\in L^2$); \emph{Kronecker's lemma}: if $\sum_kx_k/k$ converges, then $\frac1n\sum_{k\le n}x_k\to0$.
\end{itemize}

\subsection{IFS with measures}

Throughout, $(X,d)$ is a \emph{proper} metric space, that is, every closed bounded subset of $X$ is compact. In particular $X$ is complete, separable, locally compact and $\sigma$-compact. The index space $(\Lambda,d_\Lambda)$ is a compact metric space. We write $C_b(X)$ for the bounded continuous functions with the supremum norm, $C_c(X)$ for the continuous functions with compact support, and $\mP(Y)$ for the Borel probabilities on a metric space $Y$, endowed with the topology of weak convergence (convergence against bounded continuous functions); since $X$ and $\Lambda$ are Polish, Prokhorov's theorem applies. When $X$ is compact we write $C(X)=C_b(X)$, $D:=\diam(X)$, and use the Monge--Kantorovich distance
\[
\dMK(\mu,\eta)=\sup\Big\{\int f\,d\mu-\int f\,d\eta:\ f\in\lip_1(X)\Big\},
\]
which metrizes the weak topology of $\mP(X)$. Here $\lip(f)\in[0,\infty]$ denotes the Lipschitz constant of $f$ and $\lip_c(X)=\{f:\lip(f)\le c\}$.

\begin{definition}[{\cite[Definitions 2.1, 2.4, 2.6, 2.7]{OS26}}]\label{def:IFSm}
An \emph{IFS with measures} (IFSm) is a triple $\mR=(X,\tau,q)$ where $\tau:\Lambda\times X\to X$, $(\lambda,x)\mapsto\tau_\lambda(x)$, is continuous and $q:X\to\mP(\Lambda)$, $x\mapsto q_x$, is continuous. Its \emph{transfer operator} $B_q$ and its \emph{Markov operator} $T_q:\mP(X)\to\mP(X)$ are defined by
\[
B_q(f)(x)=\int_\Lambda f(\tau_\lambda x)\,dq_x(\lambda),\qquad\int_Xf\,dT_q(\mu)=\int_XB_q(f)\,d\mu ,
\]
for $f$ bounded and Borel or nonnegative and Borel. A probability $\mu$ is \emph{invariant} if $T_q\mu=\mu$. We denote by $\mI(\mR)$ the set of invariant probabilities.
\end{definition}

In \cite{OS26} the space $X$ is compact; Definition~\ref{def:IFSm} makes sense verbatim for proper spaces. In the terminology of \cite{IG90}, an IFSm is a random system with complete connections whose set of states is $X$, whose set of events is $\Lambda$, whose transition function is $u(x,\lambda)=\tau_\lambda(x)$ and whose transition probability is $P(x,\cdot)=q_x$; the Markov chain $(Z_n)$ constructed below is the associated Markov chain of states.

\begin{lemma}\label{lem:feller}
For every IFSm:
\begin{enumerate}[label=(\alph*)]
\item $B_q$ maps $C_b(X)$ into $C_b(X)$ (Feller property), and $T_q$ is affine and continuous on $\mP(X)$; consequently $\mI(\mR)$ is convex and closed;
\item if $X$ is compact, $\mI(\mR)$ is nonempty and compact.
\end{enumerate}
\end{lemma}
\begin{proof}
(a) Let $f\in C_b(X)$, $x\in X$ and $y\in B(x,1)$. Then
\[
|B_qf(y)-B_qf(x)|\le\sup_{\lambda\in\Lambda}|f(\tau_\lambda y)-f(\tau_\lambda x)|+\Big|\int_\Lambda f(\tau_\lambda x)\,dq_y(\lambda)-\int_\Lambda f(\tau_\lambda x)\,dq_x(\lambda)\Big| .
\]
The set $\Lambda\times\overline{B(x,1)}$ is compact, so $\tau$ is uniformly continuous on it and its image $K$ is compact; since $f$ is uniformly continuous on $K$, the first term goes to zero as $y\to x$. The second term goes to zero because $\lambda\mapsto f(\tau_\lambda x)$ is bounded and continuous and $q_y\to q_x$ weakly. Hence $B_qf\in C_b(X)$. If $\mu_k\to\mu$ weakly, then $\int f\,dT_q\mu_k=\int B_qf\,d\mu_k\to\int B_qf\,d\mu=\int f\,dT_q\mu$ for $f\in C_b(X)$, so $T_q$ is continuous; it is clearly affine.

(b) $\mI(\mR)$ is closed in the compact space $\mP(X)$. To see that it is nonempty, fix $x\in X$ and let $\eta$ be a limit point of $\eta_n=\frac1n\sum_{k=0}^{n-1}T_q^k\delta_x$ (Krylov--Bogolyubov). Since $T_q\eta_n-\eta_n=\frac1n(T_q^n\delta_x-\delta_x)\to0$ and $T_q$ is continuous, $T_q\eta=\eta$.
\end{proof}

\subsection{Path space and path measures}

Let $\Om=\Lambda^\N$, with points $\om=(\om_1,\om_2,\dots)$, endowed with the product topology and its Borel $\sigma$-algebra $\mF$. Let $\mF_n=\sigma(\om_1,\dots,\om_n)$ and $\mF_0=\{\emptyset,\Om\}$. Let $\sigma:\Om\to\Om$ be the shift. We write
\[
\taun{0}=\mathrm{id},\qquad\taun{n}=\tau_{\om_n}\circ\tau_{\om_{n-1}}\circ\cdots\circ\tau_{\om_1},\qquad Z^x_n(\om)=\taun{n}(x).
\]
The index of the first map is $\om_1$, as in \cite{Elt87}; in \cite{OS26} it is denoted $\lambda_0$. The map $(x,\om)\mapsto Z^x_n(\om)$ is continuous on $X\times\Om$ and, for fixed $x$, $\om\mapsto Z^x_n(\om)$ is $\mF_n$-measurable.

\begin{proposition}[Path measures]\label{prop:pathmeasure}
For each $x\in X$ there is a unique probability $P_x$ on $(\Om,\mF)$ such that, for every $n\ge1$ and every bounded Borel $F:\Lambda^n\to\R$,
\begin{equation}\label{eq:iterated}
\int_\Om F(\om_1,\dots,\om_n)\,dP_x(\om)=\int_\Lambda\int_\Lambda\cdots\int_\Lambda F(\om_1,\dots,\om_n)\,dq_{Z^x_{n-1}(\om)}(\om_n)\cdots dq_{Z^x_1(\om)}(\om_2)\,dq_x(\om_1).
\end{equation}
Moreover:
\begin{enumerate}[label=(\alph*)]
\item for every $E\in\mF$ (and, more generally, every Borel $E\subseteq X\times\Om$), the map $x\mapsto P_x(E)$ (resp.\ $x\mapsto P_x(E^x)$, where $E^x=\{\om:(x,\om)\in E\}$) is Borel;
\item \textbf{(one-step Markov property)} for $n\ge0$, every measurable space $(E,\mathcal E)$, every $\mF_n$-measurable random variable $Y:\Om\to E$ and every bounded function $F:\Lambda\times E\to\R$ which is measurable for the product $\sigma$-algebra,
\[
\E_x\big[F(\om_{n+1},Y)\mid\mF_n\big]=\int_\Lambda F(\lambda,Y)\,dq_{Z^x_n}(\lambda)\quad P_x\text{-a.s.};
\]
in particular $\E_x[u(Z^x_{n+1})\mid\mF_n]=B_qu(Z^x_n)$ for $u\in C_b(X)$, and the law of $Z_n^x$ is $T_q^n\delta_x$;
\item \textbf{(Markov property)} for $n\ge0$ and $E\in\mF$, $P_x(\sigma^{-n}E\mid\mF_n)=P_{Z^x_n}(E)$ $P_x$-a.s.;
\item under $P_x$, the process $(Z^x_n)_{n\ge0}$ is a Markov chain on $X$, started at $x$, with transition kernel
\[
p(z,A)=q_z\{\lambda\in\Lambda:\tau_\lambda z\in A\},\qquad z\in X,\ A\subseteq X\text{ Borel}.
\]
\end{enumerate}
\end{proposition}
\begin{proof}
First, for each Borel $A\subseteq\Lambda$ the map $z\mapsto q_z(A)$ is Borel. Indeed, if $A$ is open, then $q_z(A)=\sup\{\int h\,dq_z:\ h\in C(\Lambda),\ 0\le h\le\mathbf 1_A\}$ is a supremum of continuous functions of $z$, hence lower semicontinuous; the class of Borel sets $A$ for which $z\mapsto q_z(A)$ is Borel is a Dynkin system containing the open sets, which form a $\pi$-system, so it contains all Borel sets. Consequently, for each $n\ge1$,
\[
\kappa_n\big((x,\om_1,\dots,\om_{n-1}),A\big):=q_{\tau_{\om_{n-1}}\circ\cdots\circ\tau_{\om_1}(x)}(A)
\]
is a probability kernel from $X\times\Lambda^{n-1}$ to $\Lambda$ (the map $(x,\om_1,\dots,\om_{n-1})\mapsto\tau_{\om_{n-1}}\circ\cdots\circ\tau_{\om_1}(x)$ is continuous). By the Ionescu-Tulcea theorem (see e.g.\ \cite[Chapter 6]{Kal02}) there is a unique probability $P_x$ on $\Om$ whose finite-dimensional marginals are given by \eqref{eq:iterated}, and $x\mapsto P_x$ is a probability kernel from $X$ to $\Om$, which gives (a) (the statement for sets $E\subseteq X\times\Om$ follows from a monotone class argument, starting from rectangles).

(b) For $G\in\mF_n$, applying \eqref{eq:iterated} with $n+1$ coordinates to $\mathbf 1_G\,F(\om_{n+1},Y)$ (where $\mathbf 1_G$ and $Y$ only depend on $\om_1,\dots,\om_n$), the innermost integral is exactly $\int F(\lambda,Y)\,dq_{Z^x_n}(\lambda)$, which is the claim (\eqref{eq:iterated} is first applied to $F=\mathbf 1_{A\times D}$, $A\subseteq\Lambda$ Borel, $D\in\mathcal E$, and then extended to bounded product-measurable $F$ by a monotone class argument). Taking $F(\lambda,z)=u(\tau_\lambda z)$ and $Y=Z^x_n$ gives $\E_x[u(Z^x_{n+1})\mid\mF_n]=B_qu(Z^x_n)$; by induction, $\E_x[u(Z^x_n)]=B_q^nu(x)=\int u\,dT_q^n\delta_x$.

(c) We must show that $\E_x[\mathbf 1_G\,\mathbf 1_{\sigma^{-n}E}]=\E_x[\mathbf 1_G\,P_{Z^x_n}(E)]$ for every $G\in\mF_n$ and $E\in\mF$ (the right-hand side is well defined by (a)). Fix $G\in\mF_n$. Both sides are finite measures in the variable $E\in\mF$, with the same total mass $P_x(G)$. By \eqref{eq:iterated} applied to $n+k$ coordinates and the identity $Z^x_{n+i}(\om)=Z^{Z^x_n(\om)}_i(\sigma^n\om)$, they coincide on the cylinder sets $E=\{\om_1\in A_1,\dots,\om_k\in A_k\}$, which form a $\pi$-system generating $\mF$; by Dynkin's $\pi$--$\lambda$ theorem they coincide on $\mF$.

(d) follows from (b) with $F(\lambda,z)=\mathbf 1_A(\tau_\lambda z)$ and $Y=Z_n^x$.
\end{proof}

For $\eta\in\mP(X)$ we denote by $m_\eta$ the probability on $X\times\Om$ given by $dm_\eta(x,\om)=d\eta(x)\,dP_x(\om)$, and by $\PP_\eta$ the law of the process $(Z^x_n(\om))_{n\ge0}$ under $m_\eta$, which is a probability on $X^{\N_0}$. By Proposition~\ref{prop:pathmeasure}, $\PP_\eta$ is the law of the Markov chain with kernel $p$ and initial distribution $\eta$; it is stationary (that is, invariant under the shift $\Theta$ of $X^{\N_0}$) if and only if $\eta\in\mI(\mR)$. We also write $\PP_x=\PP_{\delta_x}$.

For $f\in C_b(X)$, $x\in X$ and $\om\in\Om$ we denote the \emph{Birkhoff sums} by
\begin{equation}\label{eq:birkhoffsums}
\bS_nf(x,\om)=\sum_{k=0}^{n-1}f\big(Z^x_k(\om)\big),
\end{equation}
and call $\frac1n\bS_nf(x,\om)$ the \emph{ergodic} (or \emph{Birkhoff}) \emph{averages}. (We use the sans-serif letter $\bS$ to avoid confusion with the Lipschitz bound $S$ of hypothesis \ref{E0} and with the GIFS $\mS$ of Section~\ref{sec:gifs}.)

\subsection{Probabilistic tools}

We shall use the following standard facts.

\begin{lemma}[Strong law for bounded martingale differences]\label{lem:SLLN}
Let $(D_k)_{k\ge1}$ be a martingale difference sequence with respect to a filtration $(\mF_k)$ (that is, $D_k$ is $\mF_k$-measurable and $\E[D_k\mid\mF_{k-1}]=0$) with $|D_k|\le c$. Then $\frac1n\sum_{k=1}^nD_k\to0$ almost surely.
\end{lemma}
\begin{proof}
Let $Y_n=\sum_{k=1}^nD_k/k$, a martingale. For $k<l$, $\E[D_kD_l]=\E[D_k\,\E[D_l\mid\mF_{l-1}]]=0$, hence $\E[Y_n^2]=\sum_{k\le n}\E[D_k^2]/k^2\le c^2\pi^2/6$. An $L^2$-bounded martingale converges almost surely \cite[Chapter 12]{Wil91}, so $\sum_kD_k/k$ converges a.s., and Kronecker's lemma \cite[Section 12.7]{Wil91} gives $\frac1n\sum_{k\le n}D_k\to0$ a.s.
\end{proof}

The next lemma is \cite[Lemma 1]{Elt87}. Elton's proof uses the fact that the invariant events of a stationary Markov chain are, up to null sets, of the form $\{Z_n\in C\ \forall n\}$, see \cite{Sto74}; for completeness we include a self-contained proof of this fact.

\begin{lemma}[Ergodicity of extremal stationary chains]\label{lem:ergodic}
Let $p$ be a transition kernel on a measurable space $X$ and let $\mu$ be an extreme point of the convex set of stationary distributions of $p$. Then the stationary Markov chain $\PP_\mu$ on $X^{\N_0}$ is ergodic: every set $A$ in the product $\sigma$-algebra of $X^{\N_0}$ with $\Theta^{-1}A=A$ satisfies $\PP_\mu(A)\in\{0,1\}$.
\end{lemma}
\begin{proof}
Let $(Z_n)$ be the coordinate process on $X^{\N_0}$, $\mG_n=\sigma(Z_0,\dots,Z_n)$, $\PP=\PP_\mu$, and let $A$ be shift invariant. Put $u(z)=\PP_z(A)$, a Borel function with values in $[0,1]$. Since $A=\Theta^{-n}A$, the Markov property gives
\[
\PP(A\mid\mG_n)=\PP(\Theta^{-n}A\mid\mG_n)=u(Z_n)\qquad\PP\text{-a.s.}
\]
By L\'evy's upward theorem \cite[Section 14.2]{Wil91}, $u(Z_n)\to\mathbf 1_A$ in $L^2(\PP)$. On the other hand, since $\E[u(Z_n)\mathbf 1_A]=\E[u(Z_n)\,\PP(A\mid\mG_n)]=\E[u(Z_n)^2]$ and $Z_n$ has law $\mu$,
\[
\E\big[(u(Z_n)-\mathbf 1_A)^2\big]=\PP(A)-\E[u(Z_n)^2]=\PP(A)-\int u^2\,d\mu,
\]
which does not depend on $n$. Hence it vanishes, i.e.\ $\mathbf 1_A=u(Z_n)$ a.s.\ for every $n$. In particular $u\in\{0,1\}$ $\mu$-a.e., and with $C=\{u=1\}$ we get $A=\{Z_n\in C\}$ a.s.\ for every $n\ge0$, and $\mu(C)=\PP(A)$.

Suppose $0<\mu(C)<1$ and define $\nu_1(B)=\mu(B\cap C)/\mu(C)$, $\nu_2(B)=\mu(B\setminus C)/\mu(X\setminus C)$. Then $\mu=\mu(C)\nu_1+(1-\mu(C))\nu_2$ and $\nu_1\ne\nu_2$, since $\nu_1(C)=1$ and $\nu_2(C)=0$. Using $\{Z_0\in C\}=\{Z_1\in C\}$ a.s.\ and the fact that $Z_1$ has law $\mu$,
\[
\int p(z,B)\,d\nu_1(z)=\frac{\PP(Z_0\in C,\ Z_1\in B)}{\mu(C)}=\frac{\PP(Z_1\in C,\ Z_1\in B)}{\mu(C)}=\frac{\mu(B\cap C)}{\mu(C)}=\nu_1(B),
\]
so $\nu_1$ is stationary, and in the same way so is $\nu_2$. This contradicts the extremality of $\mu$. Therefore $\PP(A)=\mu(C)\in\{0,1\}$.
\end{proof}

The next fact allows us to work with a countable family of compactly supported test functions.

\begin{lemma}[From compactly supported to bounded test functions]\label{lem:vague}
Let $\mathcal D\subseteq C_c(X)$ be a countable set which is dense in $C_c(X)$ for the supremum norm. Let $(\nu_n)$ be a sequence in $\mP(X)$ and $\mu\in\mP(X)$ such that $\int f\,d\nu_n\to\int f\,d\mu$ for every $f\in\mathcal D$. Then $\nu_n\to\mu$ weakly, i.e.\ $\int f\,d\nu_n\to\int f\,d\mu$ for every $f\in C_b(X)$.
\end{lemma}
\begin{proof}
Such a set $\mathcal D$ exists because $C_0(X)$ is separable ($X$ being locally compact and separable) and $C_c(X)\subseteq C_0(X)$. By an $\ve/3$ argument, $\int f\,d\nu_n\to\int f\,d\mu$ for every $f\in C_c(X)$. Let $\ve>0$, let $K$ be compact with $\mu(K)>1-\ve$, and let $g\in C_c(X)$ with $\mathbf 1_K\le g\le1$ (Urysohn). Then $\nu_n(\supp g)\ge\int g\,d\nu_n\to\int g\,d\mu>1-\ve$, so $\nu_n(\supp g)>1-\ve$ for $n\ge n_0$; since each of the finitely many probabilities $\nu_1,\dots,\nu_{n_0-1}$ is tight ($X$ being Polish), enlarging the compact set $\supp g$ we see that the sequence $(\nu_n)$ is tight. By Prokhorov's theorem every subsequence has a further subsequence converging weakly to some $\nu\in\mP(X)$, and $\int f\,d\nu=\int f\,d\mu$ for all $f\in C_c(X)$, hence $\nu=\mu$. Therefore $\nu_n\to\mu$ weakly.
\end{proof}

Finally, we recall Breiman's strong law, which settles the ergodic theorem on compact spaces as soon as the invariant measure is unique.

\begin{theorem}[Breiman \cite{Bre60}; see also {\cite[Remark 15]{Ste02}}]\label{thm:breiman}
Let $(Z_n)$ be a Markov chain on a compact metric space whose transition operator is Feller and has a unique stationary distribution $\mu$. Then, for every starting point $x$ and every continuous $f$, $\frac1n\sum_{k<n}f(Z_k)\to\int f\,d\mu$ almost surely.
\end{theorem}

On non-compact spaces, uniqueness of the stationary distribution and the Feller property do not imply the conclusion of Theorem~\ref{thm:breiman}; see Example~\ref{ex:breiman} below and \cite{CS26}.

\section{Hypotheses and main results}\label{sec:results}

Throughout this section $\mR=(X,\tau,q)$ is an IFSm on a proper metric space $X$, with a compact index space $\Lambda$.

\subsection{The Elton-type theorem}

For $u\neq v$ in $X$ and $\lambda\in\Lambda$ we define the \emph{logarithmic expansion rate}
\[
\ell(\lambda;u,v)=\log\frac{d(\tau_\lambda u,\tau_\lambda v)}{d(u,v)}\in[-\infty,+\infty).
\]
We consider the following hypotheses.

\begin{enumerate}[label=\textbf{(E\arabic*)}, start=0]
\item\label{E0} \textbf{Uniformly Lipschitz maps.} The constant $S:=\max\{1,\sup_{\lambda\in\Lambda}\lip(\tau_\lambda)\}$ is finite. In particular $\ell(\lambda;u,v)\le\log S$.
\item\label{E1} \textbf{Truncated logarithmic contraction on average.} There are $r\in(0,1)$ and $K>0$ such that
\[
\int_\Lambda\max\{\ell(\lambda;u,v),-K\}\,dq_u(\lambda)\le\log r\qquad\text{for all }u\neq v\text{ in }X.
\]
\item\label{E2} \textbf{Dini-regular densities.} There are a probability $\nu\in\mP(\Lambda)$ and a Borel function $g:X\times\Lambda\to(0,\infty)$ such that $dq_u=g(u,\cdot)\,d\nu$ for every $u\in X$, and
\[
|\log g(u,\lambda)-\log g(v,\lambda)|\le\vp(d(u,v))\qquad\text{for all }u,v\in X,\ \lambda\in\Lambda,
\]
where $\vp:[0,\infty)\to[0,\infty)$ is nondecreasing and satisfies Dini's condition $\int_0^1\frac{\vp(t)}{t}\,dt<\infty$.
\end{enumerate}

\begin{remark}[On the role and the form of the hypotheses]\label{rem:hyp}
\begin{enumerate}[label=(\arabic*)]
\item Condition \ref{E1} is not symmetric in $u$ and $v$: the measure $q_u$ is attached to the first point. This is what the martingale argument needs: along the trajectory of $x$, the index $\om_n$ is distributed according to $q_{Z^x_{n-1}}$, and not according to $q_{Z^y_{n-1}}$. The same asymmetry is present in Elton's condition~\eqref{eq:Elton-contraction}.
\item The truncation at $-K$ guarantees that the increments of the martingale in Lemma~\ref{lem:contraction} are bounded. The bare condition $\int\ell\,dq_u\le\log r$ does not suffice for this argument: a very strong contraction on a set of small $q_u$-measure can compensate an expansion of moderate size. Elton avoids this problem with the assumption $p_i\ge\delta$, see Proposition~\ref{prop:E1}(d). The bare condition does not suffice for the conclusion of Theorem~\ref{thm:A} either. Let $X=\N_0$ with the usual distance, $\Lambda=\{1,2\}$, $\tau_1(n)=n+1$, $\tau_2(n)=0$, $q_n=(1-p_n)\delta_1+p_n\delta_2$ with $p_n=(n+2)^{-2}$. Then \ref{E0} holds, \ref{E2} holds with $\nu$ uniform on $\{1,2\}$ and $\vp(t)=2\log(1+t)+t$ (the functions $\log p_n$ and $\log(1-p_n)$ satisfy $|\log p_n-\log p_{n'}|\le2\log(1+|n-n'|)$ and $|\log(1-p_n)-\log(1-p_{n'})|\le|n-n'|$), and $\int\ell(\lambda;u,v)\,dq_u(\lambda)=-\infty$ for all $u\ne v$, because $\tau_2$ collapses every pair. However, $\int\max\{\ell(\lambda;u,v),-K\}\,dq_u(\lambda)=-Kp_u\to0$ as $u\to\infty$, so \ref{E1} fails, and there is no invariant probability: invariance would give $\mu_{n+1}=(1-p_n)\mu_n$, hence $\mu_n=\mu_0\prod_{j<n}(1-(j+2)^{-2})=\mu_0\frac{n+2}{2(n+1)}$, which is summable only if $\mu_0=0$.
\item Under \ref{E2} all the $q_u$ are equivalent to $\nu$; in particular they all have the same support $\supp\nu$. Moreover $u\mapsto q_u$ is continuous in total variation, since $\|q_u-q_v\|_{TV}=\int|g(u,\cdot)-g(v,\cdot)|\,d\nu\le e^{\vp(d(u,v))}-1$.
\item Dini's condition is used only through the summability $\sum_{k\ge0}\vp(\rho^kt)<\infty$, $\rho\in(0,1)$, $t>0$ (Lemma~\ref{lem:dini}); for nondecreasing $\vp$ both conditions are equivalent. Every H\"older modulus $\vp(t)=Ct^\alpha$, $\alpha>0$, is Dini. The converse fails: on $X=[0,1]$, the function $A(x)=(2+\log(1/x))^{-2}$, $A(0)=0$, is increasing, concave on $[0,e^{-1}]$ and Lipschitz on $[e^{-1},1]$, so it admits the Dini modulus $A(\min\{t,e^{-1}\})+Lt$ for a suitable $L$, but $A(t)/t^h\to\infty$ as $t\to0$ for every $h>0$. Thus the weights $p_1=\frac14+A$, $p_2=1-p_1$ (for any two maps) satisfy \ref{E2}, while $\|q_x-q_0\|_{TV}=2A(x)$ is not H\"older continuous with respect to any power $d^\theta$ of the distance.
\end{enumerate}
\end{remark}

\begin{theorem}[Theorem A]\label{thm:A}
Let $\mR=(X,\tau,q)$ be an IFSm on a proper metric space satisfying \ref{E0}, \ref{E1} and \ref{E2}. Then:
\begin{enumerate}[label=(\alph*)]
\item $\mR$ has a unique invariant probability $\mu$; moreover, there is $\theta\in(0,1]$ such that
\[
\int_Xd(x,x_*)^\theta\,d\mu(x)<\infty\qquad\text{for every }x_*\in X;
\]
\item for every $x\in X$ there is a set $G_x\in\mF$ with $P_x(G_x)=1$ such that, for every $\om\in G_x$ and every $f\in C_b(X)$,
\[
\lim_{n\to\infty}\frac1n\sum_{k=0}^{n-1}f\big(\taun{k}(x)\big)=\int_Xf\,d\mu ;
\]
in other words, for every starting point, almost every random trajectory equidistributes with respect to $\mu$;
\item for every $\eta\in\mP(X)$, $\frac1n\sum_{k=0}^{n-1}T_q^k\eta\to\mu$ weakly.
\end{enumerate}
\end{theorem}

\begin{remark}[On the standing assumption on $X$: compact, proper, locally compact]\label{rem:breiman}
Theorem~\ref{thm:A} is stated for proper spaces, which is the setting of Elton \cite{Elt87} and of \cite{BDEG88}. We compare it with the two neighbouring settings.
\begin{enumerate}[label=(\arabic*)]
\item \textbf{Compact $X$.} The proof simplifies: the Feller property and the existence of invariant measures follow from Lemma~\ref{lem:feller}, $\mI(\mR)$ is automatically compact, Section~\ref{subsec:lyapunov} and Lemma~\ref{lem:vague} are not needed, the moment bound in (a) is trivial, and in Step~2 of the proof of Lemma~\ref{lem:abscont} the bound $\vp(S^md(x,y))$ can be replaced by $\vp(\diam X)$. However, items (b) and (c) of Theorem~\ref{thm:A} then follow from item (a), the Feller property and Breiman's Theorem~\ref{thm:breiman}, so that on compact spaces the content of Theorem~\ref{thm:A} is the uniqueness of $\mu$ (the proof we give yields uniqueness and the ergodic theorem simultaneously). Moreover, a compact version would not contain Elton's theorem: under contraction on average there may be no compact invariant set to which the dynamics can be restricted (Example~\ref{ex:affine}).
\item \textbf{Proper $X$.} On non-compact spaces, (b) does not follow from (a): in Example~\ref{ex:breiman} there is a unique invariant probability $\delta_0$, but from every starting point $x\ne0$ the ergodic averages of every $f\in C_c(\R)$ converge to $0$, which differs from $\int f\,d\delta_0=f(0)$ whenever $f(0)\ne0$. Elton's machinery (Lemmas~\ref{lem:contraction} and \ref{lem:abscont}) is precisely what excludes such behaviour. Properness, rather than local compactness and separability (which are used in Lemmas~\ref{lem:feller}(a) and \ref{lem:vague}), is used at a single point of the proof: the sublevel sets of the Lyapunov function $V=d(\cdot,x_*)^\theta$ of Lemma~\ref{lem:drift} are closed balls, hence compact, which gives the tightness needed for the existence of invariant measures and the compactness of $\mI(\mR)$ (Proposition~\ref{prop:existence}). For Theorem~\ref{thm:C} we also use the completeness of $X$ (Lemma~\ref{lem:attractor}).
\item \textbf{Locally compact $X$.} If $X$ is only locally compact (and separable), Lemmas~\ref{lem:feller}(a), \ref{lem:vague}, \ref{lem:contraction} and \ref{lem:abscont} and Proposition~\ref{prop:pathmeasure} ($X$ is then Polish) remain valid (in Lemma~\ref{lem:feller}(a) one replaces $\overline{B(x,1)}$ by a compact neighbourhood of $x$), and so do Steps~1--3 of the proof of Theorem~\ref{thm:A} once an extreme invariant probability is available, but the existence of an invariant probability may fail. For instance, on the locally compact space $X=(0,1]$ the map $\tau(x)=x/2$, with a one-point index space (or two copies of it with probabilities $\frac12$, as in Elton's setting), satisfies \ref{E0}--\ref{E2}, but there is no invariant probability: if $\mu$ were invariant, then $\mu((0,2^{-n}])=(T_q^n\mu)((0,2^{-n}])=1$ for every $n$, which is impossible. In this example there is no attractor either. Thus Theorem~\ref{thm:A}(a), and the corresponding statement in Elton's abstract, fail for general locally compact spaces. The conclusions can be recovered in the following situations:
\begin{enumerate}[label=(\roman*)]
\item if $\mR$ has an \emph{extreme} invariant probability $\mu_1$ (for instance, if $\mI(\mR)$ is nonempty and compact), Steps~1--3 of the proof of Theorem~\ref{thm:A} apply verbatim and give the uniqueness of the invariant measure and items (b), (c);
\item if there is a continuous function $W:X\to[0,\infty)$ with compact sublevel sets $\{W\le R\}$ such that $B_qW\le\rho W+b$ for some $\rho<1$ and $b\ge0$, the proof of Proposition~\ref{prop:existence} applies with $W$ in place of $V$, and the whole of Theorem~\ref{thm:A} holds (with the moment bound $\int W\,d\mu<\infty$);
\item every locally compact separable metric space admits a compatible proper metric \cite{WJ87}; since conclusions (b) and (c) and the uniqueness in (a) are topological, it suffices that \ref{E0}--\ref{E2} hold for \emph{some} compatible proper metric. Note, however, that \ref{E0}--\ref{E2} are not invariant under a change of metric (compare with Lemma~\ref{lem:skewmetric}, where a change of metric is used in the opposite direction, to obtain \ref{E1}).
\end{enumerate}
\end{enumerate}
\end{remark}

\begin{remark}[Recovering known results]\label{rem:recover}
By Propositions~\ref{prop:E1}(d) and \ref{prop:E2}(c) below, Theorem~\ref{thm:A} contains Elton's theorem \cite{Elt87}, including its setting of proper metric spaces, together with the existence and uniqueness of the stationary distribution from \cite{BDEG88}. When $q_x\equiv q$ (Proposition~\ref{prop:E2}(d)), it contains the ergodic theorems of \cite{ORK05} and of the compact case of \cite{AJS16} for those systems which satisfy \ref{E0} and the logarithmic average contraction \ref{E1}, which is weaker than uniform contraction. The restriction to systems satisfying \ref{E1} is essential: weak hyperbolicity and \ref{E1} are not comparable. The single map $T(x)=x/(1+x)$ of $[0,1]$ is weakly hyperbolic, since $\diam T^n([0,1])=1/(n+1)\to0$, but violates \ref{E1}, since $\ell(\lambda;x,0)\to0$ as $x\to0$; conversely, the identity and a constant map of $[0,1]$, with probabilities $\frac12$, satisfy \ref{E1} with $\log r=-K/2$, but the constant sequence of identities shows that the system is not weakly hyperbolic.
\end{remark}

\subsection{Consequences of the ergodic theorem}

We state the consequences of Theorem~\ref{thm:A}(b) under the following abstract property. On compact spaces it holds as soon as the invariant measure is unique, by Lemma~\ref{lem:feller} and Breiman's Theorem~\ref{thm:breiman}; this applies, for instance, under the hypotheses of \cite[Corollaries 6.3 and 6.8]{OS26}. Proposition~\ref{cor:consequences} below depends only on this property: its proof (Section~\ref{subsec:proofcons}) uses neither \ref{E0}--\ref{E2} nor Theorem~\ref{thm:A}.

\begin{definition}\label{def:ET}
We say that an IFSm $\mR$ with an invariant probability $\mu$ \emph{satisfies the ergodic theorem} if for every $x\in X$ there is $G_x\in\mF$ with $P_x(G_x)=1$ such that $\frac1n\bS_n f(x,\om)\to\int f\,d\mu$ for all $\om\in G_x$ and $f\in C_b(X)$.
\end{definition}

\begin{proposition}\label{cor:consequences}
Let $\mR$ satisfy the ergodic theorem with respect to $\mu$. Then $\mu$ is the unique invariant probability of $\mR$, and:
\begin{enumerate}[label=(\alph*)]
\item \textbf{(arbitrary initial distribution)} for every $\eta\in\mP(X)$, $m_\eta$-almost surely $\frac1n\bS_n f(x,\om)\to\int f\,d\mu$ for all $f\in C_b(X)$; in particular $\frac1n\sum_{k<n}T_q^k\eta\to\mu$ weakly;
\item \textbf{(frequency of visits)} if $A\subseteq X$ is a Borel set with $\mu(\partial A)=0$, then for every $x$ and $\om\in G_x$,
\[
\lim_{n\to\infty}\frac{\#\{0\le k<n:\ \taun{k}(x)\in A\}}{n}=\mu(A);
\]
\item \textbf{(density of trajectories)} for every $x$ and $\om\in G_x$, every point of $\supp\mu$ is an accumulation point of the trajectory $(\taun{n}(x))_{n\ge0}$.
\end{enumerate}
\end{proposition}

\subsection{Support of the invariant measure and the chaos game}\label{subsec:support}

We say that an IFS $(\tau_\lambda)_{\lambda\in\Lambda_0}$, with $\Lambda_0$ compact, satisfies \textbf{CP1} \cite[Section 4]{OS26} if there are $M\ge1$ and $s\in(0,1)$ such that every composition $\tau_{\lambda_M}\circ\cdots\circ\tau_{\lambda_1}$ with $\lambda_i\in\Lambda_0$ is $s$-Lipschitz; for $M=1$ this is the uniform contraction \textbf{C1}. In this case the Hutchinson--Barnsley operator $F_0(B)=\bigcup_{\lambda\in\Lambda_0}\tau_\lambda(B)$ has a unique fixed point $A_0$ in the space $\mK^*(X)$ of nonempty compact subsets of $X$, called the \emph{attractor}, and $F_0^n(B)\to A_0$ in the Hausdorff distance $h$ for every $B\in\mK^*(X)$ (see Lemma~\ref{lem:attractor}).

\begin{theorem}[Theorem B]\label{thm:C}
Let $\mR=(X,\tau,q)$ be an IFSm on a proper metric space and let $\Lambda_0\subseteq\Lambda$ be a closed set such that $\supp q_x=\Lambda_0$ for every $x\in X$. Assume that the restricted IFS $(\tau_\lambda)_{\lambda\in\Lambda_0}$ satisfies CP1, and let $A_0$ be its attractor. Then:
\begin{enumerate}[label=(\alph*)]
\item $\mI(\mR)\ne\emptyset$, and every invariant probability $\mu$ of $\mR$ satisfies $\supp\mu=A_0$;
\item for every $x\in X$, $P_x$-almost surely, $d(\taun{n}(x),A_0)\to0$;
\item \textbf{(chaos game)} for every $x\in X$ and $P_x$-almost every $\om$, the set of accumulation points of $(\taun{n}(x))_{n\ge0}$ is exactly $A_0$, and
\[
\lim_{K\to\infty}h\Big(\overline{\{\taun{k}(x):k\ge K\}},\,A_0\Big)=0 .
\]
\end{enumerate}
\end{theorem}

Under \ref{E2}, the hypothesis on the supports holds with $\Lambda_0=\supp\nu$ (Remark~\ref{rem:hyp}(3)). When $X$ is compact and $\Lambda_0=\Lambda$ (hypothesis H4 of \cite{OS26}), part (a) is \cite[Theorem 7.1]{OS26}, whose proof uses in addition further hypotheses of \cite{OS26} (among them the Lipschitz dependence H3 of $x\mapsto q_x$ in the Monge--Kantorovich distance) to guarantee the uniqueness of the invariant measure; here no regularity of $q$ beyond continuity is needed, and the existence of an invariant measure follows from CP1 (see the paragraph ``Existence of invariant probabilities'' in the proof). Part~(c) extends the chaos game theorems of Barnsley and Vince \cite[Theorem~1]{BV11} (finitely many maps, conditional probabilities of the indices bounded below) and of Arbieto, Junqueira and Santiago \cite[Theorem~6]{AJS16} (compact index space, i.i.d.\ indices with a fair law) to place-dependent laws $q_x$.

\section{Sufficient conditions for the hypotheses}\label{sec:sufficient}

\begin{lemma}\label{lem:dini}
If $\vp$ is nondecreasing and Dini, then for $\rho\in(0,1)$ and $t>0$,
\[
\sum_{k=1}^\infty\vp(\rho^kt)\le\frac1{1-\rho}\int_0^t\frac{\vp(s)}{s}\,ds<\infty .
\]
\end{lemma}
\begin{proof}
As in \cite[proof of Lemma 3]{Elt87}: since $\vp$ is nondecreasing, $\vp(s)\ge\vp(\rho^kt)$ for $s\in[\rho^kt,\rho^{k-1}t]$, hence
\[
\int_0^t\frac{\vp(s)}{s}\,ds=\sum_{k\ge1}\int_{\rho^kt}^{\rho^{k-1}t}\frac{\vp(s)}{s}\,ds\ge\sum_{k\ge1}(\rho^{k-1}-\rho^k)\,t\,\frac{\vp(\rho^kt)}{\rho^{k-1}t}=(1-\rho)\sum_{k\ge1}\vp(\rho^kt).
\]
The integral is finite because $\vp$ is Dini near $0$ and bounded on bounded intervals.
\end{proof}

\subsection{Sufficient conditions for \ref{E1}}

\begin{proposition}\label{prop:E1}
Let $X$ be a proper metric space and assume \ref{E0}. Each of the following conditions implies \ref{E1}:
\begin{enumerate}[label=(\alph*)]
\item \textbf{(uniform contraction, C1)} $\sup_\lambda\lip(\tau_\lambda)\le s<1$;
\item \textbf{(place-dependent contraction on average)} there is $s<1$ such that
\[
\int_\Lambda d(\tau_\lambda u,\tau_\lambda v)\,dq_u(\lambda)\le s\,d(u,v)\qquad\text{for all }u,v\in X;
\]
\item \textbf{(logarithmic contraction with a Lipschitz bound)} there is a Borel function $c:\Lambda\to[c_0,S]$, with $c_0>0$, such that $\lip(\tau_\lambda)\le c(\lambda)$ for all $\lambda$ and $\sup_u\int_\Lambda\log c\,dq_u\le\log r<0$;
\item \textbf{(Elton's condition)} $\Lambda=\{1,\dots,N\}$, $q_u=\sum_ip_i(u)\delta_i$ with $p_i\ge\delta>0$, and \eqref{eq:Elton-contraction} holds;
\item \textbf{(uniformly integrable logarithmic contraction)} $\sup_{u\ne v}\int\ell(\lambda;u,v)\,dq_u(\lambda)\le\log r_0<0$ and
\[
\lim_{K\to\infty}\ \sup_{u\neq v}\int_{\{\ell(\cdot;u,v)<-K\}}|\ell(\lambda;u,v)|\,dq_u(\lambda)=0 .
\]
\end{enumerate}
\end{proposition}
\begin{proof}
(a) is a particular case of (b), since then $\int d(\tau_\lambda u,\tau_\lambda v)\,dq_u\le s\,d(u,v)$.

(b) Fix $u\ne v$ and write $R(\lambda)=d(\tau_\lambda u,\tau_\lambda v)/d(u,v)$, so that $\ell=\log R$. For $K>0$,
$\max\{\ell,-K\}=\log\max\{R,e^{-K}\}\le\log(R+e^{-K})$. Since $\log$ is concave, Jensen's inequality gives
\[
\int\max\{\ell(\lambda;u,v),-K\}\,dq_u(\lambda)\le\log\Big(\int R\,dq_u+e^{-K}\Big)\le\log(s+e^{-K}),
\]
and it suffices to choose $K$ with $s+e^{-K}<1$ and put $r=s+e^{-K}$.

(c) Since $d(\tau_\lambda u,\tau_\lambda v)\le c(\lambda)d(u,v)$ we have $\ell(\lambda;u,v)\le\log c(\lambda)$, and $\log c\ge\log c_0$. With $K=-\log c_0$ we get $\max\{\ell,-K\}\le\max\{\log c,\log c_0\}=\log c$, and integrating with respect to $q_u$ gives \ref{E1}.

(d) This is the claim in the proof of \cite[Lemma 2]{Elt87}. Let $S=\max\{1,\max_i\lip\tau_i\}$ (the constant of \ref{E0}), $a=\frac1\delta\log(r/S)<0$ and $K=-a$; write $\ell_i=\ell(i;u,v)$. If $\ell_i\ge a$ for all $i$, then $\sum_ip_i(u)\max\{\ell_i,a\}=\sum_ip_i(u)\ell_i\le\log r$ by \eqref{eq:Elton-contraction} (take logarithms). If $\ell_j<a$ for some $j$, then, since $\max\{\ell_i,a\}\le\log S$ for every $i$, $a<0$ and $p_j(u)\ge\delta$,
\[
\sum_ip_i(u)\max\{\ell_i,a\}\le p_j(u)\,a+(1-p_j(u))\log S\le\delta a+\log S=\log r .
\]
(e) On the set $\{\ell<-K\}$ we have $0\le-K-\ell\le|\ell|$, hence
\[
\int\max\{\ell,-K\}\,dq_u=\int\ell\,dq_u+\int_{\{\ell<-K\}}(-K-\ell)\,dq_u\le\log r_0+\int_{\{\ell<-K\}}|\ell|\,dq_u,
\]
which is at most $\log r$, for any fixed $r\in(r_0,1)$, if $K$ is large enough.
\end{proof}

\begin{remark}
Condition (b) is the place-dependent version of Mendivil's contraction on average \cite[Definition~1]{Men98}. Condition (c) allows maps with $\lip(\tau_\lambda)>1$ on a set of positive $q_u$-measure; note that $\int\log c\,dq_u<0$ is much weaker than $\int c\,dq_u<1$.
\end{remark}

\begin{remark}[An equivalent form of \ref{E1}]\label{rem:E1equiv}
Under \ref{E0}, hypothesis \ref{E1} is equivalent to a contraction on average of a power of the distance: there are $\theta\in(0,1]$ and $\rho<1$ such that
\[
\int_\Lambda d(\tau_\lambda u,\tau_\lambda v)^\theta\,dq_u(\lambda)\le\rho\,d(u,v)^\theta\qquad\text{for all }u,v\in X .
\]
One implication is Lemma~\ref{lem:power} below. Conversely, if this inequality holds, fix $u\ne v$ and put $R(\lambda)=d(\tau_\lambda u,\tau_\lambda v)/d(u,v)$. Then $\max\{\ell,-K\}=\frac1\theta\log\max\{R^\theta,e^{-\theta K}\}\le\frac1\theta\log(R^\theta+e^{-\theta K})$, and Jensen's inequality gives
\[
\int_\Lambda\max\{\ell(\lambda;u,v),-K\}\,dq_u(\lambda)\le\frac1\theta\log\big(\rho+e^{-\theta K}\big),
\]
which is negative as soon as $e^{-\theta K}<1-\rho$ (this implication does not use \ref{E0}). Proposition~\ref{prop:E1}(b) is the case $\theta=1$. Thus, in the presence of \ref{E0}, \ref{E1} is equivalent to the contraction condition H1 of Ladjimi and Peign\'e \cite[Theorem~2.3]{LP17}, and to the contraction on average B1 of \cite{KS20} for the metric $d^\theta$. The logarithmic form is the one used in the martingale argument of Lemma~\ref{lem:contraction}, and it is often easier to check (Proposition~\ref{prop:E1}(c) and the examples of Section~\ref{sec:examples}).
\end{remark}

\subsection{Sufficient conditions for \ref{E2}}

\begin{proposition}\label{prop:E2}
Each of the following families satisfies \ref{E2}.
\begin{enumerate}[label=(\alph*)]
\item \textbf{(Gibbs families)} $dq_u(\lambda)=e^{A(\lambda,u)}d\nu(\lambda)$, where $\nu\in\mP(\Lambda)$ and $A:\Lambda\times X\to\R$ is Borel, normalized ($\int e^{A(\lambda,u)}d\nu(\lambda)=1$ for every $u$), and $|A(\lambda,u)-A(\lambda,v)|\le\vp(d(u,v))$ with $\vp$ Dini (for instance $A$ H\"older or Lipschitz in $u$, uniformly in $\lambda$). Here $g=e^A$.
\item \textbf{(place-dependent mixtures)} $q_u=\sum_{i=1}^Np_i(u)\nu_i$, where $\nu_1,\dots,\nu_N\in\mP(\Lambda)$ are \emph{arbitrary} (possibly mutually singular), $p_i\ge\delta>0$, $\sum_ip_i\equiv1$ and $|p_i(u)-p_i(v)|\le\varpi(d(u,v))$ with $\varpi$ Dini. Here $\vp=\varpi/\delta$.
\item \textbf{(Elton's case)} $\Lambda=\{1,\dots,N\}$, $q_u=\sum_ip_i(u)\delta_i$ with $p_i\ge\delta$ and Dini moduli of continuity. This is (b) with $\nu_i=\delta_i$.
\item \textbf{(fixed measure)} $q_u\equiv\nu$, with $g\equiv1$ and $\vp\equiv0$.
\end{enumerate}
\end{proposition}
\begin{proof}
(a) is immediate. For (b), let $\nu=\frac1N\sum_i\nu_i$; each $\nu_i\ll\nu$, and we may choose versions of the densities $g_i=d\nu_i/d\nu$ with $g_i\ge0$ and $\sum_ig_i=N$ everywhere. Then $g(u,\cdot):=\sum_ip_i(u)g_i$ is a density of $q_u$ with respect to $\nu$, and
\[
g(u,\cdot)\ge\delta\sum_ig_i=N\delta>0,\qquad|g(u,\cdot)-g(v,\cdot)|\le\varpi(d(u,v))\sum_ig_i=N\varpi(d(u,v)).
\]
Since $|\log a-\log b|\le|a-b|/\min\{a,b\}$ for $a,b>0$, we obtain $|\log g(u,\lambda)-\log g(v,\lambda)|\le\varpi(d(u,v))/\delta$. Items (c) and (d) are particular cases.
\end{proof}

\begin{remark}
Item (b) with $N=2$ is the family $q_x=(1-h(x))\nu_1+h(x)\nu_2$ of \cite[Example~9.3]{OS26}; here we only need $h$ to take values in $[\delta,1-\delta]$ and to be Dini continuous, and $\nu_1,\nu_2$ need neither have full support nor be equivalent. Item (a) covers the normalized Gibbs families of \cite{LMMS15,MO25} (see \cite[Example~9.2]{OS26} and Example~\ref{ex:gibbs} below).
\end{remark}

\subsection{Hypothesis \ref{E2} does not reduce to a fixed measure}\label{subsec:nonreduction}

Hypothesis \ref{E2} interpolates between Elton's setting (finitely many maps with place-dependent weights) and the fixed-measure setting $q_x\equiv\nu$ of \cite{ORK05,AJS16,Men98}. One may ask whether an IFSm satisfying \ref{E2} can be rewritten as an IFS with a \emph{fixed} probability on a new index space, so that the theory of the constant case applies. At the purely measurable level this is always possible: every Markov chain can be represented as an i.i.d.\ iteration of measurable maps, for instance $f_s(x)=\tau_{h(s,x)}(x)$ with $s$ uniform on $(0,1)$ and $h(\cdot,x)$ a quantile function of $q_x$ \cite[equation (13)]{Ste02}. Such maps are, however, in general discontinuous and do not inherit any contraction property, so that this representation is useless for our purposes. The relevant question is whether a representation by \emph{continuous} (or contracting) maps with a fixed probability exists. We show that, in general, it does not.

\begin{proposition}[Obstruction in the finite case]\label{prop:nonreduction}
Let $X$ be a connected separable metric space and let $\tau_1,\dots,\tau_N:X\to X$ be continuous maps with pairwise disjoint graphs, that is, $\tau_i(x)\ne\tau_j(x)$ for all $x\in X$ and $i\ne j$. Let $p_1,\dots,p_N:X\to[0,1]$ with $\sum_ip_i\equiv1$. Assume that there are a probability space $(S,\mathcal S,\nu')$ and a measurable map $\sigma:S\times X\to X$, $(s,x)\mapsto\sigma_s(x)$, with $\sigma_s$ continuous for every $s$, such that for every $x\in X$ the law of $\sigma_s(x)$ under $\nu'$ is $\sum_ip_i(x)\delta_{\tau_i(x)}$. Then every $p_i$ is constant.
\end{proposition}
\begin{proof}
Let $D\subseteq X$ be countable and dense. For each $x\in D$, the set $N_x=\{s:\sigma_s(x)\notin\{\tau_1(x),\dots,\tau_N(x)\}\}$ is $\nu'$-null, hence so is $N=\bigcup_{x\in D}N_x$. Fix $s\notin N$. The sets $A_i^s=\{x\in X:\sigma_s(x)=\tau_i(x)\}$, $1\le i\le N$, are closed, since $\sigma_s$ and $\tau_i$ are continuous, and pairwise disjoint, since the graphs of the $\tau_i$ are disjoint. Their union is closed and contains $D$, hence equals $X$. Since $X$ is connected, exactly one of them, say $A_{i(s)}^s$, is nonempty, and then $\sigma_s=\tau_{i(s)}$ on $X$. Fixing $x_0\in X$, the map $s\mapsto i(s)$ is measurable on $S\setminus N$, since $\{s\notin N:i(s)=i\}=\{s\notin N:\sigma_s(x_0)=\tau_i(x_0)\}$. Consequently, for every $x\in X$ and every $i$,
\[
p_i(x)=\nu'\{s:\sigma_s(x)=\tau_i(x)\}=\nu'\{s\notin N:i(s)=i\},
\]
which does not depend on $x$.
\end{proof}

\begin{example}\label{ex:nonreduction}
Let $X=[0,1]$, $\tau_1(x)=\frac x2$, $\tau_2(x)=\frac{x+1}2$, $p_1(x)=\frac{1+x}3$ and $p_2=1-p_1$. The graphs of $\tau_1$ and $\tau_2$ are disjoint, the maps are uniform contractions, and $p_1,p_2\ge\frac13$ are Lipschitz; hence \ref{E0}--\ref{E2} hold (Propositions~\ref{prop:E1}(a) and \ref{prop:E2}(c)) and Theorems~\ref{thm:A} and \ref{thm:C} apply. By Proposition~\ref{prop:nonreduction}, this system admits no representation by continuous maps with a fixed probability. More generally, consider a mixture $q_x=\sum_{i=1}^Np_i(x)\nu_i$ as in Proposition~\ref{prop:E2}(b), on a connected separable $X$, and assume that for every $x$ the compact sets $K_i(x)=\{\tau_\lambda(x):\lambda\in\supp\nu_i\}$, $1\le i\le N$, are pairwise disjoint. Then the proof of Proposition~\ref{prop:nonreduction} applies with $\{\sigma_s(x)=\tau_i(x)\}$ replaced by $\{\sigma_s(x)\in K_i(x)\}$ (these sets are closed in $x$ by compactness of $\supp\nu_i$), so a continuous representation with a fixed probability exists only if all the $p_i$ are constant. Disjointness of the graphs of the individual maps is not enough when the $\nu_i$ have infinite support: if $\tau_\lambda(x)=\lambda$ on $X=\Lambda=[0,1]$, and $\nu_1,\nu_2$ are the normalized restrictions of the Lebesgue measure to a Borel set $B$ and to its complement, where $B$ and $[0,1]\setminus B$ meet every interval in a set of positive measure, then for $p_1(x)=\frac{1+x}3$ the distribution function of $q_x$ is continuous and strictly increasing, and the quantile construction of Remark~\ref{rem:quantile} gives a continuous representation with a fixed probability.
\end{example}

\begin{remark}[Continuous index spaces: the reduction destroys contraction]\label{rem:quantile}
When $\Lambda=[0,1]$ and the $q_x$ have positive continuous densities, a continuous representation with a fixed probability does exist: if $F_x$ is the distribution function of $q_x$ and $h(s,x)=F_x^{-1}(s)$, then $\sigma_s(x)=\tau_{h(s,x)}(x)$, with $s$ uniform on $(0,1)$, generates the same chain, and $h(s,\cdot)$ is continuous. But the regularity of $x\mapsto q_x$ is transferred to the maps: if $\lambda\mapsto\tau_\lambda(x)$ is $r$-Lipschitz, then
\[
d(\sigma_su,\sigma_sv)\le\lip(\tau_{h(s,u)})\,d(u,v)+r\,|h(s,u)-h(s,v)| .
\]
If the maps $\tau_\lambda$ are uniformly Lipschitz \ref{E0} and $x\mapsto q_x$ is Lipschitz (in a sense which makes $h(s,\cdot)$ Lipschitz), the maps $\sigma_s$ are Lipschitz, and a smallness condition on the two terms, reminiscent of the condition $s+rt<1$ of \cite[Corollary 6.3]{OS26} (where $s$ denotes the contraction constant of hypothesis M1 there), makes them contracting. Under the mere Dini (or H\"older) regularity allowed by \ref{E2}, this fails. In Example~\ref{ex:beyondOS} we have $F_x(\lambda)=\lambda+\eta\psi(x)(\lambda^2-\lambda)$ with $\psi(x)=2x^\alpha-1$. By implicit differentiation, $h(s,x)$ is an increasing function of $\psi(x)$, with
\[
\frac{\partial h}{\partial\psi}=\frac{\eta\,\lambda(1-\lambda)}{g(x,\lambda)}\Big|_{\lambda=h(s,x)}>0,
\]
so that, writing $h(s,x)=H(s,\psi(x))$, the derivative $\partial H/\partial\psi$ is continuous and positive on $(0,1)\times[-1,1]$; hence $c_s:=\min_{\psi\in[-1,1]}\partial H/\partial\psi(s,\psi)$ is positive and depends continuously on $s$, and, by the mean value theorem, $|h(s,u)-h(s,0)|\ge c_s\,|\psi(u)-\psi(0)|=2c_su^\alpha$ for all $s\in(0,1)$ and $u\in[0,1]$. Moreover, for $\lambda$ close to $0$, say $\lambda\le\lambda_1$, there is no clipping in $\tau_\lambda(0)=\pi(\lambda(1-e^{\theta(\lambda)}))$ and $\frac{d}{d\lambda}\tau_\lambda(0)=1-e^{\theta(\lambda)}-2\beta\lambda e^{\theta(\lambda)}\ge\frac12(1-e^{-\beta-\gamma})>0$. Since $F_x(\lambda)=\lambda\big(1-\eta\psi(x)(1-\lambda)\big)\ge(1-\eta)\lambda$, we have $h(s,x)\le s/(1-\eta)$, so that for $s\le s_0:=(1-\eta)\lambda_1$ all the indices $h(s,u)$, $u\in[0,1]$, lie in $[0,\lambda_1]$. Writing $\sigma_s(u)-\sigma_s(0)=[\tau_{h(s,u)}(u)-\tau_{h(s,u)}(0)]+[\tau_{h(s,u)}(0)-\tau_{h(s,0)}(0)]$, the first bracket is nonnegative, since $\pi$ and each affine map $x\mapsto\lambda+e^{\theta(\lambda)}(x-\lambda)$ are nondecreasing, and the second is at least $c\,u^\alpha$, with $c>0$ independent of $s$, for every $s$ in some interval $[s_1,s_0]\subseteq(0,1)$ (on such an interval the constants $c_s$ and the lower bound on $\frac{d}{d\lambda}\tau_\lambda(0)$ are uniform). Hence
\[
\frac{d(\sigma_su,\sigma_s0)}{d(u,0)}\ge c\,u^{\alpha-1}\longrightarrow\infty\qquad(u\to0),\quad s\in[s_1,s_0],
\]
so the maps $\sigma_s$ are not Lipschitz, \ref{E0} fails for them, and so does the truncated logarithmic contraction \ref{E1}: $\int_0^1\max\{\log\frac{d(\sigma_su,\sigma_s0)}{u},-K\}\,ds\ge(s_0-s_1)\big((\alpha-1)\log u+\log c\big)-K\to+\infty$ as $u\to0$. Thus this fixed-measure representation of the system violates the hypotheses of the constant case, while the place-dependent formulation satisfies \ref{E0}--\ref{E2}. (This does not exclude other continuous representations with a fixed probability.)
\end{remark}

\begin{remark}[The structural difference]
The difference between the two settings is visible in the path measures: in the fixed-measure case $P_x=\nu^{\otimes\N}$ for every $x$, whereas in general $P_x\ne P_y$ whenever $q_x\ne q_y$ (the laws of $\om_1$ differ), but, under \ref{E0}--\ref{E2}, $P_x\sim P_y$ for all $x,y$ (Lemma~\ref{lem:abscont}); controlling this equivalence is the main new ingredient with respect to the constant case. (Non-constant densities do not imply $P_x\ne P_y$ for every pair $x\ne y$: if $q_x=q_y$ and $\tau_\lambda(x)=\tau_\lambda(y)$ for every $\lambda$, then $P_x=P_y$; and \ref{E2} alone does not imply $P_x\sim P_y$: for two identity maps with weights $p_1(x)\ne p_1(y)$, the laws $P_x=q_x^{\otimes\N}$ and $P_y=q_y^{\otimes\N}$ are mutually singular by the strong law of large numbers.) The dynamical consequences of place-dependence can be drastic: on a compact space, for a fixed probability and continuous uniformly contracting maps the invariant measure is always unique \cite[Theorem 1]{Men98}, whereas two affine contractions of $[0,1]$ with continuous, strictly positive, place-dependent weights may have several invariant measures (Example~\ref{ex:BK}).
\end{remark}

\section{Proof of Theorem A}\label{sec:proofA}

The proof follows the structure of \cite{Elt87}: Lemma~\ref{lem:ergodic} corresponds to Elton's Lemma~1, Lemma~\ref{lem:contraction} to his Lemma~2 and Lemma~\ref{lem:abscont} to his Lemma~3. Since $X$ is not assumed to be compact, we first need the existence of invariant measures and the compactness of $\mI(\mR)$, which in \cite{Elt87} are taken from \cite{BDEG88}; we obtain them from a Lyapunov function. Throughout this section, $\mR$ is an IFSm on a proper metric space satisfying \ref{E0} and \ref{E1} (except in Section~\ref{subsec:proofcons}, which uses neither \ref{E0}--\ref{E2} nor Theorem~\ref{thm:A}); hypothesis \ref{E2} is used only from Section~\ref{subsec:abscont} on. To avoid trivialities we assume that $X$ has at least two points (if $X$ is a single point, all the statements are trivial). Then \ref{E1} implies $\log r\ge-K$, since $\max\{\ell,-K\}\ge-K$.

\subsection{A Lyapunov function and the existence of invariant measures}\label{subsec:lyapunov}

\begin{lemma}[Contraction of a power of the distance]\label{lem:power}
Assume \ref{E0} and \ref{E1}, let $M_0=\max\{K,\log S\}$ and let $\theta\in(0,1]$ satisfy $\theta<2|\log r|/(M_0^2e^{M_0})$. Then
\[
\int_\Lambda d(\tau_\lambda u,\tau_\lambda v)^\theta\,dq_u(\lambda)\le\rho\,d(u,v)^\theta\quad\text{for all }u,v\in X,
\]
where $\rho:=1+\theta\log r+\tfrac12\theta^2M_0^2e^{M_0}\in[\tfrac12,1)$.
\end{lemma}
\begin{proof}
The case $u=v$ is trivial. Let $u\ne v$ and put $Y(\lambda)=\max\{\ell(\lambda;u,v),-K\}$, so that $-K\le Y\le\log S$ and $|Y|\le M_0$. By Taylor's formula with Lagrange remainder, $e^z\le1+z+\frac12z^2e^{|z|}$ for $z\in\R$, hence
\[
e^{\theta Y}\le1+\theta Y+\tfrac12\theta^2M_0^2e^{\theta M_0}\le1+\theta Y+\tfrac12\theta^2M_0^2e^{M_0}.
\]
Integrating with respect to $q_u$ and using \ref{E1}, we get $\int e^{\theta Y}\,dq_u\le\rho$. Finally,
\[
\Big(\frac{d(\tau_\lambda u,\tau_\lambda v)}{d(u,v)}\Big)^\theta=e^{\theta\ell(\lambda;u,v)}\le e^{\theta Y(\lambda)}\qquad(\text{with }e^{-\infty}=0),
\]
and the choice of $\theta$ gives $\rho<1$. Moreover, since $-K\le\log r$ and $K\le M_0$, we have $\rho\ge1-\theta M_0+\frac12(\theta M_0)^2\ge\frac12$; positivity of $\rho$ is used in the iteration of Lemma~\ref{lem:drift}.
\end{proof}

\begin{lemma}[Lyapunov function]\label{lem:drift}
Let $\theta$ and $\rho$ be as in Lemma~\ref{lem:power}, fix $x_*\in X$ and let $V(x)=d(x,x_*)^\theta$. Then $b:=\sup_{\lambda\in\Lambda}d(\tau_\lambda x_*,x_*)^\theta<\infty$ and
\[
B_qV\le\rho V+b .
\]
Consequently, $\E_x[V(Z^x_n)]=B_q^nV(x)\le\rho^nV(x)+\frac b{1-\rho}$ for every $x\in X$ and $n\ge0$.
\end{lemma}
\begin{proof}
$b$ is finite because $\lambda\mapsto\tau_\lambda x_*$ is continuous on the compact space $\Lambda$. Since $0<\theta\le1$, $(\alpha+\beta)^\theta\le\alpha^\theta+\beta^\theta$ for $\alpha,\beta\ge0$; with the triangle inequality,
\[
d(\tau_\lambda x,x_*)^\theta\le d(\tau_\lambda x,\tau_\lambda x_*)^\theta+d(\tau_\lambda x_*,x_*)^\theta .
\]
Integrating with respect to $q_x$ and applying Lemma~\ref{lem:power} to the pair $(u,v)=(x,x_*)$ gives $B_qV(x)\le\rho V(x)+b$. By Proposition~\ref{prop:pathmeasure}(b), applied to the nonnegative function $V$ (by monotone convergence), $\E_x[V(Z^x_n)\mid\mF_{n-1}]=B_qV(Z^x_{n-1})\le\rho V(Z^x_{n-1})+b$, and the last claim follows by induction.
\end{proof}

\begin{proposition}\label{prop:existence}
Assume \ref{E0} and \ref{E1}, and let $\theta,\rho,V,b$ be as in Lemma~\ref{lem:drift}. Then $\mI(\mR)$ is a nonempty, convex and compact subset of $\mP(X)$, and every $\mu\in\mI(\mR)$ satisfies $\int V\,d\mu\le b/(1-\rho)$.
\end{proposition}
\begin{proof}
\emph{Existence.} Fix $x\in X$ and let $\eta_n=\frac1n\sum_{k=0}^{n-1}T_q^k\delta_x$. By Lemma~\ref{lem:drift}, $\int V\,d\eta_n\le V(x)+b/(1-\rho)=:c_x$ for all $n$, and by Markov's inequality
\[
\eta_n\big(X\setminus\overline{B}(x_*,R^{1/\theta})\big)=\eta_n(\{V>R\})\le c_x/R .
\]
Since closed balls are compact ($X$ is proper), $(\eta_n)$ is tight, and by Prokhorov's theorem it has a weakly convergent subsequence $\eta_{n_i}\to\eta$. For $f\in C_b(X)$,
\[
\int f\,dT_q\eta_{n_i}-\int f\,d\eta_{n_i}=\frac{1}{n_i}\big(B_q^{n_i}f(x)-f(x)\big)\to0,
\]
and $\int f\,dT_q\eta_{n_i}=\int B_qf\,d\eta_{n_i}\to\int B_qf\,d\eta=\int f\,dT_q\eta$ because $B_qf\in C_b(X)$ (Lemma~\ref{lem:feller}). Hence $T_q\eta=\eta$.

\emph{Moment bound.} Let $\mu\in\mI(\mR)$ and $R>0$. Since $\mu$ is invariant and $B_q^n(V\wedge R)\le\min\{B_q^nV,R\}$,
\[
\int(V\wedge R)\,d\mu=\int B_q^n(V\wedge R)\,d\mu\le\int\min\Big\{\rho^nV+\frac b{1-\rho},\,R\Big\}\,d\mu .
\]
As $n\to\infty$ the integrand converges pointwise to $\min\{b/(1-\rho),R\}$ and is bounded by $R$, so by dominated convergence $\int(V\wedge R)\,d\mu\le b/(1-\rho)$. Letting $R\to\infty$, monotone convergence gives $\int V\,d\mu\le b/(1-\rho)$.

\emph{Compactness.} The set $\mathcal M=\{\mu\in\mP(X):\int V\,d\mu\le b/(1-\rho)\}$ is tight, by Markov's inequality as above, and closed, because $\mu\mapsto\int V\,d\mu$ is lower semicontinuous for the weak topology ($V$ is continuous and nonnegative). By Prokhorov's theorem $\mathcal M$ is compact. Since $\mI(\mR)\subseteq\mathcal M$ is closed and convex (Lemma~\ref{lem:feller}), it is compact and convex.
\end{proof}

\subsection{Exponential approach of trajectories}

\begin{lemma}\label{lem:contraction}
Assume \ref{E0} and \ref{E1}, and let $r_1\in(r,1)$. For $x\neq y$ in $X$ write $x_n=Z^x_n$ and $y_n=Z^y_n$; both trajectories are driven by the same $\om$. Then:
\begin{enumerate}[label=(\roman*)]
\item $P_x$-almost surely, $\displaystyle\limsup_{n\to\infty}\frac1n\log d(x_n,y_n)\le\log r$ (with the convention $\log0=-\infty$);
\item for every $\ve>0$ there is $n_\ve\in\N$ such that $P_x\big(d(x_n,y_n)\le r_1^n\,d(x,y)\text{ for all }n\ge n_\ve\big)>1-\ve$;
\item $P_x$-almost surely, $d(x_n,y_n)\to0$.
\end{enumerate}
\end{lemma}
\begin{proof}
\emph{Step 1: a supermartingale-type sequence.} For $n\ge1$ define
\[
X_n=\begin{cases}\max\{\ell(\om_n;x_{n-1},y_{n-1}),-K\}, & \text{if }x_{n-1}\ne y_{n-1},\\ \log r, & \text{if }x_{n-1}=y_{n-1}.\end{cases}
\]
Since $x_{n-1},y_{n-1}$ are $\mF_{n-1}$-measurable, $X_n$ is $\mF_n$-measurable, and by \ref{E0}, $|X_n|\le M_0$, where $M_0=\max\{K,\log S\}$ is as in Lemma~\ref{lem:power} (recall that $|\log r|\le K$). By Proposition~\ref{prop:pathmeasure}(b), applied with $Y=(x_{n-1},y_{n-1})$, and by \ref{E1} applied to the pair $(u,v)=(x_{n-1},y_{n-1})$,
\[
\E_x[X_n\mid\mF_{n-1}]=\int_\Lambda\max\{\ell(\lambda;x_{n-1},y_{n-1}),-K\}\,dq_{x_{n-1}}(\lambda)\le\log r\quad\text{on }\{x_{n-1}\ne y_{n-1}\},
\]
and $\E_x[X_n\mid\mF_{n-1}]=\log r$ on $\{x_{n-1}=y_{n-1}\}$. We stress that it is the conditional law $q_{x_{n-1}}$ of $\om_n$ under $P_x$ that appears here, which is why \ref{E1} is stated with $q_u$.

\emph{Step 2: law of large numbers.} Let $D_n=X_n-\E_x[X_n\mid\mF_{n-1}]$. Then $(D_n)$ is a martingale difference sequence with $|D_n|\le2M_0$, so by Lemma~\ref{lem:SLLN}, $\frac1n\sum_{k=1}^nD_k\to0$ $P_x$-a.s. Since $X_k=D_k+\E_x[X_k\mid\mF_{k-1}]\le D_k+\log r$,
\begin{equation}\label{eq:limsupX}
\limsup_{n\to\infty}\frac1n\sum_{k=1}^nX_k\le\log r\qquad P_x\text{-a.s.}
\end{equation}

\emph{Step 3: telescoping.} Let $N_0(\om)=\inf\{n\ge1:x_n=y_n\}\in\N\cup\{\infty\}$. If $x_n=y_n$, then $x_m=y_m$ for every $m\ge n$, since the same maps are applied to both points; thus $d(x_n,y_n)=0$ for $n\ge N_0$. For $n<N_0$, all the distances involved are positive and
\[
\log\frac{d(x_n,y_n)}{d(x,y)}=\sum_{k=1}^n\log\frac{d(x_k,y_k)}{d(x_{k-1},y_{k-1})}=\sum_{k=1}^n\ell(\om_k;x_{k-1},y_{k-1})\le\sum_{k=1}^nX_k .
\]
Together with \eqref{eq:limsupX}, this proves (i). By (i), the random variable $N(\om)=\inf\{m:\ d(x_n,y_n)\le r_1^nd(x,y)\text{ for all }n\ge m\}$ is finite $P_x$-a.s., so there is $n_\ve$ with $P_x(N>n_\ve)<\ve$, which is (ii). Item (iii) follows from (i).
\end{proof}

\subsection{Equivalence of the path measures}\label{subsec:abscont}

Under \ref{E2}, formula \eqref{eq:iterated} shows that the restriction of $P_x$ to $\mF_n$, seen as a measure on $\Lambda^n$, has density $\prod_{k=1}^ng(x_{k-1}(\om),\om_k)$ with respect to $\nu^{\otimes n}$, where $x_k=Z^x_k$. Since $g>0$, for $x,y\in X$ and $A\in\mF_n$ we get the change of measure formula
\begin{equation}\label{eq:RN}
P_y(A)=\int_AR_n\,dP_x,\qquad R_n(\om)=\prod_{k=1}^n\frac{g(y_{k-1}(\om),\om_k)}{g(x_{k-1}(\om),\om_k)},
\end{equation}
where $y_k=Z^y_k$, and by \ref{E2},
\begin{equation}\label{eq:RNbound}
\log R_n\le\sum_{k=1}^n\vp\big(d(x_{k-1},y_{k-1})\big).
\end{equation}

\begin{lemma}\label{lem:abscont}
Assume \ref{E0}, \ref{E1} and \ref{E2}. Then $P_y\ll P_x$ for all $x,y\in X$; hence $P_x$ and $P_y$ are equivalent.
\end{lemma}
\begin{proof}
Let $x\neq y$, fix $r_1\in(r,1)$ and put $\Sigma_\vp:=\sum_{j\ge0}\vp(r_1^jd(x,y))$, which is finite by Lemma~\ref{lem:dini}. Let $E\in\mF$ with $P_x(E)=0$, and let $\ve>0$. We show that $P_y(E)<\ve$.

\emph{Step 1 (a good set of large $P_y$-measure).} Apply Lemma~\ref{lem:contraction}(ii) under $P_y$ to the pair $(y,x)$ (this is allowed since \ref{E1} holds for every pair of points): there is $m\in\N$ such that
\[
Q:=\{\om:\ d(x_k,y_k)\le r_1^k\,d(x,y)\ \text{for all }k\ge m\}\quad\text{satisfies}\quad P_y(\Om\setminus Q)<\ve/2 .
\]
For $n\ge m$ let $Q_n=\{\om:\ d(x_k,y_k)\le r_1^kd(x,y)\text{ for }m\le k\le n\}\in\mF_n$, and let $Q_n=\Om$ for $n<m$. Then $Q\subseteq Q_n$ for all $n$.

\emph{Step 2 (the density is bounded on the good set).} Let $\om\in Q_n$. By \ref{E0}, $d(x_{k-1},y_{k-1})\le S^{k-1}d(x,y)\le S^md(x,y)$ for $k-1<m$, so in \eqref{eq:RNbound} the terms with $k-1<m$ are bounded by $\vp(S^md(x,y))$; for $k-1\ge m$ we have $d(x_{k-1},y_{k-1})\le r_1^{k-1}d(x,y)$. Hence
\[
\log R_n(\om)\le m\,\vp\big(S^md(x,y)\big)+\sum_{k-1\ge m}\vp\big(r_1^{k-1}d(x,y)\big)\le m\,\vp\big(S^md(x,y)\big)+\Sigma_\vp=:\log C_m .
\]

\emph{Step 3 (approximation by cylinders).} The class $\bigcup_n\mF_n$ is an algebra which generates $\mF$, and $P_x$ is the unique extension of its (countably additive) restriction to this algebra. By the Carath\'eodory construction, this extension coincides on $\mF$ with the outer measure induced by the restriction, so $P_x(E)=\inf\{\sum_jP_x(B_j):E\subseteq\bigcup_jB_j,\ B_j\in\bigcup_n\mF_n\}$. Hence there are sets $B_j\in\mF_{n_j}$ covering $E$ with $\sum_jP_x(B_j)<\ve/(2C_m)$; replacing $B_j$ by $A_j=B_j\setminus(B_1\cup\cdots\cup B_{j-1})\in\mF_{\max\{n_1,\dots,n_j\}}$ we may assume that the sets are pairwise disjoint; we keep the notation $A_j\in\mF_{n_j}$. By \eqref{eq:RN} and Step~2,
\[
P_y(Q\cap A_j)\le P_y(Q_{n_j}\cap A_j)=\int_{Q_{n_j}\cap A_j}R_{n_j}\,dP_x\le C_m\,P_x(A_j).
\]
Therefore
\[
P_y(E)\le P_y(\Om\setminus Q)+\sum_jP_y(Q\cap A_j)<\frac\ve2+C_m\sum_jP_x(A_j)<\ve .
\]
Since $\ve$ is arbitrary, $P_y(E)=0$.
\end{proof}

\begin{remark}
When $q_x\equiv q$, Lemma~\ref{lem:abscont} is trivial since $P_x=q^{\otimes\N}$ for every $x$. In general $P_x\neq P_y$, and without a common reference measure they can be mutually singular (Example~\ref{ex:deterministic}). Even with a common reference measure, $P_x$ and $P_y$ may be singular if the products $R_n$ in \eqref{eq:RN} are unbounded; compare with Kakutani's dichotomy for infinite product measures \cite{Kak48}. This is why a summability condition such as Dini's is natural for this method. Moreover, some condition of this kind is necessary for the conclusion of Theorem~\ref{thm:A}: in Example~\ref{ex:BK} all the hypotheses hold except Dini's condition, and the invariant measure is not unique. By Kakutani's theorem, for product measures equivalence is characterized by the summability of squared Hellinger distances, which behave like $\vp^2$; it would be interesting to know whether a square-summability condition such as $\int_0^1\vp(t)^2t^{-1}\,dt<\infty$, in the spirit of \cite{JO03}, suffices for the conclusion of Theorem~\ref{thm:A}.
\end{remark}

\subsection{Proof of Theorem~\ref{thm:A}}

\emph{Step 0 (setting).} By Proposition~\ref{prop:existence}, $\mI(\mR)$ is a nonempty, convex and compact subset of $\mP(X)$, which is a subset of the locally convex space $\mathcal M(X)$ of finite signed Borel measures endowed with the weak topology $\sigma(\mathcal M(X),C_b(X))$. The weak topology of $\mP(X)$ is the trace of $\sigma(\mathcal M(X),C_b(X))$, so $\mI(\mR)$ is also compact in $\mathcal M(X)$, and $\sigma(\mathcal M(X),C_b(X))$ is Hausdorff because $C_b(X)$ separates finite signed Borel measures on a metric space. By the Krein--Milman theorem \cite[Theorem 3.23]{Rud91}, $\mI(\mR)$ has an extreme point $\mu_1$. Fix a countable set $\mathcal D\subseteq C_c(X)$ which is dense in $C_c(X)$ for the supremum norm, as in Lemma~\ref{lem:vague}. Every $f\in\mathcal D$ is bounded and uniformly continuous.

\emph{Step 1 (one good starting point).} The probability $\mu_1$ is an extreme point of the set of stationary distributions of the kernel $p$ of Proposition~\ref{prop:pathmeasure}(d), which coincides with $\mI(\mR)$. By Lemma~\ref{lem:ergodic}, the stationary chain $\PP_{\mu_1}$ is ergodic, and Birkhoff's ergodic theorem \cite[Theorem 1.14]{Wal82}, applied to the shift $\Theta$ on $(X^{\N_0},\PP_{\mu_1})$ and to the bounded functions $\underline z\mapsto f(z_0)$, gives, for each $f\in\mathcal D$,
\[
\frac1n\sum_{k=0}^{n-1}f(z_k)\to\int f\,d\mu_1\qquad\text{for }\PP_{\mu_1}\text{-almost every }\underline z=(z_k)_{k\ge0}\in X^{\N_0}.
\]
Translating to $X\times\Om$, the Borel set
\[
G=\Big\{(x,\om)\in X\times\Om:\ \frac1n\bS_n f(x,\om)\to\int f\,d\mu_1\ \text{for all }f\in\mathcal D\Big\}
\]
satisfies $1=m_{\mu_1}(G)=\int_XP_x(G^x)\,d\mu_1(x)$, where $G^x=\{\om:(x,\om)\in G\}$. Hence $P_x(G^x)=1$ for $\mu_1$-almost every $x$; fix one such point $x_0$.

\emph{Step 2 (every starting point).} Let $y\in X$. By Lemma~\ref{lem:abscont}, $P_y(G^{x_0})=1$: for $P_y$-almost every $\om$, the trajectory of the point $x_0$ \emph{driven by $\om$} equidistributes with respect to $\mu_1$, along the functions of $\mathcal D$. By Lemma~\ref{lem:contraction}(iii), applied under $P_y$ to the pair $(y,x_0)$, there is $H_y\in\mF$ with $P_y(H_y)=1$ such that $d(Z^y_n(\om),Z^{x_0}_n(\om))\to0$ for $\om\in H_y$. Each $f\in\mathcal D$ is uniformly continuous, so for $\om\in H_y$,
\[
\big|\frac1n\bS_n f(y,\om)-\frac1n\bS_n f(x_0,\om)\big|\le\frac1n\sum_{k=0}^{n-1}\big|f(Z^y_k(\om))-f(Z^{x_0}_k(\om))\big|\longrightarrow0
\]
(the Ces\`aro averages of a sequence converging to $0$ converge to $0$). Thus, for $\om\in G_y:=G^{x_0}\cap H_y$, which has full $P_y$-measure, $\frac1n\bS_n f(y,\om)\to\int f\,d\mu_1$ for all $f\in\mathcal D$. In other words, the empirical measures $\nu_n=\frac1n\sum_{k<n}\delta_{Z^y_k(\om)}$ satisfy $\int f\,d\nu_n\to\int f\,d\mu_1$ for $f\in\mathcal D$, and Lemma~\ref{lem:vague} shows that $\nu_n\to\mu_1$ weakly, that is, $\frac1n\bS_n f(y,\om)\to\int f\,d\mu_1$ for every $f\in C_b(X)$.

\emph{Step 3 (uniqueness).} Let $\mu'\in\mI(\mR)$ and $f\in C_b(X)$. By invariance and Proposition~\ref{prop:pathmeasure}(b),
\[
\int f\,d\mu'=\int f\,d\Big(\frac1n\sum_{k=0}^{n-1}T_q^k\mu'\Big)=\int_X\E_x\big[\frac1n\bS_n f(x,\cdot)\big]\,d\mu'(x).
\]
By Step~2, $\frac1n\bS_n f(x,\cdot)\to\int f\,d\mu_1$ $P_x$-almost surely for every $x$, and $|\frac1n\bS_n f|\le\|f\|_\infty$; by dominated convergence (first in $\om$, then in $x$) the right-hand side converges to $\int f\,d\mu_1$. Hence $\mu'=\mu_1$, and $\mI(\mR)=\{\mu\}$ with $\mu=\mu_1$. The moment bound in (a) is Proposition~\ref{prop:existence} (for $x_*$ fixed in Lemma~\ref{lem:drift}; for another point $x_*'$ use $d(x,x_*')^\theta\le d(x,x_*)^\theta+d(x_*,x_*')^\theta$). This proves (a), and (b) is Step~2 with $G_x$ as constructed there.

\emph{Step 4.} By (b), $\mR$ satisfies the ergodic theorem (Definition~\ref{def:ET}) with respect to $\mu$. Item (c) therefore follows from Proposition~\ref{cor:consequences}(a), whose proof in Section~\ref{subsec:proofcons} uses only Definition~\ref{def:ET} and does not rely on Theorem~\ref{thm:A}, so that the argument is not circular. (Item (c) also follows from Corollary~\ref{cor:KuS} below, since the Ces\`aro averages of a weakly convergent sequence converge to the same limit.) \hfill$\blacksquare$

\begin{remark}[Uniqueness via asymptotic couplings]\label{rem:HMS}
The uniqueness part of Theorem~\ref{thm:A}(a) can also be obtained from the criterion of Hairer, Mattingly and Scheutzow \cite[Theorem~1.1]{HMS11}: two ergodic invariant probabilities $\mu_1,\mu_2$ of a Markov chain on a Polish space coincide if there is a measure $\Gamma$ on $X^{\N_0}\times X^{\N_0}$ whose marginals are absolutely continuous with respect to $\PP_{\mu_1}$ and $\PP_{\mu_2}$ and which gives positive mass to the pairs of sequences $(z,z')$ with $d(z_n,z'_n)\to0$. Under \ref{E0}--\ref{E2}, let $\Gamma$ be the law of $\big((Z^x_n(\om))_n,(Z^y_n(\om))_n\big)$, where $(x,y)$ has law $\mu_1\otimes\mu_2$ and, given $(x,y)$, $\om$ has law $P_x$. The first marginal is $\PP_{\mu_1}$. If $E\subseteq X^{\N_0}$ is Borel and $\PP_{\mu_2}(E)=0$, then $P_y\{\om:(Z^y_n(\om))_n\in E\}=0$ for $\mu_2$-almost every $y$, hence, by Lemma~\ref{lem:abscont}, $P_x\{\om:(Z^y_n(\om))_n\in E\}=0$ for every $x$ and $\mu_2$-almost every $y$; so the second marginal is absolutely continuous with respect to $\PP_{\mu_2}$. Finally $\Gamma$ is concentrated on $\{d(z_n,z'_n)\to0\}$ by Lemma~\ref{lem:contraction}(iii). Since extreme invariant probabilities are ergodic (Lemma~\ref{lem:ergodic}) and $\mI(\mR)$ is a nonempty compact convex set (Proposition~\ref{prop:existence}), the Krein--Milman theorem gives $\#\mI(\mR)=1$. The pathwise statement (b) for every starting point is not a consequence of this criterion; it is the content of Steps~1--2 above.
\end{remark}

\begin{corollary}[Convergence of the transition probabilities]\label{cor:KuS}
Assume \ref{E0}, \ref{E1} and \ref{E2}, and let $\mu$ be the invariant probability of Theorem~\ref{thm:A}. Then $T_q^n\eta\to\mu$ weakly for every $\eta\in\mP(X)$; in particular $T_q^n\delta_x\to\mu$ weakly for every $x\in X$.
\end{corollary}
\begin{proof}
We apply \cite[Corollary~4]{KuS18}, which concerns a Markov chain on a Polish space $(E,\varrho)$ and a bounded metric $d$ on $E$ which is continuous with respect to $\varrho$. If the chain is $d$-Feller and if, for every pair $(x,y)$, there is a measure $\xi_{x,y}$ on $E^{\N_0}\times E^{\N_0}$ whose first marginal is equivalent to the law $\PP_x$ of the chain started at $x$, whose second marginal is absolutely continuous with respect to $\PP_y$, and such that $\xi_{x,y}\big(d(z_n,z'_n)\le\ve\big)\to1$ for every $\ve>0$, then there is at most one invariant probability and, if it exists, the $n$-step transition probabilities from every point converge weakly to it. Here $E=X$, $\varrho$ is the metric of $X$ and $d=\min\{\varrho,1\}$, which defines the same topology, so that $d$-Feller is the Feller property of Lemma~\ref{lem:feller}(a). For $x,y\in X$ let $\xi_{x,y}$ be the law of $\big((Z^x_n)_{n\ge0},(Z^y_n)_{n\ge0}\big)$ under $P_y$. Its second marginal is $\PP_y$. Its first marginal is the image of $P_y$ under $\om\mapsto(Z^x_n(\om))_{n\ge0}$; since $P_y\sim P_x$ (Lemma~\ref{lem:abscont}), it is equivalent to the image of $P_x$ under the same map, which is $\PP_x$. Finally, $d(Z^x_n,Z^y_n)\to0$ $P_y$-almost surely by Lemma~\ref{lem:contraction}(iii), applied under $P_y$ to the pair $(y,x)$. Hence $T_q^n\delta_x\to\mu$ weakly for every $x$, and for $\eta\in\mP(X)$ and $f\in C_b(X)$, $\int f\,dT_q^n\eta=\int B_q^nf\,d\eta\to\int f\,d\mu$ by dominated convergence.
\end{proof}

\begin{remark}\label{rem:FL}
	For finitely many maps under Elton's hypotheses, the convergence $T_q^n\nu\to\mu$ for every $\nu\in\mP(X)$ is already in \cite[Theorem~2.1]{BDEG88}, where $\mu$ is shown to be attractive.
	For finitely many uniformly contracting maps of a compact space with Dini weights, Corollary~\ref{cor:KuS} is contained in the classical result of Fan and Lau \cite[Theorem~1.1]{FL99}, in the normalized case $h\equiv1$, $\rho=1$: there is a unique invariant probability $\mu$ and $T_q^n\eta\to\mu$ for every $\eta\in\mP(X)$. (In \cite{FL99} the weights are evaluated at the image, $Tf(x)=\sum_j p_j(\tau_jx)f(\tau_jx)$, but $p_j\circ\tau_j$ is again Dini.) Corollary~\ref{cor:KuS} extends this to non-compact $X$, to compact families of maps with general place-dependent measures $q_x$, and to contraction only on average, as in \ref{E0}--\ref{E2}.
\end{remark}

\begin{remark}[The H\"older case via exponential convergence]\label{rem:KSroute}
Assume \ref{E0}--\ref{E2} and, in addition,
\[
\textup{(H)}\qquad \overline{\vp}:=\sup_{t\ge0}\vp(t)<\infty\quad\text{and}\quad \vp(t)\le C_\vp t^\beta\ \ (0<t\le1),\quad\text{for some }C_\vp,\beta>0
\]
(when $X$ is compact the first condition is automatic). Then all the conclusions of Theorem~\ref{thm:A} and of Corollary~\ref{cor:KuS}, the latter with an exponential rate, can be obtained from \cite[Proposition~3.1]{KS20}, as follows. Fix $\theta$ and $\rho$ as in Lemma~\ref{lem:power}, a point $\bar x\in X$, the metric $\bar d=d^\theta$ (which defines the same topology and the same Cauchy sequences as $d$) and $\alpha=\frac{1+\rho}2$. Hypothesis B1 of \cite{KS20}, with constant $\alpha$, is Lemma~\ref{lem:power}, and B2 holds because $b:=\sup_\lambda\bar d(\tau_\lambda\bar x,\bar x)<\infty$. By \ref{E2}, $|g(x,\cdot)-g(y,\cdot)|\le g(x,\cdot)\big(e^{\vp(d(x,y))}-1\big)$, so that $\|q_x-q_y\|_{TV}\le e^{\vp(d(x,y))}-1\le C_\vp e^{C_\vp}d(x,y)^\beta$ if $d(x,y)\le1$, and $\|q_x-q_y\|_{TV}\le2$ always; this is the H\"older condition B3 with respect to $\bar d$, with exponent $\min\{1,\beta/\theta\}$. For B4, let $x\ne y$ and $R(\lambda)=\bar d(\tau_\lambda x,\tau_\lambda y)/\bar d(x,y)$; by Markov's inequality and Lemma~\ref{lem:power}, $q_x(R>\alpha)\le\rho/\alpha$, and since $\min\{g(x,\cdot),g(y,\cdot)\}\ge e^{-\overline{\vp}}g(x,\cdot)$,
\[
(q_x\wedge q_y)(\{R\le\alpha\})\ge e^{-\overline{\vp}}\Big(1-\frac\rho\alpha\Big)=e^{-\overline{\vp}}\,\frac{1-\rho}{1+\rho}>0 .
\]
Hence \cite[Proposition~3.1]{KS20} gives the uniqueness of $\mu$ and constants $C>0$, $\kappa\in(0,1)$ with $\|T_q^n\delta_y-\mu\|_{FM}\le C\kappa^n(1+\bar d(y,\bar x))$, where $\|\cdot\|_{FM}$ is the Fortet--Mourier distance built from $\bar d$. The strong law from every starting point then follows from Shirikyan's argument \cite{Shi03}, which we reproduce. Let $f$ be bounded and $\bar d$-Lipschitz, $\tilde f=f-\int f\,d\mu$ and $c_f=\max\{\|f\|_\infty,\lip_{\bar d}(f)\}$; then $|B_q^j\tilde f(y)|\le c_fC\kappa^j(1+\bar d(y,\bar x))$. By B1 and B2, $\E_x\bar d(Z^x_k,\bar x)\le\bar d(x,\bar x)+b/(1-\rho)$ for all $k$, so for $k<l$, using $\E_x[\tilde f(Z^x_l)\mid\mF_k]=B_q^{l-k}\tilde f(Z^x_k)$,
\[
\big|\E_x[\tilde f(Z^x_k)\tilde f(Z^x_l)]\big|\le2\|f\|_\infty c_fC\kappa^{l-k}\Big(1+\bar d(x,\bar x)+\frac b{1-\rho}\Big),
\]
and $S_n=\sum_{k<n}\tilde f(Z^x_k)$ satisfies $\E_xS_n^2\le A_xn$ for a constant $A_x$. By Chebyshev's inequality and the Borel--Cantelli lemma, $S_{m^2}/m^2\to0$ $P_x$-almost surely, and since $|S_n-S_{m^2}|\le2\|f\|_\infty(2m+1)$ for $m^2\le n<(m+1)^2$, also $S_n/n\to0$. Bounded $d$-Lipschitz functions are $\bar d$-Lipschitz, and a countable family of them is dense in $C_c(X)$, so Lemma~\ref{lem:vague} gives Theorem~\ref{thm:A}(b). This applies when $X$ is compact and $\vp$ is H\"older, and to the first part of Example~\ref{ex:affine}, where $\vp(t)=\frac\eta{1-\eta}\min\{t,2\}$.

Without (H), \cite[Proposition~3.1]{KS20} need not apply: B3 can fail when $\vp$ is Dini but not H\"older (it fails in Remark~\ref{rem:hyp}(4)), and B4 may fail when $\vp$ is unbounded. The general Theorem~2.1 of \cite{KS20} allows the contracting part $Q_{x,y}$ of the coupling to live on a region $F\subseteq X^2$. If $\vp$ is H\"older near $0$ but unbounded, one can check its hypotheses A0--A3 with $F=\{\bar d<r\}$ and the synchronous subcoupling $Q_{x,y}(C)=\int\mathbf 1_C(\tau_\lambda x,\tau_\lambda y)\mathbf 1\{\bar d(\tau_\lambda x,\tau_\lambda y)<r\}\,(q_x\wedge q_y)(d\lambda)$, but we have not been able to verify A4, so we do not know whether this case is covered. If $\vp$ is Dini but not H\"older, every synchronous subcoupling satisfies $\|Q_{x,y}\|\le(q_x\wedge q_y)(\Lambda)=1-\frac12\|q_x-q_y\|_{TV}$, so that the mass it loses need not be H\"older in $d(x,y)$, and then A3 may fail; moreover, under Dini regularity exponential rates are not expected in general \cite[Section~1]{LS05}. For uniformly contracting maps on a compact space, \cite[Theorem~1]{LS05} gives the rate $O(1/n)$ under Dini's condition; since this rate is not summable, Shirikyan's argument above does not apply directly (on compact spaces the strong law follows anyway from Breiman's theorem). Elton's method, used in the proof of Theorem~\ref{thm:A}, needs no rate.
\end{remark}

\subsection{\texorpdfstring{Proof of Proposition~\ref{cor:consequences}}{Proof of Proposition 3.6}}\label{subsec:proofcons}

This proof uses only Definition~\ref{def:ET} and the general facts of Section~\ref{sec:prelim}; in particular it does not use \ref{E0}--\ref{E2} or Theorem~\ref{thm:A}. Let $\mathcal D\subseteq C_c(X)$ be a countable set which is dense in $C_c(X)$ for the supremum norm (Lemma~\ref{lem:vague}).

\emph{Uniqueness.} Let $\mu'\in\mI(\mR)$ and $f\in C_b(X)$. By invariance and Proposition~\ref{prop:pathmeasure}(b),
\[
\int f\,d\mu'=\int f\,d\Big(\frac1n\sum_{k=0}^{n-1}T_q^k\mu'\Big)=\int_X\E_x\big[\frac1n\bS_n f(x,\cdot)\big]\,d\mu'(x).
\]
By hypothesis, $\frac1n\bS_n f(x,\cdot)\to\int f\,d\mu$ $P_x$-almost surely for every $x$, and $|\frac1n\bS_n f|\le\|f\|_\infty$; by dominated convergence (first in $\om$, then in $x$) the right-hand side converges to $\int f\,d\mu$. Hence $\mu'=\mu$, and $\mu$ is the unique invariant probability.

(a) Let $\widetilde G=\{(x,\om):\frac1n\bS_n f(x,\om)\to\int f\,d\mu\ \forall f\in\mathcal D\}$, a Borel subset of $X\times\Om$. By Lemma~\ref{lem:vague}, on $\widetilde G$ the convergence holds for every $f\in C_b(X)$, and by hypothesis $P_x(\widetilde G^x)\ge P_x(G_x)=1$ for every $x$. Hence $m_\eta(\widetilde G)=\int P_x(\widetilde G^x)\,d\eta(x)=1$. Taking expectations and using dominated convergence and Proposition~\ref{prop:pathmeasure}(b),
\[
\int f\,d\Big(\frac1n\sum_{k=0}^{n-1}T_q^k\eta\Big)=\int_{X\times\Om}\frac1n\bS_n f\,dm_\eta\longrightarrow\int f\,d\mu ,\qquad f\in C_b(X).
\]

(b) For $\om\in G_x$ the empirical measures $\frac1n\sum_{k<n}\delta_{\taun{k}(x)}$ converge weakly to $\mu$; apply the portmanteau theorem \cite[Theorem 2.1]{Bil99}.

(c) Let $\{U_i\}_{i\in\N}$ be a countable base of the topology of $X$. For $\om\in G_x$, the portmanteau theorem gives $\liminf_n\frac1n\#\{k<n:\taun{k}(x)\in U_i\}\ge\mu(U_i)$, so every $U_i$ with $\mu(U_i)>0$ is visited infinitely often. If $z\in\supp\mu$ and $V$ is a neighbourhood of $z$, there is $U_i$ with $z\in U_i\subseteq V$, and $\mu(U_i)>0$. Hence $z$ is an accumulation point. \hfill$\blacksquare$

\section{Proof of Theorem B}\label{sec:proofC}

Let $\mK^*(X)$ be the set of nonempty compact subsets of $X$ with the Hausdorff distance $h$; it is a complete metric space since $X$ is complete. For $B\in\mK^*(X)$ put $F_0(B)=\bigcup_{\lambda\in\Lambda_0}\tau_\lambda(B)=\tau(\Lambda_0\times B)$, which is compact as the continuous image of a compact set. For $N\ge1$ consider the continuous map
\[
\Phi_N:\Lambda^N\times X\to X,\qquad\Phi_N(\lambda_1,\dots,\lambda_N,x)=\tau_{\lambda_1}\circ\tau_{\lambda_2}\circ\cdots\circ\tau_{\lambda_N}(x),
\]
and note that $Z^x_N(\om)=\Phi_N(\om_N,\om_{N-1},\dots,\om_1,x)$ and $F_0^N(B)=\Phi_N(\Lambda_0^N\times B)$.

\begin{lemma}[Attractor]\label{lem:attractor}
Assume CP1. Then $F_0$ has a unique fixed point $A_0$ in $\mK^*(X)$, and $h(F_0^n(B),A_0)\to0$ for every $B\in\mK^*(X)$.
\end{lemma}
\begin{proof}
This is classical \cite{Hut81,Lew93}; see also \cite[Theorem 5.1, Remark 5.3]{OS26} for compact $X$. For $B,C\in\mK^*(X)$, since every $\tau_{\lambda_M}\circ\cdots\circ\tau_{\lambda_1}$ with $\lambda_i\in\Lambda_0$ is $s$-Lipschitz,
\[
h\big(F_0^M(B),F_0^M(C)\big)\le\sup_{\lambda_i\in\Lambda_0}h\big(\tau_{\lambda_M}\circ\cdots\circ\tau_{\lambda_1}(B),\tau_{\lambda_M}\circ\cdots\circ\tau_{\lambda_1}(C)\big)\le s\,h(B,C).
\]
By the Banach fixed point theorem, $F_0^M$ has a unique fixed point $A_0$ and $F_0^{kM}(B)\to A_0$ for every $B$. Since $F_0^M(F_0(A_0))=F_0(F_0^M(A_0))=F_0(A_0)$, uniqueness gives $F_0(A_0)=A_0$, and any fixed point of $F_0$ is a fixed point of $F_0^M$. Finally, for $0\le j<M$, $F_0^{kM+j}(B)=F_0^{kM}(F_0^j(B))\to A_0$ as $k\to\infty$.
\end{proof}

\emph{Step 1: the random indices lie in $\Lambda_0$; proof of (b).} Since $q_z(\Lambda_0)=1$ for every $z$, the one-step Markov property gives $P_x(\om_n\in\Lambda_0\mid\mF_{n-1})=1$ for every $n$, hence $P_x(\om_n\in\Lambda_0\text{ for all }n)=1$. On this event $Z^x_n(\om)\in F_0^n(\{x\})$, and by Lemma~\ref{lem:attractor}, $d(Z^x_n,A_0)\le h(F_0^n(\{x\}),A_0)\to0$. This proves (b). More generally, if $K\in\mK^*(X)$ and $x\in K$, then $Z^x_n\in F_0^n(K)$ $P_x$-almost surely.

\emph{Existence of invariant probabilities.} Fix $x\in X$. The set $K_x=\overline{\bigcup_{n\ge0}F_0^n(\{x\})}$ is compact: a sequence in $\bigcup_nF_0^n(\{x\})$ either has infinitely many terms in one of the compact sets $F_0^n(\{x\})$, or has terms $y_k\in F_0^{n_k}(\{x\})$ with $n_k\to\infty$, and then $d(y_k,A_0)\le h(F_0^{n_k}(\{x\}),A_0)\to0$; in both cases it has a convergent subsequence. By Step~1, $T_q^n\delta_x(K_x)=P_x(Z^x_n\in K_x)=1$ for every $n$. Hence the probabilities $\eta_n=\frac1n\sum_{k<n}T_q^k\delta_x$ are concentrated on the compact set $K_x$, they have a weakly convergent subsequence, and its limit is invariant by the Krylov--Bogolyubov argument of Lemma~\ref{lem:feller}(b), which only uses the Feller property of Lemma~\ref{lem:feller}(a). Thus $\mI(\mR)\ne\emptyset$.

\emph{Step 2: $\supp\mu\subseteq A_0$.} Let $\mu\in\mI(\mR)$, $\ve>0$ and $\delta>0$. Since $\mu$ is a probability on a Polish space, there is a compact set $K$ with $\mu(K)>1-\ve$. By Lemma~\ref{lem:attractor} there is $n$ such that $F_0^n(K)$ is contained in the open $\delta$-neighbourhood $A_0^\delta$ of $A_0$. By invariance, Proposition~\ref{prop:pathmeasure}(b) and Step~1,
\begin{align*}
\mu(A_0^\delta)\ge\mu(F_0^n(K))&=(T_q^n\mu)(F_0^n(K))=\int_XP_x\big(Z^x_n\in F_0^n(K)\big)\,d\mu(x)\\
&\ge\int_KP_x\big(Z^x_n\in F_0^n(K)\big)\,d\mu(x)=\mu(K)>1-\ve .
\end{align*}
Hence $\mu(A_0^\delta)=1$ for every $\delta>0$. Since $A_0$ is closed, $A_0=\bigcap_jA_0^{1/j}$ and $\mu(A_0)=1$; thus $\supp\mu\subseteq A_0$.

\emph{Step 3: $A_0\subseteq\supp\mu$.} Let $a\in A_0$, let $U$ be an open neighbourhood of $a$, and choose $\ve>0$ with $B(a,\ve)\subseteq U$. Since $A_0=F_0(A_0)=\bigcup_{\lambda\in\Lambda_0}\tau_\lambda(A_0)$, there are $\alpha_1\in\Lambda_0$ and $a_1\in A_0$ with $a=\tau_{\alpha_1}(a_1)$; repeating the argument, we obtain $\alpha_1,\alpha_2,\dots\in\Lambda_0$ and $a_k\in A_0$ with $a=\Phi_k(\alpha_1,\dots,\alpha_k,a_k)$ for every $k$. By CP1, $\Phi_{kM}(\alpha_1,\dots,\alpha_{kM},\cdot)$ is a composition of $k$ blocks of $M$ maps, each block being $s$-Lipschitz, hence
\[
\diam\Phi_{kM}(\alpha_1,\dots,\alpha_{kM},A_0)\le s^k\diam(A_0).
\]
Choose $N=kM$ with $s^k\diam(A_0)<\ve/2$. Since $a=\Phi_N(\alpha_1,\dots,\alpha_N,a_N)$ with $a_N\in A_0$, we have $\Phi_N(\alpha_1,\dots,\alpha_N,x)\in B(a,\ve/2)$ for every $x\in A_0$. The map $\Phi_N$ is uniformly continuous on the compact set $\Lambda^N\times A_0$, so there is $\ve'>0$ such that $d(\Phi_N(\lambda,x),\Phi_N(\alpha,x))<\ve/2$ for every $x\in A_0$ whenever $d_\Lambda(\lambda_i,\alpha_i)<\ve'$ for $1\le i\le N$. Let
\[
V=\{\om\in\Om:\ d_\Lambda(\om_i,\alpha_{N+1-i})<\ve',\ 1\le i\le N\}.
\]
For $\om\in V$ and $x\in A_0$ we get $Z^x_N(\om)=\Phi_N(\om_N,\dots,\om_1,x)\in B(a,\ve)\subseteq U$. Moreover $P_x(V)>0$ for every $x$: by \eqref{eq:iterated},
\[
P_x(V)=\int_{V_1}\int_{V_2}\cdots\int_{V_{N-1}}q_{Z^x_{N-1}(\om)}(V_N)\,dq_{Z^x_{N-2}(\om)}(\om_{N-1})\cdots dq_x(\om_1),
\]
where $V_i=\{\lambda:d_\Lambda(\lambda,\alpha_{N+1-i})<\ve'\}$ is an open ball centred at a point of $\Lambda_0=\supp q_z$; hence $q_z(V_i)>0$ for every $z\in X$. Integrating, from the innermost integral outwards, a strictly positive function over a set of positive measure, we get $P_x(V)>0$. Consequently, using $\mu(A_0)=1$ from Step~2,
\[
\mu(U)=(T_q^N\mu)(U)=\int_XP_x(Z^x_N\in U)\,d\mu(x)\ge\int_{A_0}P_x(V)\,d\mu(x)>0 .
\]
As $U$ is arbitrary, $a\in\supp\mu$. This completes the proof of (a).

\emph{Step 4: chaos game.} Fix $x\in X$. We first show that, $P_x$-almost surely, every point of $A_0$ is an accumulation point of $(Z^x_n)_n$. Since $F_0^n(\{x\})\to A_0$, the set $K=\overline{\bigcup_{n\ge0}F_0^n(\{x\})}$ is compact (see the proof of existence above), $A_0\subseteq K$, and, $P_x$-almost surely, $Z^x_n\in K$ for all $n$. Let $U$ be an open set with $U\cap A_0\ne\emptyset$, pick $a\in U\cap A_0$ and $\ve>0$ with $B(a,\ve)\subseteq U$, and let $\alpha_1,\dots,\alpha_N\in\Lambda_0$, $a_N\in A_0$, $N=kM$, be as in Step~3, now with $k$ chosen so that $s^k\diam(K)<\ve/2$. Since $\Phi_N(\alpha_1,\dots,\alpha_N,\cdot)$ is $s^k$-Lipschitz and $a_N\in K$, it maps $K$ into $B(a,\ve/2)$, and by uniform continuity of $\Phi_N$ on $\Lambda^N\times K$ there is $\ve'>0$ such that $\Phi_N(\lambda_1,\dots,\lambda_N,z)\in U$ for all $z\in K$ whenever $\lambda_i\in W_i:=\{\lambda:d_\Lambda(\lambda,\alpha_i)<\ve'\}$. Each $W_i$ is an open ball centred at a point of $\Lambda_0=\supp q_z$, so $z\mapsto q_z(W_i)$ is lower semicontinuous (by the portmanteau theorem) and positive, and $p:=\prod_{i=1}^N\min_{z\in K}q_z(W_i)>0$. For $t\ge0$ let $V_t=\{\om:\om_{t+N+1-i}\in W_i,\ 1\le i\le N\}$; on $V_t\cap\{Z^x_t\in K\}$ we have $Z^x_{t+N}\in U$, and, by the one-step Markov property applied $N$ times, $P_x(V_t\mid\mF_t)\ge p$ almost surely. Hence $P_x\big(\bigcap_{j<J}(\Om\setminus V_{t+jN})\big)\le(1-p)^J$ for all $t,J$, so that, $P_x$-almost surely, $Z^x_n\in U$ for infinitely many $n$. Applying this to a countable base of open sets meeting $A_0$, we obtain a set of full $P_x$-measure on which every point of $A_0$ is an accumulation point of the trajectory and, by Step~1, $d(Z^x_k(\om),A_0)\to0$. Fix $\om$ in this set. Since $d(Z^x_k(\om),A_0)\to0$ and $A_0$ is compact, the trajectory is bounded, so the sets $T_K=\overline{\{Z^x_k(\om):k\ge K\}}$ are nonempty and compact ($X$ is proper). Their intersection $L(\om)=\bigcap_KT_K$ is the set of accumulation points of the trajectory. We have just shown that $A_0\subseteq L(\om)$, and by Step~1, $L(\om)\subseteq A_0$; thus $L(\om)=A_0$. Finally, a decreasing sequence of nonempty compact sets converges in the Hausdorff distance to its intersection: if $h(T_K,A_0)\ge\ve$ for all $K$, then, since $A_0\subseteq T_K$, there are points $t_K\in T_K$ with $d(t_K,A_0)\ge\ve$, and any limit point of $(t_K)$, which exists because $T_K\subseteq T_1$, belongs to $\bigcap_KT_K=A_0$, a contradiction. \hfill$\blacksquare$

\begin{remark}[The chaos game without the ergodic theorem]\label{rem:chaosnoET}
Part~(c) of Theorem~\ref{thm:C} requires neither the ergodic theorem nor the uniqueness of the invariant measure: Step~4 of the proof only uses the continuity of $x\mapsto q_x$, the common support $\Lambda_0$ and CP1. In particular the chaos game holds in Example~\ref{ex:BK}, where the invariant measure need not be unique, in line with \cite[Theorem~1]{BV11} for finitely many maps. When the ergodic theorem holds, the inclusion $A_0=\supp\mu\subseteq L(\om)$ also follows from Proposition~\ref{cor:consequences}(c).
\end{remark}

\section{Examples}\label{sec:examples}

\begin{example}[Uniqueness does not imply the ergodic theorem on non-compact spaces]\label{ex:breiman}
This example is mentioned in \cite{CS26}. Let $X=\R$, $\Lambda=\{1,2\}$, $\tau_1(x)=2x$, $\tau_2(x)=-2x$ and $q_x=\frac12(\delta_1+\delta_2)$. The associated chain is Feller and $\delta_0$ is invariant. It is the unique invariant probability: if $\mu$ is invariant, then, since $|Z_n|=2^n|Z_0|$, for every $R>0$ and $n\ge0$,
\[
\mu(\{|z|>R\})=\PP_\mu(|Z_n|>R)=\mu(\{|z|>2^{-n}R\})\xrightarrow[n\to\infty]{}\mu(\R\setminus\{0\}),
\]
so $\mu(\{|z|>R\})=\mu(\R\setminus\{0\})$ for every $R$, and letting $R\to\infty$ we get $\mu=\delta_0$. Nevertheless, for $x\ne0$ we have $|Z^x_n|=2^n|x|\to\infty$, so that $\frac1n\bS_n f(x,\om)\to0\ne f(0)=\int f\,d\delta_0$ for every $f\in C_c(\R)$ with $f(0)\ne0$. Thus the conclusion of Breiman's Theorem~\ref{thm:breiman} fails on the proper space $\R$; of course \ref{E1} fails here. Czudek and Szarek \cite{CS26} constructed a much subtler example of this kind, an e-chain on a connected locally compact space, answering a question of Stenflo \cite{Ste02}; their IFS consists of two maps of $[0,1)$ with probabilities $\frac12$, and conjugating by $x\mapsto\tan(\frac\pi2x)$ gives an example on the proper space $[0,\infty)$ \cite[Remark~6]{CS26}.
\end{example}

\begin{example}[Elton's setting]
Let $X$ be a proper metric space, $\Lambda=\{1,\dots,N\}$, $\tau_i$ Lipschitz, $p_i\ge\delta>0$ continuous with Dini moduli of continuity, and assume \eqref{eq:Elton-contraction}. By Propositions~\ref{prop:E1}(d) and \ref{prop:E2}(c), Theorem~\ref{thm:A} applies and gives Elton's theorem \cite{Elt87} together with the existence and uniqueness of the stationary distribution \cite{BDEG88}. No map needs to be a contraction.
\end{example}

\begin{example}[Random affine recursion with place-dependent law on $\R$]\label{ex:affine}
Let $X=\R$, $\Lambda=[0,1]$, let $\beta,\gamma>0$ and $\eta\in(0,1)$, and put
\[
\theta(\lambda)=\beta(2\lambda-1)-\gamma,\qquad\tau_\lambda(x)=e^{\theta(\lambda)}x+\lambda,\qquad dq_x(\lambda)=\big(1+\eta(2\lambda-1)\tanh x\big)\,d\lambda .
\]
The density $g(x,\lambda)=1+\eta(2\lambda-1)\tanh x$ satisfies $g\ge1-\eta>0$ and $\int_0^1g(x,\lambda)\,d\lambda=1$, and $\tau$ and $q$ are continuous. We have $\lip(\tau_\lambda)=c(\lambda):=e^{\theta(\lambda)}\in[e^{-\beta-\gamma},e^{\beta-\gamma}]$, so \ref{E0} holds, and, since $\int_0^1(2\lambda-1)\,d\lambda=0$ and $\int_0^1(2\lambda-1)^2\,d\lambda=\frac13$,
\[
\int_0^1\log c\,dq_x=\frac{\beta\eta\tanh x}{3}-\gamma\le\frac{\beta\eta}3-\gamma .
\]
Hence, if $\beta\eta<3\gamma$, \ref{E1} holds by Proposition~\ref{prop:E1}(c). Moreover $|\log g(x,\lambda)-\log g(y,\lambda)|\le\frac{\eta}{1-\eta}|\tanh x-\tanh y|\le\frac{\eta}{1-\eta}|x-y|$, so \ref{E2} holds. By Theorem~\ref{thm:A}, this IFSm has a unique invariant probability $\mu$ on $\R$, with a finite moment of some positive order, and the ergodic theorem holds for every starting point. When $\eta=0$ the chain is the classical random affine recursion $Z_n=A_nZ_{n-1}+B_n$ with i.i.d.\ coefficients and $\E\log A_n<0$ \cite{DF99}; for $\eta>0$ the law of the coefficients depends on the current position, so neither the backward iteration method nor Breiman's theorem (the space is not compact) is available (the uniqueness of $\mu$ and the strong law of large numbers for bounded Lipschitz functions can also be derived from \cite[Proposition~3.1]{KS20} and \cite{Shi03}, see the Introduction). For $\beta>\gamma$ some maps are expanding, so Theorem~\ref{thm:C} does not apply.

The same computation works with $\tanh$ replaced by any nondecreasing odd function $\chi:\R\to[-1,1]$ with a Dini modulus of continuity, and this gives examples which are beyond the reach of \cite{KS20}. For instance, let $A(t)=(2+\log(1/t))^{-2}$ for $0<t\le e^{-1}$, $A(0)=0$, as in Remark~\ref{rem:hyp}(4), and $\chi(x)=\operatorname{sgn}(x)\,A(\min\{|x|,e^{-1}\})$. Writing $\ell=2+\log(1/t)$, we have $A'(t)=2\ell^{-3}t^{-1}>0$ and $A''(t)=2t^{-2}\ell^{-4}(3-\ell)\le0$ on $(0,e^{-1}]$; hence $\chi$ is odd, nondecreasing, takes values in $[-\frac19,\frac19]$ and is concave on $[0,\infty)$ (it is concave and increasing on $[0,e^{-1}]$ and constant afterwards). Consequently $|\chi(x)-\chi(y)|\le2\chi(|x-y|)$ for all $x,y\in\R$ (for $x,y$ of the same sign by subadditivity of $\chi$ on $[0,\infty)$, and for $x>0>y$ because $\chi(x)+\chi(|y|)\le2\chi(\frac{x+|y|}2)\le2\chi(x-y)$). Moreover $\int_0^{1/e}\chi(t)\,t^{-1}dt=\int_3^\infty\ell^{-2}d\ell=\frac13$, but $\chi(t)/t^\alpha\to\infty$ as $t\to0$ for every $\alpha>0$. With $dq_x(\lambda)=(1+\eta(2\lambda-1)\chi(x))\,d\lambda$, \ref{E0} and \ref{E1} hold as above (now $\int_0^1\log c\,dq_x=\frac{\beta\eta \chi(x)}3-\gamma$), and \ref{E2} holds with the Dini modulus $\vp(t)=\frac{2\eta}{1-\eta}\chi(t)$. Since $\|q_x-q_0\|_{TV}=\frac\eta2|\chi(x)|$, the map $x\mapsto q_x$ is not H\"older continuous in total variation with respect to $|x-y|^\theta$ for any $\theta>0$, so the H\"older condition of \cite[Proposition~3.1]{KS20} fails, while Theorem~\ref{thm:A} applies.
\end{example}

\begin{example}[Gibbs families]\label{ex:gibbs}
	Let $(X,\tau)$ satisfy C1 with constant $s<1$, let $\nu\in\mP(\Lambda)$, and let $A:\Lambda\times X\to\R$ be continuous with $|A(\lambda,x)-A(\lambda,y)|\le\vp(d(x,y))$, $\vp$ Dini. Consider the (non-normalized) transfer operator $L_Af(x)=\int_\Lambda e^{A(\lambda,x)}f(\tau_\lambda x)\,d\nu(\lambda)$ and suppose that $L_A\psi=\rho_A\psi$ for some $\rho_A>0$ and some positive continuous $\psi$ such that $\log\psi$ has a Dini modulus of continuity $\vp_\psi$ (see \cite[Proposition 2.1]{MO25} and \cite{BOS23} for the existence of $\psi$, and \cite[Theorem~1.1]{FL99} for the classical case of finitely many contractions of a compact space with a Dini potential; the Dini regularity of $\log\psi$ is an additional assumption, not provided by these results: for the single map $\tau(x)=x/2$ of $[0,1]$ and $A(x)=(2+\log(1/x))^{-2}$ as in Remark~\ref{rem:hyp}(4), which falls within the setting of \cite{FL99}, one finds $\rho_A=1$ and $\log\psi(x)-\log\psi(0)=\sum_{k\ge0}A(2^{-k}x)$, which is of order $(\log(1/x))^{-1}$ as $x\to0$ and has no Dini modulus). Then
	\[
	\tilde A(\lambda,x)=A(\lambda,x)+\log\psi(\tau_\lambda x)-\log\psi(x)-\log\rho_A
	\]
	is normalized, since $\int e^{\tilde A(\lambda,x)}d\nu(\lambda)=L_A\psi(x)/(\rho_A\psi(x))=1$, and $dq_x=e^{\tilde A(\cdot,x)}d\nu$ defines an IFSm (the Doob transform of $L_A$). Moreover, since $\vp_\psi$ is nondecreasing and $s<1$,
	\[
	|\tilde A(\lambda,x)-\tilde A(\lambda,y)|\le\vp(d(x,y))+\vp_\psi(s\,d(x,y))+\vp_\psi(d(x,y))\le\vp(d(x,y))+2\vp_\psi(d(x,y)),
	\]
	which is a Dini modulus. By Propositions~\ref{prop:E1}(a) and \ref{prop:E2}(a), Theorem~\ref{thm:A} applies, and Theorem~\ref{thm:C} gives $\supp\mu=A_{\supp\nu}$, the attractor of $(\tau_\lambda)_{\lambda\in\supp\nu}$. Only H\"older (or Dini) regularity of $A$ is needed, so the snowflaking of the metric used in \cite[Example~9.2]{OS26} to obtain H3 is not necessary here.
\end{example}

\begin{example}[Mixtures of singular measures]
Let $\Lambda=[0,1]$, let $\nu_1$ be the Lebesgue measure and $\nu_2$ the Cantor measure on $\Lambda$, let $h:X\to[\delta,1-\delta]$ be H\"older, and $q_x=(1-h(x))\nu_1+h(x)\nu_2$. By Proposition~\ref{prop:E2}(b), \ref{E2} holds although $\nu_1\perp\nu_2$. Combined with any of the conditions of Proposition~\ref{prop:E1}, Theorem~\ref{thm:A} applies.
\end{example}

\begin{example}[The Diaconis--Freedman chain with Dini weights]\label{ex:DF}
Let $X=[0,1]$, $\Lambda=[0,1]\times\{1,2\}$, $\tau_{(t,1)}(x)=tx$, $\tau_{(t,2)}(x)=x+t(1-x)$, and $q_x=\mathrm{Leb}\otimes\big(p(x)\delta_1+(1-p(x))\delta_2\big)$, where $p:[0,1]\to[\delta,1-\delta]$, $\delta>0$, has a Dini modulus of continuity $\varpi$. From $x$ the chain jumps to a uniform point of $[0,x]$ with probability $p(x)$ and to a uniform point of $[x,1]$ with probability $1-p(x)$; this is the chain of Diaconis and Freedman studied by Ladjimi and Peign\'e \cite{LP17,LP19}. All the maps are $1$-Lipschitz, so \ref{E0} holds with $S=1$. For $u\ne v$ we have $\ell((t,1);u,v)=\log t$ and $\ell((t,2);u,v)=\log(1-t)$, and $\int_0^1\max\{\log t,-K\}\,dt=-1+e^{-K}$, so \ref{E1} holds for every $K>0$ with $\log r=-1+e^{-K}$. With $\nu=\mathrm{Leb}\otimes\frac12(\delta_1+\delta_2)$ the densities are $g(x,(t,1))=2p(x)$ and $g(x,(t,2))=2(1-p(x))$, and $|\log g(x,\cdot)-\log g(y,\cdot)|\le\varpi(|x-y|)/\delta$, so \ref{E2} holds. By Theorem~\ref{thm:A} and Corollary~\ref{cor:KuS}, the chain has a unique invariant probability $\mu$, the strong law of large numbers holds from every starting point and $T_q^n\delta_x\to\mu$ weakly for every $x$. For H\"older weights this is contained in \cite[Theorem~3.1]{LP17} (see also \cite{LP19}), which also covers the degenerate cases $p(0)=1$ or $p(1)=0$ and gives an explicit density and a geometric rate; for Dini, non-H\"older weights, such as $p=\frac12+\frac14A$ with $A$ as in Remark~\ref{rem:hyp}(4), the uniqueness can also be derived from \cite[Theorem~4.5, case $\varepsilon=0$]{HHS16}, after extending the maps to $\R$ and letting the index start with a segment of zero density, and the strong law then follows from Breiman's Theorem~\ref{thm:breiman}. Theorem~\ref{thm:A} gives these conclusions directly, together with Corollary~\ref{cor:KuS}. Since $\tau_{(1,1)}$ and $\tau_{(0,2)}$ are both the identity, CP1 fails and Theorem~\ref{thm:C} does not apply.
\end{example}

\begin{example}[Dini regularity cannot be replaced by continuity]\label{ex:BK}
Let $X=[0,1]$, $\Lambda=\{1,2\}$, and $\tau_1(x)=\beta x$, $\tau_2(x)=\alpha+(1-\alpha)x$, with constants $0<\beta<\alpha<1$. Stenflo \cite[Theorem 1 and the final Remark]{Ste01} (see also \cite[Theorem 4]{Ste02}), transferring to $[0,1]$ a construction of Bramson and Kalikow \cite{BK93} on the symbolic space, showed that there is a continuous function $p_1:[0,1]\to(0,1)$ such that, with $p_2=1-p_1$, the IFS with place-dependent probabilities $q_x=p_1(x)\delta_1+p_2(x)\delta_2$ has more than one invariant probability; the invariant measures constructed there are singular with respect to the Lebesgue measure. Stenflo's result answers negatively a conjecture going back to Karlin \cite{Kar53}. This system satisfies C1 (hence \ref{E0} and \ref{E1}), and $q_x$ has the positive density $g(x,i)=2p_i(x)$ with respect to the uniform probability on $\{1,2\}$, with $\log g$ continuous; only the Dini condition in \ref{E2} fails. Thus the regularity required in \ref{E2} cannot be weakened to mere continuity. On the other hand, Theorem~\ref{thm:C}(a), which does not require uniqueness, shows that \emph{every} invariant measure of this system is supported on the attractor, the Cantor set $C=\tau_1(C)\cup\tau_2(C)$. For these two maps, uniqueness does hold when $p_1$ is Lipschitz \cite{DF37} and, more generally, when $p_1$ is Dini continuous \cite{Kai81,BDEG88}; in this Dini case \cite[Theorem~1.1]{FL99} also gives $T_q^n\delta_x\to\mu$ for every $x$ (the weights there are evaluated at the image, $Tf(x)=\sum_j p_j(\tau_jx)f(\tau_jx)$, but $p_j\circ\tau_j$ is again Dini). Uniqueness even holds under the weaker condition of Harris \cite{Har55} (see also \cite{Kai94})
\[
\sum_{m=0}^\infty\prod_{n=0}^m\big(1-\Omega_{p_1}(c^n)\big)=\infty,\qquad c=\max\{\beta,1-\alpha\},
\]
where $\Omega_{p_1}(t)=\sup\{p_1(x)-p_1(y):|x-y|<t\}$ is the modulus of continuity of $p_1$ (see the discussion in \cite[Section 1]{Ste01} and, for the symbolic setting, \cite[Theorem 2 and Remark 7]{Ste02}).

The symbolic counterpart of this example is the theory of $g$-measures. Since $\beta<\alpha$, the sets $\tau_1(C)$ and $\tau_2(C)$ are disjoint, the coding map $\pi:\{1,2\}^\N\to C$, $\pi(i_1i_2\dots)=\lim_n\tau_{i_1}\circ\cdots\circ\tau_{i_n}(0)$, is a homeomorphism with $\pi(ix)=\tau_i(\pi(x))$, and, since every invariant probability is concentrated on $C$ (Theorem~\ref{thm:C}(a)), the invariant probabilities of the IFS correspond under $\pi$ to the $g$-measures of the function $g(ix)=p_i(\pi(x))$, that is, to the probabilities $m$ on $\{1,2\}^\N$ with $\int\sum_ig(ix)f(ix)\,dm(x)=\int f\,dm$ for all continuous $f$. If $p_1$ takes values in $[\delta,1-\delta]$, the variations of $\log g$ satisfy $\mathrm{var}_n\log g\le\delta^{-1}\Omega_{p_1}(2c^{n-1})$. Hence, by the theorem of Johansson and \"Oberg \cite[Corollary~1.2 and Remark~1]{JO03}, the invariant probability is unique as soon as $\sum_n\Omega_{p_1}(2c^n)^2<\infty$, which is weaker than the condition $\sum_n\Omega_{p_1}(2c^n)<\infty$ implied by Dini's condition; see also \cite[Remark~7]{LS05}, where uniqueness of $g$-measures is obtained under condition~(12) there, which is also weaker than Dini's. In the symbolic setting the exponent $2$ is sharp: Berger, Hoffman and Sidoravicius \cite{BHS18} constructed, for every $\epsilon>0$, a continuous $g$ bounded away from zero whose variations are in $\ell^{2+\epsilon}$ and which has more than one $g$-measure. Theorem~\ref{thm:A} does not reach the $\ell^2$ threshold; its scope is different (compact families of maps, non-compact spaces, the pathwise statement).
\end{example}

\begin{example}[Expanding maps and H\"older dependence: beyond \cite{OS26}]\label{ex:beyondOS}
Let $X=\Lambda=[0,1]$, let $\pi(t)=\min\{\max\{t,0\},1\}$ and, for parameters $\beta,\gamma>0$,
\[
\theta(\lambda)=\beta(2\lambda-1)-\gamma,\qquad\tau_\lambda(x)=\pi\big(\lambda+e^{\theta(\lambda)}(x-\lambda)\big).
\]
Thus $\tau_\lambda$ contracts towards $\lambda$ when $\theta(\lambda)<0$ and expands away from $\lambda$ (and then clips to $[0,1]$) when $\theta(\lambda)>0$. The map $\tau$ is continuous, and since $\pi$ is $1$-Lipschitz, $\lip(\tau_\lambda)\le c(\lambda):=e^{\theta(\lambda)}\in[e^{-\beta-\gamma},e^{\beta-\gamma}]$, with equality when $\theta(\lambda)>0$ (take $x,y$ close to $\lambda$). Let $\alpha,\eta\in(0,1)$, $\psi(x)=2x^\alpha-1\in[-1,1]$ and
\[
dq_x(\lambda)=g(x,\lambda)\,d\lambda,\qquad g(x,\lambda)=1+\eta(2\lambda-1)\psi(x).
\]
Then $g\ge1-\eta>0$, $\int_0^1g(x,\lambda)\,d\lambda=1$, and, since $\int_0^1(2\lambda-1)\,d\lambda=0$ and $\int_0^1(2\lambda-1)^2d\lambda=\frac13$,
\[
\int_0^1\log c\,dq_x=\frac{\beta\eta\,\psi(x)}3-\gamma\le\frac{\beta\eta}3-\gamma .
\]
Hence, if $\beta\eta<3\gamma$, \ref{E0} and \ref{E1} hold by Proposition~\ref{prop:E1}(c), with $\log r=\frac{\beta\eta}3-\gamma$. Moreover
\[
|\log g(x,\lambda)-\log g(y,\lambda)|\le\frac{|g(x,\lambda)-g(y,\lambda)|}{1-\eta}\le\frac{\eta\,|\psi(x)-\psi(y)|}{1-\eta}\le\frac{2\eta}{1-\eta}|x-y|^\alpha,
\]
so \ref{E2} holds with a H\"older modulus. By Theorem~\ref{thm:A}, this IFSm has a unique invariant measure $\mu$ and satisfies the ergodic theorem for every starting point.

On the other hand, the uniqueness criteria of \cite{OS26} do not apply: the common hypothesis H3 of these criteria (Lipschitz dependence of $x\mapsto q_x$ for the Monge--Kantorovich distance, assumed in \cite[Corollaries~6.3 and 6.8, Theorem~7.1]{OS26}) fails for all $\alpha,\eta\in(0,1)$ because, using $\int_0^1(2\lambda-1)\lambda\,d\lambda=\frac16$,
\[
\dMK(q_x,q_0)\ge\Big|\int\lambda\,dq_x-\int\lambda\,dq_0\Big|=\eta\,|\psi(x)-\psi(0)|\int_0^1(2\lambda-1)\lambda\,d\lambda=\frac\eta3\,x^\alpha,
\]
which is not $O(x)$. Moreover, if $\beta>\gamma$, then $\lip(\tau_\lambda)=e^{\theta(\lambda)}>1$ for $\lambda\in(\frac12+\frac\gamma{2\beta},1]$, so C1 fails and some maps are expanding; if $\beta=\gamma$, then $\tau_1$ is the identity and C1 still fails, although no map is expanding; if $\beta<\gamma$, then C1 holds with constant $e^{\beta-\gamma}$. A direct computation gives
\[
\int_0^1c\,dq_x=e^{-\gamma}\Big(\frac{\sinh\beta}\beta+\eta\,\psi(x)\Big(\frac{\cosh\beta}\beta-\frac{\sinh\beta}{\beta^2}\Big)\Big).
\]
For the parameters $\beta=4$, $\gamma=1$, $\eta=\frac12$ used below even this averaged Lipschitz bound exceeds one, while $\log r=-\frac13$: since $g\ge1-\eta$, we have $\int_0^1c\,dq_x\ge(1-\eta)e^{-\gamma}\frac{\sinh\beta}\beta=\frac{\sinh4}{8e}>1$, because $e^4>2.7^4>53$ gives $\sinh4>26>8e$. (For other parameters with $\beta>\gamma$ it may be smaller than one, e.g.\ for $\beta=1$, $\gamma=\frac9{10}$, $\eta=\frac12$ its maximum is $e^{-9/10}\big(\sinh1+\frac1{2e}\big)<1$, since $\sinh1+\frac1{2e}<1.18+0.19<2<e^{9/10}$.)

For these parameters the support of $\mu$ can be determined exactly:
\[
\supp\mu=[0,\tfrac58]\qquad\text{and}\qquad\mu(\{0\})\ge\tfrac1{16} .
\]
Indeed, put $L=\frac58$, so that $\theta(\lambda)=8\lambda-5$, $\tau_L$ is the identity, $I=[0,L]$, $D=\supp\mu$, and recall that $g\ge1-\eta=\frac12$.

\emph{$D\subseteq I$.} If $\lambda\le L$ and $x\in I$, then $\tau_\lambda(x)=\lambda+e^{\theta(\lambda)}(x-\lambda)$ is a convex combination of $x,\lambda\in I$; if $\lambda>L$ and $x\in I$, then $x<\lambda$ and $e^{\theta(\lambda)}>1$, so $\lambda+e^{\theta(\lambda)}(x-\lambda)\le x$ and $\tau_\lambda(x)\in[0,x]$. Hence $p(x,I)=1$ for $x\in I$. Moreover, for every $x\in[0,1]$ and $\lambda\in[0,\frac14]$ we have $0\le\tau_\lambda(x)\le\lambda+e^{\theta(\lambda)}\le\frac14+e^{-3}<L$, so $p(x,I)\ge q_x([0,\frac14])\ge\frac18$. By invariance, $\mu(I)=\int p(x,I)\,d\mu(x)\ge\mu(I)+\frac18\mu([0,1]\setminus I)$, so $\mu(I)=1$ and $D\subseteq I$.

\emph{$I\subseteq D$.} Let $x\in D$, $\lambda\in[0,1]$, and let $U$ be an open neighbourhood of $\tau_\lambda(x)$. By continuity of $\tau$ there are relatively open sets $V\ni x$ and $W\ni\lambda$ of $[0,1]$ with $\tau(W\times V)\subseteq U$, and by invariance $\mu(U)=\int q_z\{\lambda':\tau_{\lambda'}(z)\in U\}\,d\mu(z)\ge\frac12\,\mathrm{Leb}(W)\,\mu(V)>0$. Hence $\tau_\lambda(D)\subseteq D$ for every $\lambda\in[0,1]$, including indices of individual probability zero. For $\lambda<L$ we have $0<e^{\theta(\lambda)}<1$ and $\tau_\lambda^n(x)=\lambda+e^{n\theta(\lambda)}(x-\lambda)\to\lambda$; since $D$ is closed and nonempty, $\lambda\in D$. Thus $[0,L)\subseteq D$ and $I\subseteq D$.

\emph{The atom.} The function $\zeta(\lambda)=\lambda+e^{\theta(\lambda)}(L-\lambda)$ is decreasing on $[L,1]$, since $\zeta'(\lambda)=1+e^{\theta(\lambda)}\big(8(L-\lambda)-1\big)<1-e^{\theta(\lambda)}<0$ for $\lambda>L$; moreover $\zeta(\frac78)=\frac78-\frac{e^2}4<0$, because $e^2>\frac72$. For $\lambda\in[\frac78,1]$ and $x\in I$ we get $\lambda+e^{\theta(\lambda)}(x-\lambda)\le \zeta(\lambda)\le \zeta(\frac78)<0$, i.e.\ $\tau_\lambda(x)=0$. Hence $\mu(\{0\})\ge\int_Iq_x([\frac78,1])\,d\mu(x)\ge\frac12\cdot\frac18=\frac1{16}$.

The atom at $0$ is produced by the clipping. Note that Theorem~\ref{thm:C} does not apply here, since $\tau_L$ is the identity and therefore the restricted IFS is not eventually contractive; the support was determined directly.
\end{example}

\begin{example}[Absolute continuity is not necessary for the ergodic theorem]\label{ex:deterministic}
Let $X=\Lambda=[0,1]$, $\tau_\lambda(x)=\frac{x+\lambda}2$ and $q_x=\delta_{\lambda(x)}$ with $\lambda(x)=\frac{1-x}2$. The chain is deterministic: $Z_n=T(Z_{n-1})$ with $T(x)=\frac x4+\frac14$, a contraction whose fixed point is $\frac13$. Hence $\mu=\delta_{1/3}$ is the unique invariant probability and, for every $x$, $Z^x_n\to\frac13$, so the ergodic theorem holds trivially. However $P_x=\delta_{(\lambda(x),\lambda(Tx),\lambda(T^2x),\dots)}$ and, since $T$ and $\lambda$ are injective, $P_x\perp P_y$ for $x\ne y$; so the conclusion of Lemma~\ref{lem:abscont} fails, and since \ref{E0} and \ref{E1} hold (C1 with constant $\frac12$), \ref{E2} cannot hold. A non-trivial variant is $q_x=(1-\epsilon)\delta_{\lambda(x)}+\epsilon\,\mathrm{Leb}$, $\epsilon\in(0,1)$, which does not satisfy \ref{E2} either: a probability $\nu$ dominating all the $q_x$ would have an atom at every point of $[0,\frac12]$. For this variant, the hypotheses M1, H2 and H3 of \cite[Corollary 6.3]{OS26} hold with constants $s>\frac12$, $r=\frac12$ and $t=\frac{1-\epsilon}2$, so the invariant measure is unique by that result, and the ergodic theorem follows from Breiman's Theorem~\ref{thm:breiman}. Thus \ref{E2} is needed for the method, not for the conclusion, in this compact contractive regime.
\end{example}

\begin{example}[Continuity of $q$ cannot be dropped]
Let $X=[0,1]$, $\Lambda=\{1,2\}$, $\tau_1(x)=\frac x2$, $\tau_2(x)=\frac{x+1}2$, $q_x=\delta_1$ for $x>0$ and $q_0=\delta_2$. The maps are uniform contractions and the chain is deterministic: $0\mapsto\frac12\mapsto\frac14\mapsto\cdots$. There is no invariant probability: if $\mu$ were invariant, $\mu(\{0\})=\mu(\{z:T(z)=0\})=0$, where $T(0)=\frac12$ and $T(z)=\frac z2$ for $z>0$, and $\mu$ would be an invariant probability of $z\mapsto z/2$ on $(0,1]$, which does not exist. Nevertheless, the empirical measures of the trajectory of $0$ converge to $\delta_0$. Thus some regularity of $x\mapsto q_x$ (here, the Feller property) is needed.
\end{example}

\section{Application: generalized IFS with place-dependent probabilities}\label{sec:gifs}

\subsection{GIFS and their induced IFSm}\label{subsec:gifsinduced}

Throughout this section $X$ is a compact metric space. Let $m\ge2$ and $n\ge1$ be integers and $[n]=\{1,\dots,n\}$. On $X^m$ we use the maximum metric $d_m(z,z')=\max_id(z_i,z_i')$, and we write points of $X^m$ as $(x,b)$ with $x\in X$ and $b=(b_2,\dots,b_m)\in X^{m-1}$. A \emph{generalized iterated function system} (GIFS) of order $m$ \cite{MM08} is a family $\mS=(X^m,(\phi_j)_{j\in[n]})$ of continuous maps $\phi_j:X^m\to X$. If each $\phi_j$ is a Lipschitz contraction of $(X^m,d_m)$, there is a unique $A_\mS\in\mK^*(X)$, the \emph{attractor} of $\mS$, such that $A_\mS=\bigcup_j\phi_j(A_\mS\times\cdots\times A_\mS)$ \cite{MM08}. A GIFS \emph{with place-dependent probabilities} is a triple $\mS=(X^m,(\phi_j),(p_j))$ where $p_j:X^m\to[0,1]$ are continuous with $\sum_jp_j\equiv1$ \cite{Mic14}. Its \emph{generalized Markov operator} $M_\mS:\mP(X)^m\to\mP(X)$ is
\[
\int_Xf\,dM_\mS(\mu_1,\dots,\mu_m)=\sum_{j=1}^n\int_{X^m}p_j(z)\,f(\phi_j(z))\,d(\mu_1\otimes\cdots\otimes\mu_m)(z),\qquad f\in C(X),
\]
and $\mu\in\mP(X)$ is a \emph{Hutchinson measure} of $\mS$ if $M_\mS(\mu,\dots,\mu)=\mu$. When the $p_j$ are constant this is the generalized Hutchinson measure of \cite{Mih09,MM09}; for generalized (Matkowski-type) contractions see \cite{Str20}, and for constant probabilities on Polish spaces Guzik and Kapica \cite{GK22} proved the geometric convergence of the measure iterates $\mu_{n+m}=M_\mS(\mu_n,\dots,\mu_{n+m-1})$ to $\mu_\mS$ under an average contraction condition. For place-dependent probabilities, the existence and uniqueness of an attracting Hutchinson measure were obtained by Miculescu \cite{Mic14} under Lipschitz-type conditions on the $\phi_j$ and the $p_j$; for generalized contractions the place-dependent case is posed as an open problem in \cite[Problem 5.3]{Str20}.

\paragraph{Dynamical approaches to GIFS.} A GIFS cannot be iterated from a single point. The \emph{extended} (delay) IFS of \cite{Oli17}, $(x_1,\dots,x_m)\mapsto(x_2,\dots,x_m,\phi_j(x_1,\dots,x_m))$ with probabilities $p_j(x_1,\dots,x_m)$, corresponds to the delay recursion $x_{k+m}=\phi_{j_k}(x_k,\dots,x_{k+m-1})$. It is an IFS with place-dependent probabilities on $X^m$, and Elton's theorem gives the convergence of its ergodic averages to the marginal $\mu_\alpha$ of its invariant measure $\alpha$ (the \emph{projected Hutchinson measure}) \cite[Theorem~23]{Oli17}. However, $\alpha\in\mP(X^m)$ is not, in general, the product measure $\mu_\mS^{\otimes m}$, $\mu_\alpha$ is in general different from $\mu_\mS$, and its support may be a proper subset of $A_\mS$ \cite[Example~11, Remark~24 and the discussion before Theorem~25]{Oli17}; along the delay recursion the arguments of $\phi_j$ are strongly correlated. The same phenomenon is observed in \cite[Remark 19]{JMS16}, where a chaos game for the attractor $A_\mS$ is obtained instead by applying the maps to points taken from a tree of previously computed points, without measure-theoretic information. A deterministic multiresolution algorithm approximating $\mu_\mS$ is given in \cite{dCOS20}. The induced IFSm below achieves decorrelation by sampling the frozen variables \emph{independently} from a probability on $X$; when this probability is $\mu_\mS$ itself, the resulting chain has $\mu_\mS$ as its unique invariant measure.

In \cite{Oli23} the first author introduced, for $B\in\mK^*(X)$ and $\nu\in\mP(X)$ with $\supp\nu\subseteq B$, the \emph{induced infinite IFS} $\mR_{B}=(X,(\psi_{(b,j)})_{(b,j)\in B^{m-1}\times[n]})$, $\psi_{(b,j)}(x)=\phi_j(x,b)$, endowed with the probability $\big(\sum_jq_j\,\delta_j\big)\otimes\nu^{\otimes(m-1)}$, and showed that the attractor and the Hutchinson measure of a contractive GIFS with constant probabilities are fixed points of the associated evaluation maps \cite[Theorems 3.6 and 3.23]{Oli23}. In \cite[Remark 3.16]{Oli23} it was observed that place-dependent probabilities lead to an IFSm, and in \cite[Section 4.3]{Oli23} it was asked whether the induced systems satisfy a chaos game and an ergodic theorem. We answer these questions in Theorem~\ref{thm:D} and Proposition~\ref{prop:diagonal} below (see Remark~\ref{rem:Oli23questions}).

We assume:
\begin{enumerate}[label=\textbf{(G\arabic*)}]
\item\label{G1} \textbf{contraction in the first variable:} there is $a\in[0,1)$ with $d(\phi_j(x,b),\phi_j(y,b))\le a\,d(x,y)$ for all $x,y\in X$, $b\in X^{m-1}$ and $j\in[n]$;
\item\label{G2} \textbf{regular probabilities:} the $p_j:X^m\to[\delta,1]$ are continuous, with $\delta>0$, $\sum_jp_j\equiv1$, and $|p_j(x,b)-p_j(y,b)|\le\varpi(d(x,y))$ for all $x,y,b,j$, where $\varpi$ is nondecreasing and Dini.
\end{enumerate}

\begin{definition}[Induced IFSm]\label{def:inducedIFSm}
Let $\mS=(X^m,(\phi_j),(p_j))$ satisfy \ref{G1}--\ref{G2} and let $\nu\in\mP(X)$. The \emph{IFSm induced by $\nu$} is $\mR_\nu=(X,\tau,Q^\nu)$, where the index space is $\Lambda=X^{m-1}\times[n]$, with the metric $d_\Lambda((b,j),(b',j'))=\max\{d_{m-1}(b,b'),\mathbf 1_{j\ne j'}\}$,
\[
\tau_{(b,j)}(x)=\phi_j(x,b),\qquad dQ^\nu_x(b,j)=p_j(x,b)\,d\nu^{\otimes(m-1)}(b)\otimes d\#(j),
\]
and $\#$ is the counting measure on $[n]$. That is,
\[
Q^\nu_x(E)=\sum_j\int_{X^{m-1}}\mathbf 1_E(b,j)\,p_j(x,b)\,d\nu^{\otimes(m-1)}(b).
\]
\end{definition}

Since $\sum_jp_j\equiv1$, $Q^\nu_x$ is a probability, its marginal on $X^{m-1}$ is $\nu^{\otimes(m-1)}$, and conditionally on $b$ the index $j$ has law $(p_j(x,b))_j$. Hence the random iteration of $\mR_\nu$, started at $x_0\in X$, is the process $x_k=\phi_{j_k}(x_{k-1},b^k)$, $k\ge1$, whose random parameters $(b^k,j_k)\in X^{m-1}\times[n]$ satisfy, with $\mathcal H_{k-1}=\sigma(b^1,j_1,\dots,b^{k-1},j_{k-1})$ ($\mathcal H_0$ trivial), for every Borel set $D\subseteq X^{m-1}$ and every $j\in[n]$,
\begin{equation}\label{eq:gifschaos}
\PP\big(b^k\in D,\ j_k=j\ \big|\ \mathcal H_{k-1}\big)=\int_Dp_j(x_{k-1},b)\,d\nu^{\otimes(m-1)}(b)\qquad\text{almost surely, }k\ge1;
\end{equation}
that is, conditionally on the past, $b^k=(b^k_2,\dots,b^k_m)$ has law $\nu^{\otimes(m-1)}$, and, conditionally on the past and on $b^k$, $j_k=j$ with probability $p_j(x_{k-1},b^k)$. Condition \eqref{eq:gifschaos} determines the law of the sequence $((b^k,j_k))_{k\ge1}$: it is the path measure $P_{x_0}$ of Proposition~\ref{prop:pathmeasure} for $\mR_\nu$, written in the coordinates $\om_k=(b^k,j_k)$.

It is essential to condition on the whole past. Requiring only that $b^k$ be independent of the past and that $\PP(j_k=j\mid x_{k-1},b^k)=p_j(x_{k-1},b^k)$ does not determine the law of the process, and the conclusions below may then fail. For instance, let $X=\{0,1\}$, $m=n=2$, $\phi_1\equiv0$, $\phi_2\equiv1$ and $p_1=p_2=\frac12$, so that $\mu_\mS=\frac12(\delta_0+\delta_1)$ is the unique Hutchinson measure; let $U,V$ be independent fair bits, independent of an i.i.d.\ sequence $(b^k)$, and put $x_0=0$, $j_{2r+1}=1+U$, $j_{2r+2}=1+V$. Then $\PP(j_k=j\mid x_{k-1},b^k)=\frac12$ for all $k$ and $j$, but $\frac1N\sum_{k<N}x_k\to\frac{U+V}2$, which differs from $\int x\,d\mu_\mS(x)=\frac12$ with probability $\frac12$.

\begin{proposition}\label{prop:induced}
Let $\mS$ satisfy \ref{G1}--\ref{G2} and $\nu\in\mP(X)$. Then $\mR_\nu$ is an IFSm satisfying C1 (with constant $a$, or any constant in $(0,1)$ if $a=0$), \ref{E0}, \ref{E1} and \ref{E2}, and $\supp Q^\nu_x=(\supp\nu)^{m-1}\times[n]$ for every $x$. Consequently:
\begin{enumerate}[label=(\alph*)]
\item $\mR_\nu$ has a unique invariant probability $\mu_\nu$ and satisfies the ergodic theorem: for every $x_0\in X$, almost surely, the random iteration \eqref{eq:gifschaos} satisfies $\frac1N\sum_{k<N}f(x_k)\to\int f\,d\mu_\nu$ for all $f\in C(X)$;
\item $\supp\mu_\nu=A_{\mR_B}$, the attractor of the induced IFS $\mR_B$ of \cite[Definition 3.3]{Oli23} with $B=\supp\nu$, and the chaos game of Theorem~\ref{thm:C}(c) holds with $A_0=A_{\mR_B}$.
\end{enumerate}
\end{proposition}
\begin{proof}
$\Lambda$ is a compact metric space and $\tau$ is continuous on $\Lambda\times X$ because each $\phi_j$ is continuous on $X^m$ and $[n]$ is discrete. By \ref{G1}, $\lip(\tau_\lambda)\le a<1$ for every $\lambda$, which is C1 and gives \ref{E0} (with $S=1$) and \ref{E1} (Proposition~\ref{prop:E1}(a)). For \ref{E2}, take the reference probability $\tilde\nu=\nu^{\otimes(m-1)}\otimes\frac1n\#$ on $\Lambda$. Then $dQ^\nu_x=g(x,\cdot)\,d\tilde\nu$ with $g(x,(b,j))=n\,p_j(x,b)\ge n\delta>0$, and by \ref{G2}
\[
\begin{aligned}
|\log g(x,(b,j))-\log g(y,(b,j))|&=|\log p_j(x,b)-\log p_j(y,b)|\\
&\le\frac{|p_j(x,b)-p_j(y,b)|}{\delta}\le\frac{\varpi(d(x,y))}\delta ,
\end{aligned}
\]
a Dini modulus. In particular $x\mapsto Q^\nu_x$ is continuous (Remark~\ref{rem:hyp}(3)), so $\mR_\nu$ is an IFSm, and $\supp Q^\nu_x=\supp\tilde\nu=(\supp\nu)^{m-1}\times[n]$. Item (a) follows from Theorem~\ref{thm:A}. For (b), Theorem~\ref{thm:C} applies with $\Lambda_0=B^{m-1}\times[n]$, $M=1$ and $s=\max\{a,\frac12\}$ in CP1, and the restricted IFS $(\tau_\lambda)_{\lambda\in\Lambda_0}$ is exactly $\mR_B$.
\end{proof}

\begin{remark}\label{rem:OSnotsuited}
The uniqueness results of \cite{OS26} need not apply to $\mR_\nu$. The common hypothesis H3 of these results requires $x\mapsto Q^\nu_x$ to be Lipschitz for the Monge--Kantorovich distance on $\mP(\Lambda)$, whereas \ref{G2} only asks for Dini continuity of the weights in $x$: for $X=[0,1]$, $n=2$, $p_1(x,b)=\frac14+\frac12\sqrt x$ and $p_2=1-p_1$, testing with the $1$-Lipschitz function $(b,j)\mapsto\mathbf 1_{\{j=1\}}$ gives $\dMK(Q^\nu_x,Q^\nu_0)\ge\frac12\sqrt x$ for every $\nu$, so H3 fails. Moreover, by hypothesis H2 of \cite{OS26} the constant $r$ is at least $\sup_{x,b}d(\phi_1(x,b),\phi_2(x,b))$ (compare the same $b$ with different indices), so the smallness condition $s+rt<1$ of \cite[Corollary~6.3]{OS26} is a genuine restriction when the images of different branches are far apart and the weights vary with $x$. Theorem~\ref{thm:A} requires neither H3 nor any smallness condition. (In particular cases \cite{OS26} does apply: for instance, if the $p_j$ are constant and the $\phi_j$ are Lipschitz in $b$, then $Q^\nu_x$ does not depend on $x$, H3 holds with $t=0$ and $s+rt=s<1$.)
\end{remark}

\subsection{Hutchinson measures as fixed points}

\begin{lemma}\label{lem:linearization}
For all $\nu,\mu\in\mP(X)$, the Markov operator of $\mR_\nu$ satisfies $T_{Q^\nu}(\mu)=M_\mS(\mu,\nu,\dots,\nu)$. In particular, $\mu$ is a Hutchinson measure of $\mS$ if and only if $\mu$ is invariant for $\mR_\mu$, if and only if $\mu=\mu_\mu$.
\end{lemma}
\begin{proof}
For $f\in C(X)$, by Definition~\ref{def:inducedIFSm} and Fubini's theorem,
\[
\begin{aligned}
\int f\,dT_{Q^\nu}(\mu)&=\int_X\sum_{j=1}^n\int_{X^{m-1}}f(\phi_j(x,b))\,p_j(x,b)\,d\nu^{\otimes(m-1)}(b)\,d\mu(x)\\
&=\int f\,dM_\mS(\mu,\nu,\dots,\nu).
\end{aligned}
\]
The last statement follows because $\mu_\mu$ is the unique invariant measure of $\mR_\mu$ (Proposition~\ref{prop:induced}).
\end{proof}

Thus the Markov operator of the induced IFSm $\mR_\nu$ is the affine operator obtained from the nonlinear operator $\mu\mapsto M_\mS(\mu,\dots,\mu)$ by freezing its last $m-1$ arguments at $\nu$ (this is not its derivative, which by multilinearity is the sum of the $m$ partial insertions). Consider the \emph{evaluation map}
\[
\Psi:\mP(X)\to\mP(X),\qquad\Psi(\nu)=\mu_\nu .
\]
By Lemma~\ref{lem:linearization}, the Hutchinson measures of $\mS$ are exactly the fixed points of $\Psi$. When the $p_j$ are constant, $\Psi$ is the second coordinate of the joint evaluation map of \cite[Definition 3.22]{Oli23}.

\begin{proposition}\label{prop:Psi}
Under \ref{G1}--\ref{G2}, the map $\Psi$ is weak$^*$ continuous, and $\mS$ has at least one Hutchinson measure.
\end{proposition}
\begin{proof}
For $f\in C(X)$ let $F_f(x,b)=\sum_jp_j(x,b)f(\phi_j(x,b))$, a continuous function on $X^m$; by Lemma~\ref{lem:linearization}, $\int f\,dT_{Q^\nu}(\mu)=\int F_f\,d(\mu\otimes\nu^{\otimes(m-1)})$. Let $\nu_k\to\nu$ and let $\mu^*$ be a limit point of $(\mu_{\nu_k})$, say along a subsequence $k_i$. Products of weakly convergent sequences of probabilities on compact metric spaces converge weakly to the product of the limits \cite[Theorem 2.8]{Bil99}, so $\mu_{\nu_{k_i}}\otimes\nu_{k_i}^{\otimes(m-1)}\to\mu^*\otimes\nu^{\otimes(m-1)}$. Hence, for every $f\in C(X)$,
\[
\begin{aligned}
\int f\,d\mu^*&=\lim_i\int f\,d\mu_{\nu_{k_i}}=\lim_i\int F_f\,d\big(\mu_{\nu_{k_i}}\otimes\nu_{k_i}^{\otimes(m-1)}\big)\\
&=\int F_f\,d(\mu^*\otimes\nu^{\otimes(m-1)})=\int f\,dT_{Q^\nu}(\mu^*),
\end{aligned}
\]
so $\mu^*$ is invariant for $\mR_\nu$ and, by uniqueness, $\mu^*=\mu_\nu$. Since $\mP(X)$ is compact and every limit point of $(\mu_{\nu_k})$ equals $\mu_\nu$, we get $\mu_{\nu_k}\to\mu_\nu$. Finally, $\mP(X)$ is a nonempty compact convex subset of the locally convex space of signed measures with the weak$^*$ topology, so the Schauder--Tychonoff fixed point theorem \cite{GD03} gives a fixed point of $\Psi$.
\end{proof}

\begin{remark}
On a compact space, existence can also be obtained by applying the Schauder--Tychonoff theorem directly to the continuous map $\mu\mapsto M_\mS(\mu,\dots,\mu)$; the point of Proposition~\ref{prop:Psi} is the continuity of $\Psi$, which is used in Theorem~\ref{thm:D}(d). Uniqueness of the Hutchinson measure is not claimed: it holds, for instance, for constant probabilities and $(a_1,\dots,a_m)$-contractions with $\sum_ia_i<1$ \cite{Mih09,MM09}, and for the class of place-dependent systems considered in \cite{Mic14}.
\end{remark}

\subsection{An ergodic theorem and a chaos game for GIFS}

\begin{theorem}[Theorem C]\label{thm:D}
Let $\mS=(X^m,(\phi_j)_{j\in[n]},(p_j)_{j\in[n]})$ satisfy \ref{G1}--\ref{G2}, and let $\mu_\mS$ be a Hutchinson measure of $\mS$. Then:
\begin{enumerate}[label=(\alph*)]
\item $\mu_\mS$ is the unique invariant probability of the induced IFSm $\mR_{\mu_\mS}$;
\item \textbf{(ergodic theorem)} for every $x_0\in X$, the random iteration \eqref{eq:gifschaos} with $\nu=\mu_\mS$, that is, $x_k=\phi_{j_k}(x_{k-1},b^k)$ where, conditionally on the past, $b^k$ has law $\mu_\mS^{\otimes(m-1)}$ and, conditionally on the past and on $b^k$, $j_k=j$ with probability $p_j(x_{k-1},b^k)$, satisfies almost surely
\[
\frac1N\sum_{k=0}^{N-1}f(x_k)\to\int f\,d\mu_\mS\qquad\text{for every }f\in C(X);
\]
\item \textbf{(chaos game)} if, in addition, every $\phi_j$ is a Lipschitz contraction of $(X^m,d_m)$, then $\supp\mu_\mS=A_\mS$, and for every $x_0$, almost surely, the set of accumulation points of $(x_k)$ is $A_\mS$ and $\overline{\{x_k:k\ge K\}}\to A_\mS$ in the Hausdorff distance;
\item \textbf{(approximation)} if $\nu_i\to\mu_\mS$ weakly and, for each $i\in\N$, $(x^{(i)}_k)_k$ denotes the random iteration \eqref{eq:gifschaos} of $\mR_{\nu_i}$, started at an arbitrary point $x^{(i)}_0$, all these processes being defined on a common probability space (with an arbitrary joint law, e.g.\ independent), then, almost surely,
\[
\lim_{i\to\infty}\lim_{N\to\infty}\frac1N\sum_{k=0}^{N-1}f\big(x^{(i)}_k\big)=\int f\,d\mu_\mS\qquad\text{for every }f\in C(X).
\]
\end{enumerate}
\end{theorem}
\begin{proof}
(a) By Lemma~\ref{lem:linearization}, $\mu_\mS$ is invariant for $\mR_{\mu_\mS}$, and by Proposition~\ref{prop:induced} it is the unique invariant probability. (b) is Proposition~\ref{prop:induced}(a) with $\nu=\mu_\mS$, since \eqref{eq:gifschaos} specifies the path measure $P_{x_0}$ of $\mR_{\mu_\mS}$.

(c) Let $B=\supp\mu_\mS$. By Proposition~\ref{prop:induced}(b) with $\nu=\mu_\mS$, $B=\supp\mu_{\mu_\mS}=A_{\mR_B}$, the attractor of the IFS $(\psi_{(b,j)})_{(b,j)\in B^{m-1}\times[n]}$. Hence, since $B$ is compact,
\[
B=A_{\mR_B}=\bigcup_{(b,j)\in B^{m-1}\times[n]}\phi_j(A_{\mR_B}\times\{b\})=\bigcup_{j}\phi_j(B\times B^{m-1})=\bigcup_j\phi_j(B\times\cdots\times B)
\]
(compare with \cite[Lemma 3.4(4)]{Oli23}). Thus $B$ is a nonempty compact fixed point of the Hutchinson operator $F_\mS(C)=\bigcup_j\phi_j(C\times\cdots\times C)$ of $\mS$, and by the uniqueness part of the Mihail--Miculescu theorem \cite{MM08}, $B=A_\mS$. (Directly: if every $\phi_j$ is $c$-Lipschitz on $(X^m,d_m)$ with $c<1$, then $F_\mS$ is a $c$-contraction of $(\mK^*(X),h)$, because the Hausdorff distance of $d_m$ satisfies $h_m(C^m,E^m)=h(C,E)$; so its fixed point is unique.) The chaos game statement is Theorem~\ref{thm:C}(c) applied to $\mR_{\mu_\mS}$, whose restricted attractor is $A_{\mR_B}=A_\mS$.

(d) By Proposition~\ref{prop:induced}(a), for each $i$, there is an event $E_i$ of probability one on which $\lim_N\frac1N\sum_{k<N}f(x^{(i)}_k)=\int f\,d\mu_{\nu_i}$ for every $f\in C(X)$. The event $\bigcap_iE_i$ has probability one, whatever the joint law of the processes, and on it the claim follows from Proposition~\ref{prop:Psi}: $\mu_{\nu_i}=\Psi(\nu_i)\to\Psi(\mu_\mS)=\mu_\mS$.
\end{proof}

Since $X$ is compact, once the uniqueness in (a) is known, part (b) could also be derived from Breiman's Theorem~\ref{thm:breiman}. The essential input is therefore the uniqueness in (a), which we obtain from Theorem~\ref{thm:A}(a): the induced IFSm $\mR_{\mu_\mS}$ need not satisfy the hypotheses of \cite{OS26} (see Remark~\ref{rem:OSnotsuited}), and its uniqueness is obtained from the log-contraction and the Dini regularity of the densities. In several particular cases the uniqueness is also available from earlier results. If the $p_j$ are constant, $Q^\nu_x$ does not depend on $x$ and $\mR_\nu$ is a uniformly contracting IFS with a fixed probability, whose invariant measure is unique (see \cite[Lemma~3.18, Proposition~3.17 and Theorem~3.23]{Oli23} and \cite[Theorem~1]{Men98}); the chaos game then follows from \cite[Theorem~6]{AJS16}, applied to the restriction of the index space to the support $\Lambda_0$ of $Q^\nu_x$ (on the compact set $\Lambda_0$ every probability with full support is fair). If the $p_j$ are H\"older continuous in $x$, uniformly in $b$, the hypotheses B1--B4 of \cite[Proposition~3.1]{KS20} hold: B1 with the constant $a$ of \ref{G1}, B2 trivially since $X$ is compact, B3 because $\|Q^\nu_x-Q^\nu_y\|_{TV}=\sum_j\int|p_j(x,b)-p_j(y,b)|\,d\nu^{\otimes(m-1)}(b)\le n\,\varpi(d(x,y))$, and B4 on the whole index space, since $(Q^\nu_x\wedge Q^\nu_y)(\Lambda)\ge\sum_j\int\min\{p_j(x,b),p_j(y,b)\}\,d\nu^{\otimes(m-1)}(b)\ge n\delta$. For weights which are Dini but not H\"older continuous, for instance $p_1(x,b)=\frac14+\frac12A(x)$, $p_2=1-p_1$, with $A$ as in Remark~\ref{rem:hyp}(4), the result of \cite{KS20} does not apply. In this case Theorem~\ref{thm:A} gives the uniqueness directly; since $\mR_\nu$ consists of uniform contractions of a compact space, it can also be derived from \cite[Theorem~1]{LS05}, through the coupling described in the Introduction.

The next result concerns the convergence of the tails of the chaos games of a sequence of induced systems, as in the first question of \cite[Section~4.3]{Oli23}.

\begin{proposition}[Chaos games along a sequence of induced systems]\label{prop:diagonal}
Let $\mS$ satisfy \ref{G1}--\ref{G2}, and assume that every $\phi_j$ is a $c$-Lipschitz map of $(X^m,d_m)$, with $c<1$. Let $B_i\in\mK^*(X)$, $i\in\N$, with $h(B_i,A_\mS)\to0$, let $\nu_i\in\mP(X)$ with $\supp\nu_i=B_i$, and, for each $i$, let $(x^{(i)}_k)_{k\ge0}$ be the random iteration \eqref{eq:gifschaos} of $\mR_{\nu_i}$, started at an arbitrary point $x^{(i)}_0\in X$, all these processes being defined on a common probability space. Put $T_{i,K}=\overline{\{x^{(i)}_k:k\ge K\}}$. Then, almost surely, for all $i$ and $K$,
\[
h\big(T_{i,K},A_\mS\big)\le a^K\diam X+c\,h(B_i,A_\mS);
\]
in particular $h(T_{i,i},A_\mS)\to0$ as $i\to\infty$.
\end{proposition}
\begin{proof}
Measures $\nu_i$ with $\supp\nu_i=B_i$ exist: take positive weights on a dense sequence of $B_i$. Let $A_i=A_{\mR_{B_i}}$ be the attractor of the restricted IFS $(\phi_j(\cdot,b))_{b\in B_i^{m-1},\,j\in[n]}$, so that $A_i=\bigcup_j\phi_j(A_i\times B_i^{m-1})$, while $A_\mS=\bigcup_j\phi_j(A_\mS\times A_\mS^{m-1})$. The Hausdorff distance of a union is at most the maximum of the distances of the corresponding pieces, and for the maximum metric $h_m(P\times Q,P'\times Q')=\max\{h(P,P'),h_{m-1}(Q,Q')\}$ and $h_{m-1}(Q^{m-1},Q'^{m-1})=h(Q,Q')$. Hence $H:=h(A_i,A_\mS)$ satisfies $H\le c\max\{H,h(B_i,A_\mS)\}$, and since $c<1$ this gives $H\le c\,h(B_i,A_\mS)$.

By Proposition~\ref{prop:induced}, for each $i$ there is an event $E_i$ of probability one on which all the parameters $(b^k,j_k)$ of the $i$-th process lie in $B_i^{m-1}\times[n]$ and the set of accumulation points of $(x^{(i)}_k)_k$ is $A_i$ (Theorem~\ref{thm:C}(c), whose hypothesis holds by Proposition~\ref{prop:induced}). On $\bigcap_iE_i$, which has probability one, we have $A_i\subseteq T_{i,K}$ for all $i,K$. Moreover, each map $\psi=\phi_j(\cdot,b)$ with $b\in B_i^{m-1}$ is $a$-Lipschitz by \ref{G1} and satisfies $\psi(A_i)\subseteq A_i$, so $d(\psi(x),A_i)\le a\,d(x,A_i)$; by induction $d(x^{(i)}_k,A_i)\le a^kd(x^{(i)}_0,A_i)\le a^k\diam X$, whence $\sup_{t\in T_{i,K}}d(t,A_i)\le a^K\diam X$. Together with $A_i\subseteq T_{i,K}$ this gives $h(T_{i,K},A_i)\le a^K\diam X$, and the triangle inequality for $h$ completes the proof.
\end{proof}

\begin{remark}\label{rem:Oli23questions}
\begin{enumerate}[label=(\arabic*)]
\item Proposition~\ref{prop:diagonal} and Theorem~\ref{thm:D}(d) answer, also for place-dependent probabilities, the two questions raised in \cite[Section~4.3]{Oli23}: the first asks whether the tails $\{x^{(i)}_k\}_{k\ge i}$ of the chaos games of induced systems $\mR_{B_i}$ with $B_i\to A_\mS$ converge to $A_\mS$, and the second asks for the iterated limit of the time averages, with $N\to\infty$ before $i\to\infty$. The hypothesis $h(B_i,A_\mS)\to0$ in Proposition~\ref{prop:diagonal} cannot be replaced by the weak convergence $\nu_i\to\mu_\mS$: for $m=2$, $n=1$, $\phi(x,b)=b/2$ on $[0,1]$, we have $\mu_\mS=\delta_0$ and $A_\mS=\{0\}$, and for $\nu_i=(1-\frac1i)\delta_0+\frac1i\delta_1$ every tail of every process contains $\frac12$ almost surely, although $\nu_i\to\delta_0$ (Theorem~\ref{thm:D}(d) of course applies). Neither result concerns a diagonal limit $N=N(i)$ of the time averages. In the constant probability case with $(a_1,\dots,a_m)$-contractions, $\sum_ia_i<1$, $\Psi$ is a contraction for the Monge--Kantorovich distance, with constant $\sum_{i\ge2}a_i/(1-a_1)<1$ (this is the estimate for the second coordinate in the proof of \cite[Theorem~3.23]{Oli23}, which is written for $m=2$; the same computation gives the general case); hence $\nu_{i+1}=\Psi(\nu_i)$ converges to the unique Hutchinson measure $\mu_\mS$ for any $\nu_0$, which gives an explicit sequence for (d). Under the weaker average contraction of \cite[Theorem 6.1]{GK22} (also for constant probabilities), the measure iterates $\mu_{n+m}=M_\mS(\mu_n,\dots,\mu_{n+m-1})$ also converge to $\mu_\mS$ and can be used as the sequence $(\nu_i)$.
\item Hypothesis \ref{G1} only asks for contraction in the first variable; the contraction in all variables is used in (c) and in Proposition~\ref{prop:diagonal} only to identify the relevant attractors with the GIFS attractor.
\item Implementing (b) requires sampling from $\mu_\mS$. A natural self-interacting alternative is to draw $b^k$ from the empirical measure $\frac1k\sum_{i<k}\delta_{x_i}$ of the trajectory itself; its convergence is an interesting problem. This scheme is not covered by the continuity of $\Psi$, and when the Hutchinson measure is not unique its limit may depend on the starting point: for $m=2$, $n=1$ and $\phi(x,b)=b$, every probability is a Hutchinson measure and the self-interacting scheme stays at $x_0$. In the language of nonlinear Markov evolutions \cite{Kol10}, $\mu\mapsto M_\mS(\mu,\dots,\mu)$ is a nonlinear Markov operator, $\mR_\nu$ is the (linear) Markov chain obtained by freezing its measure arguments at $\nu$ (Lemma~\ref{lem:linearization}), and the self-interacting scheme is a self-interacting Markov chain in the sense of Del Moral and Miclo \cite{DMM04}; chains of this type are used to sample from nonlinear Markov kernels in \cite{AJDD11,DMD10}. We have not checked whether the convergence results of these works apply to GIFS.
\end{enumerate}
\end{remark}

\subsection{The skew IFS associated with a GIFS}\label{subsec:skew}

A different dynamical object associated with a GIFS is the skew IFS on $X^m$ (the extended (delay) IFS of Section~\ref{subsec:gifsinduced}, here with a compact family of maps) considered in \cite{Oli17} and \cite[Example 9.5]{OS26}. Let $(\phi_\lambda)_{\lambda\in\Lambda}$ be a family of maps $X^m\to X$, continuous in $(\lambda,z)$, which are $(a_1(\lambda),\dots,a_m(\lambda))$-contractions, that is, $d(\phi_\lambda(z),\phi_\lambda(z'))\le\sum_ia_i(\lambda)d(z_i,z'_i)$ with $a_i(\lambda)\ge0$ and
\[
A:=\sup_{\lambda\in\Lambda}\sum_{i=1}^ma_i(\lambda)<1
\]
(the coefficients may depend on the map; common coefficients are the case $a_i(\lambda)\equiv a_i$). Define $\tau_\lambda:X^m\to X^m$ by
\[
\tau_\lambda(z_1,\dots,z_m)=(z_2,\dots,z_m,\phi_\lambda(z_1,\dots,z_m)).
\]
These maps are not contractions of $(X^m,d_m)$, but they become uniform contractions for an equivalent metric.

\begin{lemma}\label{lem:skewmetric}
For $\vartheta\in(0,1)$ let $d_\vartheta(z,z')=\max_{1\le i\le m}\vartheta^{m-i}d(z_i,z'_i)$. Then $\vartheta^{m-1}d_m\le d_\vartheta\le d_m$ and
\[
d_\vartheta(\tau_\lambda z,\tau_\lambda z')\le\kappa_\vartheta\,d_\vartheta(z,z'),\qquad\kappa_\vartheta=\max\big\{\vartheta,\ \vartheta^{1-m}A\big\}.
\]
In particular $\kappa_\vartheta<1$ for $A^{1/(m-1)}<\vartheta<1$.
\end{lemma}
\begin{proof}
The comparison with $d_m$ is clear. For $1\le i\le m-1$, the $i$-th coordinate of $\tau_\lambda z$ is $z_{i+1}$, and $\vartheta^{m-i}d(z_{i+1},z'_{i+1})=\vartheta\cdot\vartheta^{m-(i+1)}d(z_{i+1},z'_{i+1})\le\vartheta\,d_\vartheta(z,z')$. For the last coordinate,
\[
d(\phi_\lambda(z),\phi_\lambda(z'))\le\sum_{i=1}^ma_i(\lambda)\vartheta^{i-m}\cdot\vartheta^{m-i}d(z_i,z'_i)\le\Big(\sum_ia_i(\lambda)\vartheta^{i-m}\Big)d_\vartheta(z,z')\le\vartheta^{1-m}A\,d_\vartheta(z,z'),
\]
since $\vartheta^{i-m}\le\vartheta^{1-m}$ for $1\le i\le m$. Finally $\vartheta^{1-m}A<1$ if and only if $\vartheta>A^{1/(m-1)}$.
\end{proof}

Consequently, if $q:X^m\to\mP(\Lambda)$ satisfies \ref{E2} with respect to $d_m$ (equivalently, with respect to $d_\vartheta$, since $\vp(\vartheta^{1-m}t)$ is again a Dini modulus), the skew IFSm $(X^m,\tau,q)$ satisfies C1 in the metric $d_\vartheta$, hence \ref{E0}--\ref{E2}. Since the conclusions of Theorems~\ref{thm:A} and \ref{thm:C} are topological (apart from the moment bound in Theorem~\ref{thm:A}(a), which is automatic here because $X^m$ is compact; on non-compact spaces moment bounds are not preserved by a change to an equivalent metric), we obtain the uniqueness of the invariant measure, the ergodic theorem and the chaos game for the skew IFSm. This recovers the ergodic theorem of \cite{Oli17} (where the maps are finitely many, the probabilities are Lipschitz, the coefficients may depend on the map, e.g.\ $(a_j,b_j)$ with $a_j+b_j<1$ for $m=2$, and one passes to the $m$-th power of the IFS) and extends it to compact families of maps and Dini continuous densities. We stress that the invariant measure of the skew IFSm is the extended measure $\alpha$ on $X^m$, all of whose marginals equal the projected measure $\mu_\alpha$, which in general differs from the Hutchinson measure $\mu_\mS$ of Theorem~\ref{thm:D}. We note in passing that in \cite[Example 9.5]{OS26} the coordinate $z_m$ was inadvertently omitted in the definition of $\tau_\lambda$; the correct formula is the one above.

\section*{Data availability}
Data sharing is not applicable to this article, as no datasets were generated or analysed.

\section*{Declaration of competing interest}
The authors declare no competing interests.

\section*{Declaration of AI usage}
AI tools were used to assist with outlining, checking arguments, searching for examples, proofreading and revising the manuscript. The authors reviewed, edited and verified all content and take full responsibility for the final text.

\section*{Acknowledgements}
Elismar R. Oliveira is partially supported by MATH-AMSUD under the GSA project, financed by CAPES (grant no.\ 88881.694479/2022-01), and by CNPq (grant no.\ 408180/2023-4).


\end{document}